\documentclass[11pt,a4paper,reqno]{amsart}
\usepackage[T1]{fontenc}
\usepackage{mathtools,enumitem}
\usepackage{lmodern,amssymb}
\usepackage[expansion=false]{microtype}
\usepackage[a4paper,hmarginratio=1:1,textwidth=150mm,top=27mm,bottom=27mm,headheight=14pt]{geometry}
\usepackage[hidelinks,bookmarksnumbered=true,bookmarksdepth=2]{hyperref}
\hypersetup{
  pdfauthor={Victor Armegioiu},
  pdftitle={A converse to the relative energy inequality for incompressible Euler flows},
  pdfsubject={2020 Mathematics Subject Classification 35Q31, 35D30, 76B03, 76D05},
  pdfkeywords={Incompressible Euler equations, weak-strong uniqueness, vorticity, Osgood condition, convex integration, vanishing viscosity}}

\makeatletter
\renewcommand{\@secnumfont}{\bfseries}

\renewcommand{\section}{\@startsection{section}{1}\z@
  {.85\linespacing\@plus.4\linespacing}{.55\linespacing}
  {\normalfont\bfseries\centering}}
\makeatother

\theoremstyle{plain}
\newtheorem{theorem}{Theorem}[section]
\newtheorem{lemma}[theorem]{Lemma}
\newtheorem{proposition}[theorem]{Proposition}
\newtheorem{corollary}[theorem]{Corollary}
\theoremstyle{definition}

\theoremstyle{remark}
\newtheorem{remark}[theorem]{Remark}
\setlist[enumerate]{label=\textup{(\roman*)},leftmargin=*,itemsep=2pt,topsep=4pt}
\allowdisplaybreaks[1]
\newcommand{\T}{\mathbb T}
\newcommand{\angT}{\mathbb T_{2\pi}}
\newcommand{\R}{\mathbb R}
\newcommand{\PP}{\mathbb P}
\newcommand{\D}{\mathcal D}
\newcommand{\MaxLoss}{\mathcal M}
\newcommand{\Profile}{\mathcal C}
\newcommand{\dd}{\,\mathrm d}
\newcommand{\dx}{\,\mathrm dx}
\newcommand{\ds}{\,\mathrm ds}
\newcommand{\dt}{\,\mathrm dt}
\newcommand{\norm}[1]{\lVert #1\rVert}
\newcommand{\ip}[2]{\langle #1,#2\rangle}
\newcommand{\diver}{\operatorname{div}}
\newcommand{\curl}{\operatorname{curl}}
\newcommand{\tr}{\operatorname{tr}}
\newcommand{\op}{\mathrm{op}}
\newcommand{\Id}{\mathrm{Id}}

\newcommand{\doi}[1]{\href{https://doi.org/#1}{doi:#1}}

\let\amsbibliography\thebibliography
\renewcommand{\thebibliography}[1]{%
  \amsbibliography{#1}%
  \setlength{\itemsep}{1.5pt}\setlength{\parsep}{0pt}\raggedright}

\newcommand{\appref}[2]{\hyperref[proof:#2]{Appendix~\ref*{#1}}}
\newcommand{\EE}{\mathbb E}

\numberwithin{equation}{section}
\newcommand{\Lsig}{L^2_\sigma}
\newcommand{\trans}{\mathcal T_U}
\newcommand{\action}{\mathcal J_\chi}
\newcommand{\eps}{\varepsilon}
\newcommand{\ten}[1]{{#1}^{\otimes 2}}
\newcommand{\A}{\mathcal A}
\newcommand{\K}{\mathcal K}
\newcommand{\dr}{\,\mathrm dr}
\newcommand{\dist}{\operatorname{dist}}
\newcommand{\pa}{\partial}
\title[A converse to the relative energy inequality]{A converse to the relative energy inequality\\ for incompressible Euler flows}
\author{Victor Armegioiu}
\address{Department of Mathematics, ETH Z\"urich}
\email{\href{mailto:victor.armegioiu@math.ethz.ch}{victor.armegioiu@math.ethz.ch}}
\date{}
\begin{document}
\lefthyphenmin=3 \righthyphenmin=3
\hyphenation{theorem lemma proposition corollary}
\begin{abstract}
We prove that for any divergence-free $u_0\in L^2(\T^d)$,
$d\ge2$, the incompressible Euler equations with initial datum
$u_0$ have a unique admissible weak solution if and only if
every such solution conserves energy. More generally, the
weighted relative energy inequalities characterize the strong
$L^2$ closure of the set of velocities attained by admissible
solutions at a prescribed time $t$ and give a variational formula
for the maximal loss $\MaxLoss(t)$ of kinetic energy at that time.

For stationary flows the vanishing of $\MaxLoss$ is equivalent
to an Osgood condition on the longitudinal velocity increments.
In two dimensions we prove uniqueness among all admissible
solutions under Yudovich's integral condition on the initial
vorticity alone. Stationary examples show that this condition
is sharp when only the growth of the $L^p$ norms of the initial
vorticity is prescribed.

For shear flows of bounded variation with jumps, we show that
$\MaxLoss'(0+)$ is four times the largest initial dissipation
rate of a single solution. For smooth closed vortex sheets in
the plane we prove that no admissible solution can exceed the
initial dissipation rate obtained by Mengual and Sz\'ekelyhidi.
\end{abstract}

\maketitle

\section{Introduction}

We consider the Cauchy problem for the incompressible Euler
equations on the torus $\T^d=(\R/\mathbb Z)^d$, $d\ge2$,
\begin{equation}\label{eq:euler}
 \partial_t u+\diver(u\otimes u)+\nabla p=0,\qquad
 \diver u=0,\qquad u|_{t=0}=u_0 .
\end{equation}
We denote by $\Lsig$ the space of divergence-free vector fields
in $L^2(\T^d)$ and call a distributional solution
$u\in C_w([0,\infty);\Lsig)$ of \eqref{eq:euler} \emph{admissible}
if
\begin{equation}\label{adm}
 E(u(t))\le E(u_0)\quad(t\ge0),\qquad
 E(w)=\tfrac12\norm w_2^2 .
\end{equation}
In their paper on admissibility criteria for the Euler
equations, De Lellis and Sz\'ekelyhidi~\cite{DLS} constructed
initial data for which infinitely many weak solutions conserve
energy while others dissipate it. They proposed to characterize
the initial data for which this occurs and to estimate the
maximal rate of dissipation for a given initial velocity.

To see how the two questions are related, write $E_0=E(u_0)$
and set
\begin{equation}\label{intro:M}
 \D_u(t)=E_0-E(u(t)),\qquad \MaxLoss(T)=\sup_u \D_u(T),
\end{equation}
where the supremum is over all global admissible solutions
from $u_0$ (for existence see Demmel and Wiedemann~\cite{DW}).
The maximal loss of kinetic energy $\MaxLoss(T)$ controls
the distance between any two such solutions $u_1,u_2$ at
time $T$.

Indeed, if the two velocities differ at $T$, the energy of
their arithmetic mean is strictly less than $E_0$ by convexity.
In taking the mean, however, we have lost the equation, and
if we approximate the mean weakly by solutions the entire
difference in energy may be accounted for by oscillations.
We prove in Theorem~\ref{rec} that at any one prescribed
time $T$ the mean is a \emph{strong} $L^2$ limit of velocities
of admissible solutions from $u_0$. The parallelogram identity
then gives
\begin{equation}\label{midpoint}
 \MaxLoss(T)\ge E_0-E\left(\frac{u_1(T)+u_2(T)}2\right)
       \ge\frac18\norm{u_1(T)-u_2(T)}_2^2 .
\end{equation}
\goodbreak
Conversely, a solution which has lost energy admits infinitely
many continuations, since \eqref{adm} allows the energy to
increase again up to its initial value. These continuations
still agree at the time of the loss, which accounts for the
left limit in the following theorem.

\begin{theorem}[Uniqueness and continuation]\label{unique}
The maximal loss $\MaxLoss$ is nondecreasing and right continuous.
For $T>0$ there is exactly one admissible solution on $[0,T]$ if and only if
$\MaxLoss(T-)=0$. In this case it conserves energy on $[0,T)$.

If an admissible solution $u$ on $[0,s]$ satisfies $E(u(s))<E_0$,
then for every $E(u(s))<K\le E_0$ it has an admissible continuation
of constant energy $K$ on $(s,\infty)$.
\end{theorem}

Thus the zero set of $\MaxLoss$ determines the interval of
uniqueness. To address the second question we must distinguish
the initial slope of $\MaxLoss$ from the largest initial
dissipation rate of a single solution. Since the supremum
in \eqref{intro:M} allows a different solution for each $T$,
the two rates can differ even for a flat vortex sheet.

\subsection*{A converse to the relative energy inequality}
Computing $\MaxLoss(T)$ amounts to minimizing the kinetic
energy over the strong $L^2$ closure of the velocities attained
at $T$. To describe this closure, observe that the arithmetic
mean of $u_1$ and $u_2$ satisfies the Euler equations with
an additional positive semidefinite stress in the momentum
flux. Allowing for such a stress and including its contribution
in the energy bound \eqref{adm} gives the usual notion of a
subsolution (Section~\ref{sec:rec}).

By Theorem~\ref{rec} the closure is precisely the weakly
compact convex set $\K_T$ of velocities attained at $T$ by
subsolutions. We shall characterize $\K_T$ by the inequalities
used to prove weak--strong uniqueness.

For a smooth comparison field $v$ and pressure $p$ on
$[0,T]\times\T^d$, with $\diver v=0$, set
\[
 R=\partial_t v+v\cdot\nabla v+\nabla p,\qquad
 Dv=\tfrac12(\nabla v+\nabla v^\top).
\]
Let $\eta$ be a smooth function of time such that
\begin{equation}\label{test}
           \eta(T)=1,\qquad H:=-\eta'\Id+2\eta Dv\succ0 .
\end{equation}
Then every admissible solution satisfies the relative energy inequality
\begin{equation}\label{ineq}
 E_0-E(u(T))+E(u(T)-v(T))\le\A_T(\eta,v,p),
\end{equation}
where
\begin{equation}\label{cost}
 \A_T(\eta,v,p)=\eta(0)E(u_0-v(0))
   +\frac12\int_0^T\!\int_{\T^d}\eta^2|H^{-1/2}R|^2\dx\dt .
\end{equation}
If $v$ is a classical solution with initial datum $u_0$ and
pressure $p$, the right hand side vanishes, giving the usual
weak--strong uniqueness theorem~\cite{DLS,Lions96} (see
also~\cite{BDLS} for measure-valued solutions).

Since the terms quadratic in $u(T)$ cancel, each inequality
\eqref{ineq} defines a half-space containing $\K_T$. Our main
result, Theorem~\ref{dual}, is that the intersection of these
half-spaces is precisely $\K_T$. In fact, for any smooth
solenoidal $f$ the best lower bound on $\ip{u(T)}f$ obtained
by taking $v(T)=f$ is sharp.

If we also allow $v(T)$ to vary, we can discard the relative
energy on the left of \eqref{ineq} and still obtain the best
possible bound on the energy loss,
\begin{equation}\label{intro:dual}
                     \MaxLoss(T)=\inf_{\eta,v,p}\A_T(\eta,v,p).
\end{equation}

For every maximizing sequence in \eqref{intro:M} and every
minimizing sequence in \eqref{intro:dual}, the velocities at
$T$ converge strongly in $L^2$ to the element of $\K_T$ of
least norm, even when no solution attains it. If $\MaxLoss(T)=0$,
the minimizing fields converge to the unique solution in $L^2$
uniformly in time by \eqref{intro:stop}.

Proposition~\ref{profile} gives an analogue of \eqref{intro:dual}
for the supremum of the rates $c$ for which a single solution
satisfies $\D_u(t)\ge ct$ throughout $[0,T]$.

\subsection*{Stationary flows}
If $U$ is stationary, uniqueness on any interval of positive
length implies uniqueness for all time. Thus by Theorem~\ref{unique}
either $\MaxLoss$ vanishes identically or it is positive for
all $T>0$. In the first case the minimizing fields in
\eqref{intro:dual} approximate $U$ subject to the strain bound
\eqref{test}, which suggests considering the longitudinal
velocity increment
\[
             \mathcal L_U(x,y)=(U(y)-U(x))\cdot\frac{y-x}{|y-x|}.
\]
For smooth $U$ this is the integral along $[x,y]$ of the
strain in the direction of $y-x$. For $U$ merely
square integrable we take the quadratic mean of the increments
over pairs of points in a ball and put
\begin{equation}\label{longavg}
 \omega_2(r)=\sup_{z\in\T^d}
 \left(\frac1{|B_r|^2}\iint_{B_r(z)^2}|\mathcal L_U(x,y)|^2\dx\dd y\right)^{1/2}.
\end{equation}
Here $U$ is extended periodically, $0<r<1/4$ and we set $1/0=+\infty$.

\begin{theorem}\label{main}
Let $U\in\Lsig$ be stationary and $T>0$. Then $u(t)=U$ is the
unique admissible solution on $[0,T]$ with initial velocity $U$
if and only if
\begin{equation}\label{osgood}
                 \int_0^{1/4}\frac{\dd r}{\omega_2(r)}=\infty .
\end{equation}
If $U$ is H\"older continuous one may replace $\omega_2$ by
the longitudinal modulus
\[
           \omega_\parallel(r)=\sup_{0<|x-y|\le r}|\mathcal L_U(x,y)|.
\]
If the integral is finite, there are infinitely many solutions in
$C([0,\infty);L^2)$ conserving energy and infinitely many with
strictly decreasing energy. They can be chosen pairwise distinct
at every positive time, and bounded if $U$ is bounded. Within each
family they may all have the same kinetic energy density, continuous
up to time zero if $|U|^2$ is continuous.
\end{theorem}

When \eqref{osgood} fails, denote the integral from $0$ to
$\delta$ by $H_U(\delta)$. Provided $H_U(\delta^2)$ and
$H_U(\delta)$ are comparable near zero, the least time needed
to reach relative energy $\delta$ is of order $H_U(\delta)$.
We obtain this rate of separation in both families, and in
the second the time needed to lose energy $\delta$ is of the
same order (Proposition~\ref{speed}).

For continuous $U$ the distance between two particle paths
$X,Y$ lifted to $\R^d$ satisfies
\begin{equation}\label{chord}
       \frac{\mathrm d}{\mathrm dt}|X-Y|=\mathcal L_U(X,Y)
                              \qquad(X\ne Y).
\end{equation}
If two distinct paths issue from the same point, it follows
from Osgood's criterion~\cite{AB,Osgood} that the integral of
$1/\omega_\parallel$ converges at zero. For a stationary
H\"older continuous velocity, Theorem~\ref{main} then gives
infinitely many admissible solutions of the Euler equations.

The converse fails even for a shear. In Section~\ref{geometry}
we compare a shear and a circular flow with the same speed
profile and unique particle paths. Only the circular flow is
unique among admissible solutions, since any rotation common
to both particles drops out of \eqref{chord}. Without the
H\"older assumption even two continuous shears with identical
longitudinal moduli at small scales can have different uniqueness
properties (Proposition~\ref{twoshears}).

For a time-dependent flow conserving energy, \eqref{osgood}
with the supremum of $\omega_2(r)$ over time implies uniqueness
and $L^2$ stability, including in the inviscid limit. Convergence
of the integral with the infimum over time suffices for
nonuniqueness (Proposition~\ref{upper}).

\subsection*{Yudovich's condition}
On $\T^2$ we can determine which bounds on the growth of
the $L^p$ norms of the initial vorticity $\omega_0=\curl u_0$
rule out any loss of energy. Following Taniuchi~\cite{Tan04},
for a nondecreasing function $\Theta:[2,\infty)\to[1,\infty)$ we put
\begin{equation}\label{yth}
 Y^\Theta=\left\{\omega:\sup_{p\ge2}
           \frac{\norm\omega_p}{\Theta(p)}<\infty\right\},
       \qquad I_\Theta=\int_2^\infty\frac{\dd p}{p\Theta(p)}.
\end{equation}
For $I_\Theta=\infty$, Yudovich~\cite{Yud63,Yud95} proved
uniqueness among solutions with vorticity bounded in $Y^\Theta$
(see also~\cite{CS24,DM} and Appendix~\ref{app:moments}).
By Proposition~\ref{upper} the Yudovich solution is in fact
unique among all admissible solutions from the same data.

For each $p>2$, Mengual~\cite{Mengual24} constructed a stationary
vortex in the plane with vorticity in $L^1\cap L^p$ admitting
infinitely many bounded admissible solutions. He asked whether
the same is possible in the Yudovich classes with
$I_\Theta<\infty$. We prove this on $\T^2$ for every such
class and show that a rearrangement of the vorticity can
restore uniqueness without changing the kinetic energy.

\begin{theorem}\label{planar}
Let $\Theta:[2,\infty)\to[1,\infty)$ be nondecreasing.
\begin{enumerate}
\item If $I_\Theta=\infty$, every solenoidal $u_0\in L^2(\T^2)$
with $\curl u_0\in Y^\Theta$ admits a unique admissible solution
on every finite time interval.
\item If $I_\Theta<\infty$, there are two mean-zero stationary
solutions $S,U$ on $\T^2$ with $\curl S,\curl U\in Y^\Theta$ and
\begin{equation}\label{match}
 \norm S_2=\norm U_2,\qquad
 |\{\curl S>\lambda\}|=|\{\curl U>\lambda\}|
 \quad\text{for every }\lambda\in\R .
\end{equation}
The field $S$ is a shear and is the unique admissible solution
with its initial value. The field $U$ has a saddle point and
admits both families of bounded solutions in Theorem~\ref{main}.

For every $T>0$, however, any weak solution $v\in L^\infty(0,T;L^2)$
with initial datum $U$ and
\[
                   \curl v\in L^2((0,T)\times\T^2)
\]
agrees with $U$ on $[0,T]$.
\end{enumerate}
\end{theorem}

Although the vorticities are equimeasurable, the strains satisfy
\begin{equation}\label{factor}
             cp\norm{DS}_p\le\norm{DU}_p\le Cp\norm{DS}_p
                         \qquad(p\text{ sufficiently large}).
\end{equation}
For a shear the strain is determined pointwise by the
vorticity, whereas at the saddle all four quadrants contribute
to compression in the same direction, as in the Bahouri--Chemin
patch~\cite{BC}. Letting the vorticity grow towards the saddle
gives the full factor $p$ in the Biot--Savart estimate for all
large $p$ at once (Section~\ref{sec:saddle}).

A particle may wait at the saddle for an arbitrary time before
leaving along the expanding axis. Its travel time to distance
$\delta$ is comparable to $H_U(\delta)$ and tends to zero more
slowly than any power of $\delta$ (Proposition~\ref{particle}).
Since the lower bound on the time of separation in
Proposition~\ref{speed} is uniform over all admissible solutions,
both their $L^2$ distance from $U$ and the maximal loss
$\MaxLoss$ vanish to infinite order at zero.

It follows from Theorem~\ref{planar}\,\textup{(ii)} that smooth
Euler flows and Navier--Stokes flows with vanishing viscosity
converge to $U$ in $C([0,T];L^2)$ if their initial velocities
converge to $U$ in $L^2$ with uniformly bounded enstrophy.
Convergence of the initial vorticities in $L^2$ then gives
convergence in $C([0,T];H^1)$ (Corollary~\ref{cor:riglimit}).

For examples of nonuniqueness with vorticity bounds throughout
the evolution see Vishik~\cite{VishikI,VishikII} and~\cite{ABCDGJK}
for the forced equations, and Bru\`e, Colombo and Kumar~\cite{BCK},
Choi~\cite{Choi}, Coiculescu~\cite{Co,CoII} and Hou, Qin, Song
and Zhang~\cite{HQp,HQSZ26} for the unforced equations.

\subsection*{Stability and the inviscid limit}
Let $u$ be as in Theorem~\ref{planar}\,\textup{(i)}. For fixed
bounds on $E(u_0)$ and the $Y^\Theta$ norm of $\curl u_0$
there is a common modulus of continuity $\Phi_T$ such that
for any Leray--Hopf solution $v$ of viscosity $\nu$,
\[
 \sup_{0\le t\le T}\norm{v(t)-u(t)}_2^2
      +\nu\int_0^T\norm{\nabla v}_2^2\dt
 \le \Phi_T\big(\norm{v(0)-u_0}_2^2+\nu\big).
\]
Omitting the viscous terms gives the estimate for every
admissible Euler solution $v$.

In any dimension the same estimate holds under a sharp growth
condition on the $L^p$ norms of the strain (Theorem~\ref{strain}),
with $\nu^{2\beta/(1+\beta)}$ in place of $\nu$ on the right
for $u$ bounded in $H^\beta$, $0<\beta\le1$.
If $Du\in L^1_tL^{\exp}_x$, the Sobolev regularity follows
from the equation itself. We prove that
$u\in C([0,T];W^{1,p})$ for every finite $p$ and obtain the
estimate with $\beta=1$ and a power modulus depending on $u$
(Theorem~\ref{thm:main}, cf.~\cite{DRIS23}).

\subsection*{Initial dissipation at vortex sheets}
The saddle shows that $\MaxLoss(t)$ can be positive for every
$t>0$ and still have zero initial slope. For a shear
$u_0(x)=U(x_2)e_1$ with $U\in BV(\T)$, Theorem~\ref{flat:rates}
gives
\begin{equation}\label{intro:loss}
 \max_u\liminf_{t\downarrow0}\frac{\D_u(t)}t
   =\frac14\lim_{T\downarrow0}\frac{\MaxLoss(T)}T
   =\frac1{48}\sum_y |U(y+)-U(y-)|^3 .
\end{equation}
The maximum is attained by a solution for which the limit
exists. Thus whenever there is a jump, allowing the solution
to depend on $T$ increases the initial rate by a factor of
four. For a single solution, part of the energy lost by the
mean flow goes into the fluctuations which transport momentum
across the sheet, whereas at a prescribed time we can approximate
the mean flow itself strongly in $L^2$ by Theorem~\ref{rec}.
For a nonconstant finite step profile a single solution
realizes the smaller rate on a short interval in which no
solution attains $\MaxLoss(T)$ for $T>0$ (Remark~\ref{nonattainment}).

In Sz\'ekelyhidi's construction for a flat sheet~\cite{Sze}
the largest dissipation rate is approached when the mixing
zone expands at half the maximal speed. By varying this
speed for smooth closed sheets in the plane, Mengual and
Sz\'ekelyhidi~\cite{Sheet} obtained the same coefficient $1/48$
and asked whether a single solution could dissipate energy
faster. We prove that for a sheet of strength $\gamma$
supported on $\Gamma$,
\begin{equation}\label{intro:curve}
       \sup_u\liminf_{t\downarrow0}\frac{\D_u(t;1)}t
          =\frac1{48}\int_\Gamma|\gamma|^3\ds .
\end{equation}
Here $\D_u(t;1)$ denotes the total dissipation up to time $t$
and the supremum is over all globally admissible solutions in
the sense of~\cite{Sheet}. We assume a sheet structure only at
the initial time. The upper bound holds also locally and allows
for nonzero circulation, in which case the kinetic energy is
infinite (Theorem~\ref{c:curve}).

\subsection*{Organization of the paper}
To recover the terminal velocity in Section~\ref{sec:rec}
we continue the subsolution beyond $T$ with trace energy
$E(u(T))$. Averaging forward in time as in~\cite{DW} then
preserves even a loss confined to the single time $T$.
We can thus minimize over subsolutions and apply a duality
argument of Brenier~\cite{Brenier} to prove \eqref{intro:dual}
in Section~\ref{sec:sep}.

In Section~\ref{sec:long} we deduce the necessity of
\eqref{osgood} from the strain bounds on a minimizing sequence
in \eqref{intro:dual}. For the converse we add the energy loss
to the relative energy. The sum is continuous even when the
energy jumps, so we can estimate the time it takes to double
and change the scale of mollification at each doubling.

To construct solutions separating at this rate we redistribute
momentum by means of a positive stress before applying convex
integration (Sections~\ref{construction} and~\ref{smooth}).
In Section~\ref{sec:work} we express the maximal work of the
stress in terms of approximation by fields of bounded strain. The resulting
criterion distinguishes the two shears in Section~\ref{geometry}.

We construct the saddle in Section~\ref{sec:saddle} and
rearrange its vorticity into a shear of equal energy in
Section~\ref{sec:arrange}. To prove uniqueness at finite
enstrophy we estimate the $L^1$ distance between vorticities,
allowing for different initial velocities of the same mean
(Section~\ref{sec:selection}). By transporting H\"older test functions
and using a local bound on the variation of the truncations
of the reference vorticity, we can replace $p$ by $\sqrt p$
in Yudovich's integral.

In Section~\ref{sec:fixed} we adapt the doubling argument
to strain bounds integrable in time. For exponentially integrable
strain we recover Sobolev regularity by transporting the velocity
as a one-form and taking the curl only after integration in time.

Averaging the momentum equation parallel to the sheet gives
both rates in \eqref{intro:loss} (Section~\ref{sec:flat}).
For a curved sheet we transport the linear profiles of the flat
case with the initial normal velocity and use them as comparison
fields (Section~\ref{sec:curved}).

\goodbreak

\section{Recovery of the terminal velocity}\label{sec:rec}
If $u_1,u_2$ are two admissible solutions with the same initial
datum, their arithmetic mean satisfies a linear conservation law
with momentum flux $(u_1^{\otimes2}+u_2^{\otimes2})/2$. The identity
\[
 \frac{u_1^{\otimes2}+u_2^{\otimes2}}2
   -\left(\frac{u_1+u_2}2\right)^{\otimes2}
       =\frac14(u_1-u_2)^{\otimes2}
\]
shows that the difference is positive semidefinite and that half
the integral of its trace is $\tfrac18\norm{u_1-u_2}_2^2$.
Following~\cite{DLS09,DLS}, we regard the momentum flux as an
independent unknown.

A \emph{subsolution} on $[0,T]$ is a pair consisting of
$u\in C_w([0,T];\Lsig)$ and a symmetric matrix measure $P=P_t\dt$
such that
\begin{equation}\label{rel}
 \begin{gathered}
  \partial_t u+\PP\diver P=0,\qquad u(0)=u_0,\\
  P_t\succeq u(t)^{\otimes2}\dx,\qquad
  e_P(t):=\tfrac12\tr P_t(\T^d)\le E_0\quad\text{a.e.}
 \end{gathered}
\end{equation}
Here $\PP$ is the Leray projection. Since the velocity is
weakly continuous, the almost everywhere bound
$E(u(t))\le e_P(t)\le E_0$ gives $E(u(t))\le E_0$ at every
time, just as in \eqref{adm}. The positive semidefinite measure
$P_t-u(t)^{\otimes2}\dx$ is called the Reynolds stress.
Its trace has total mass $2(e_P(t)-E(u(t)))$, so that if
$E(u)=e_P$ a.e.\ the stress vanishes and $u$ solves
\eqref{eq:euler}.

In the formulation of Eiter and Lasarzik~\cite[\S4.2]{EL},
the trace energy $e_P$ is bounded above by a nonincreasing
function. Taking this function equal to $E_0$ gives \eqref{rel}.
For the equivalence of the stress, energy-variational and
measure-valued formulations on bounded Lipschitz domains
see~\cite[Theorem~3.5]{ELW}.

We denote by $\K_T$ the set of all $u(T)$ arising from pairs
satisfying \eqref{rel}.

\begin{theorem}[Recovery at a prescribed time]\label{rec}
The set $\K_T$ is nonempty, weakly compact and convex. It is the
strong $L^2$ closure of the velocities attained at $T$ by
admissible weak solutions of \eqref{eq:euler}.

More precisely, for each subsolution $(u,P)$ there are global
admissible solutions $u_j$ with $u_j(0)=u_0$ such that
\begin{align}
 u_j &\longrightarrow u\quad\text{in } C([0,T];L^2_w),&
 u_j(T)&\longrightarrow u(T)\quad\text{in }L^2,\label{strong}\\
 u_j^{\otimes2}\dx\dt &\stackrel{*}{\rightharpoonup}P,&
 E(u_j)&\longrightarrow e_P\quad\text{in }L^1(0,T).\label{flux}
\end{align}
\end{theorem}

Applying the theorem to the arithmetic mean gives \eqref{midpoint}.
Moreover, since $E$ attains its minimum on $\K_T$,
\begin{equation}\label{max}
                   \MaxLoss(T)=E_0-\min_{y\in\K_T}E(y).
\end{equation}
Notice that the limit of the energies at $T$ in \eqref{strong}
is $E(u(T))$, even if the kinetic energy drops only at this
one time, whereas the limit in $L^1(0,T)$ in \eqref{flux}
includes the contribution of the stress
(cf.~\cite[\S1.3]{DW}).

It is worth comparing Theorem~\ref{rec} with the result of
Sz\'ekelyhidi and Wiedemann~\cite[Theorem~2]{SW}. If one allows
the initial data to vary and converge strongly to $u_0$, one
can prescribe the entire generalized Young measure generated by
the sequence. Here we prescribe only the first two moments, but
require $u_j(0)=u_0$ for every $j$.

Allowing small changes of the initial datum also makes it
possible to obtain nonuniqueness in H\"older classes. On $\T^3$
the data giving rise to infinitely many admissible $C^\alpha$
solutions are dense in $\Lsig$, as shown by Daneri and
Sz\'ekelyhidi~\cite{DS} for $0<\alpha<1/5$ and by Daneri, Runa
and Sz\'ekelyhidi~\cite{DRS} for the full range $0<\alpha<1/3$.
For the prescription of decreasing energy profiles under
roughness and intermittency assumptions on $u_0$, see~\cite{CZZ}.

\subsection*{Compactness and existence}
The class of subsolutions is compact for convergence of the
velocities in $C([0,T];L^2_w)$ and weak$^*$ convergence of the flux
measures. Indeed, for a smooth solenoidal $\varphi$,
\eqref{rel} gives
\[
 |\ip{u(t)-u(s)}\varphi|
       \le 2E_0|t-s|\norm{D\varphi}_\infty .
\]
Testing against a countable dense family and using the uniform
energy bound, we can therefore extract a subsequence converging
in $C([0,T];L^2_w)$. After a further extraction the fluxes converge
weakly$^*$ to a measure $P$ whose trace has time marginal bounded
by $2E_0\dt$. For any continuous positive semidefinite matrix
field $B$ we have by lower semicontinuity
\[
 \int_0^T\!\int u\cdot Bu\dx\dt
    \le\liminf_j\int_0^T\!\int u_j\cdot Bu_j\dx\dt
    \le\int B:\dd P .
\]
Thus the matrix inequality is preserved in the limit. Convexity
follows by testing this inequality in any direction $\xi$ and
using the convexity of $u\mapsto(u\cdot\xi)^2$, all the other
constraints being affine.

To obtain a global subsolution it suffices now to apply this
compactness argument on successive finite intervals to the
Fourier Galerkin approximations. Indeed, these conserve the energy
of the projected initial datum and satisfy the estimate above
for every trigonometric test once all its frequencies have been
retained. As in the measure-valued formulation of DiPerna and
Majda~\cite{DPM}, both oscillations and concentrations in the
quadratic flux are accounted for by $P$. In particular, testing
the convergence of the fluxes against $\chi(t)\Id$ for arbitrary
smooth $\chi$ gives $e_P(t)=E_0$ a.e.

We can thus continue any subsolution beyond a given time $s$
with constant trace energy $E(u(s))$ by starting the Galerkin
scheme at $u(s)$ and joining the two subsolutions at $s$,
where their weak traces agree.

\subsection*{Approximation with fixed initial datum}
The advantage of this continuation is that any average of
$e_P$ taken to the right of $T$ equals $E(u(T))$, whereas a
symmetric average retains some of the excess energy if $e_P$
stays strictly above $E(u(T))$ as $t\uparrow T$. We shall
therefore use the following variant of a lemma of Demmel and
Wiedemann~\cite[Lemma~3]{DW}, proved in
\appref{appendix}{averaging}.

\begin{lemma}[Forward averaging]\label{forward}
Let $(u,P)$ satisfy \eqref{rel} on $[a,\infty)$ with initial
value $u(a)$ and energy bound $E_0$. Suppose that
\begin{equation}\label{slack}
   P_t-u(t)^{\otimes2}\dx\succeq \rho(t)\Id\dx
   \qquad\text{for a.e. }t>a,
\end{equation}
where $\rho$ is positive and nondecreasing. Then there are weak
Euler solutions with trace $u(a)$ converging to $u$ in
$C([a,b];L^2_w)$ and satisfying \eqref{flux} on $[a,b]$ for
every $b>a$.

At each $t>a$ their energies are weighted averages of $e_P$
over $(t,t+h(t))$, where $h>0$ tends uniformly to zero along
the sequence. If $e_P$ is continuous and nonincreasing on
$(a,\infty)$, we may instead prescribe $e_P$ itself as their energy.
\end{lemma}

\begin{proof}[Proof of Theorem~\ref{rec}]
Continue $(u,P)$ beyond $T$ with trace energy $E(u(T))$. If
\eqref{slack} holds with $a=0$, Lemma~\ref{forward} gives the
desired conclusion, since at $T$ we have convergence both
weakly and in norm. To reduce the general case to the lemma, let
\[
             a=\inf\{t\ge0:E(u(t))<E_0\}.
\]
On $[0,a)$ we have $E(u)=E_0$, so the stress vanishes a.e.
and $u$ already solves Euler there. We may thus assume $a<\infty$.
We construct an auxiliary subsolution of trace energy $E_0$
which agrees with $u$ up to time $a$ and satisfies \eqref{slack}
afterwards.

Whenever $E(u(s))<E_0$, we may follow the given pair up to $s$
and continue it with trace energy $E(u(s))$. Adding a spatially
constant multiple of $\Id$ to the flux raises the trace energy
to $E_0$ throughout. After $s$ the added stress is
\[
                 \frac2d\big(E_0-E(u(s))\big)\Id\dx .
\]
If $E(u(a))<E_0$ we take $s=a$. Otherwise choose $s_j\downarrow a$
with $E(u(s_j))<E_0$ and take a convex combination of the
corresponding pairs with all coefficients strictly positive.
The sum of the lower bounds just obtained, each extended by
zero to the left of $s_j$ and multiplied by its coefficient,
is positive and nondecreasing on $(a,\infty)$.

We now take the convex combination of the original and the
auxiliary subsolution with coefficients $1-\theta$ and $\theta$,
respectively, $0<\theta<1$. By convexity, \eqref{slack} holds
with lower bound $\theta\rho$. The solutions of
Lemma~\ref{forward} can be joined to $u$ at $a$ and thus
agree with $u$ at $T$ if $T\le a$. If $T>a$, the trace energy
of the convex combination is constant to the right of $T$, whence
\[
         E(u_\theta(T))=(1-\theta)E(u(T))+\theta E_0
\]
for every solution $u_\theta$ so obtained. Letting $\theta$
tend to zero and taking a diagonal sequence gives weak convergence
of the velocities and both limits in \eqref{flux}. At $T$ the
norms also converge, so the convergence is strong. The assertion
about the closure follows since $\K_T$ is weakly compact and
contains every admissible terminal velocity.
\end{proof}

\begin{proof}[Proof of Theorem~\ref{unique}]
Although $\D_u$ need not be nondecreasing, any loss at a time
$s$ can be retained at all later times. Indeed, applying
Theorem~\ref{rec} with initial datum $u(s)$ we obtain a
continuation whose energy never exceeds $E(u(s))$. Thus
$\MaxLoss(t)\ge\D_u(s)$ for $t>s$, and taking the supremum
over $u$ gives $\MaxLoss(t)\ge\MaxLoss(s)$.

For right continuity, let $t_j\downarrow t$ and choose
subsolutions $(u_j,P_j)$ attaining the minimum in \eqref{max}
at $t_j$. Extending them to a common interval by the Galerkin
construction and passing to a subsequence, we obtain by
compactness a subsolution $(u,P)$ with
$u_j(t_j)\rightharpoonup u(t)$, also when $t=0$. Hence
\[
 \lim_j\MaxLoss(t_j)\le E_0-E(u(t))\le\MaxLoss(t).
\]

To prescribe a constant energy $K\in(E(u(s)),E_0]$ after $s$,
we add $\tfrac2d(K-E(u(s)))\Id$ to the flux of a Galerkin limit
starting from $u(s)$. The resulting pair has trace energy $K$
and satisfies \eqref{slack}, so that Lemma~\ref{forward} gives
the desired continuation without changing $u$ up to time $s$.

If $\MaxLoss(s)>0$ for some $s<T$, we can therefore choose a
solution with a loss at $s$ and vary $K$ to obtain infinitely
many solutions on $[0,T]$. Conversely, if $\MaxLoss$ vanishes
on $(0,T)$, then any two solutions, extended globally, conserve
energy on $[0,T)$ and agree there by \eqref{midpoint}, hence
also at $T$ by weak continuity.
\end{proof}

\section{The relative energy inequality and its converse}\label{sec:sep}
For an admissible solution $u$ and a smooth solenoidal field
$v$ the relative energy $E(u-v)$ need not be continuous in time.
It is for this reason that we retain the loss $\D_u$ in
\eqref{ineq}. Indeed, in the sum $E(u-v)+\D_u=E_0-\ip uv+E(v)$
the kinetic energy of $u$ cancels, leaving an absolutely
continuous function whose derivative we can compute by testing
\eqref{eq:euler} with $v$,
\begin{equation}\label{intro:balance}
 \frac{\mathrm d}{\mathrm dt}\big(E_0-\ip uv+E(v)\big)
      =\ip R{v-u}-\int_{\T^d} Dv:(v-u)^{\otimes2}\dx .
\end{equation}
We multiply by a weight $\eta$ satisfying \eqref{test} in
order to absorb the last term. Since $\diver v=0$, taking
the trace in \eqref{test} gives $\eta'<0$, so we can discard
$\eta'\D_u$ to obtain
\[
 \frac{\mathrm d}{\mathrm dt}\Big[\eta\big(E_0-\ip uv+E(v)\big)\Big]
 \le \eta\ip R{v-u}-\frac12\int_{\T^d}(v-u)\cdot H(v-u)\dx .
\]
Completing the square and integrating up to $T$ proves
\eqref{ineq}. If $U$ conserves energy, stopping the integration
at any $t\le T$ with the same weight gives
\begin{equation}\label{intro:stop}
                 \eta(t)E(U(t)-v(t))\le\A_T(\eta,v,p).
\end{equation}
In particular, if $\MaxLoss(T)=0$, every minimizing sequence in
\eqref{intro:dual} converges to $U$ in $L^2$ uniformly in time,
since $\eta\ge1$.

For the converse we fix $v(T)=f$ and use the same cancellation
once more. The only quantity on the left of \eqref{ineq} which
then depends on $u$ is the scalar product $\ip{u(T)}f$.

\begin{theorem}[A converse to the relative energy inequality]\label{dual}
For every $u_0\in\Lsig$ and $T>0$ the identity \eqref{intro:dual}
holds. A velocity $y\in\Lsig$ belongs to $\K_T$ if and only if
\begin{equation}\label{half}
              E_0-E(y)+E(y-v(T))\le\A_T(\eta,v,p)
\end{equation}
for every smooth triple $(\eta,v,p)$ with $\eta=\eta(t)$,
$\diver v=0$ and \eqref{test}. For each smooth
$f\in\Lsig$ the best inequality with $v(T)=f$ is sharp,
\begin{equation}\label{support}
 \inf_{\substack{\eta,v,p\\v(T)=f}}\A_T(\eta,v,p)
       =E_0+E(f)-\min_{y\in\K_T}\ip y f .
\end{equation}
For every $z\in\Lsig$ we also have
\begin{equation}\label{distance}
 E_0-\tfrac12\dist_{L^2}(z,\K_T)^2
    =\inf_{\eta,v,p}\big(\A_T(\eta,v,p)+\ip{v(T)}z\big).
\end{equation}
\end{theorem}

We first prove \eqref{support} by adapting the duality argument
of Brenier~\cite[preprint, Theorem~4.3]{Brenier}, extended by
Vorotnikov~\cite{Vorotnikov} to a class of quadratic evolution
equations. The multiplier associated with the trace constraint
in \eqref{rel} will give rise to the weight $\eta$. We then
deduce \eqref{distance} by projection onto $\K_T$.

\subsection*{The constraint on the trace}
For later use we allow the upper bound $E_0$ in \eqref{rel} to
depend on time. Given a bounded nonnegative measurable function
$a(t)$, let $\K_T(a)$ denote the set of terminal velocities
obtained with $e_P\le a$ a.e. As in Section~\ref{sec:rec} this
set is convex and weakly compact, though possibly empty. For
$F\in L^2$ and a continuous positive definite symmetric matrix
field $H$ we put
\begin{equation}\label{quad}
 \mathcal Q(F,H)=\sup_{\xi\in\Lsig}
   \left\{\ip F\xi-\tfrac12\int \xi\cdot H\xi\dx\right\}.
\end{equation}

\begin{lemma}\label{separate}
For each smooth $f\in\Lsig$ we have
\begin{equation}\label{master}
 \sup_{y\in\K_T(a)}\{-\ip y f\}
 =\inf_{\substack{Z,\lambda\\ Z(T)=f}}\!
 \left\{-\ip{Z(0)}{u_0}
       +\int_0^T\big(\lambda a+\mathcal Q(\partial_t Z,H)\big)\dt\right\},
\end{equation}
where $Z$ is smooth and solenoidal, $\lambda$ is smooth in time
and $H=\lambda\Id+2DZ\succ0$. Both sides are $-\infty$ when
$\K_T(a)$ is empty.
\end{lemma}

\begin{proof}
We may impose the trace constraint as an equality, since adding
$2(a-e_P)\Id\dx\dt/d$ to the flux does not change the projected
momentum equation. We introduce a vector multiplier for that
equation and a scalar multiplier for the trace, retaining the
matrix inequality $P\succeq u^{\otimes2}\dx\dt$ throughout.

Let $P$ be a finite symmetric matrix measure on the closed
cylinder and $u\in L^2(0,T;\Lsig)$, subject only to the matrix
inequality. For a smooth solenoidal field $Z$ and a smooth
scalar $\lambda(t)$ we define
\begin{align*}
 \mathcal I(Z,\lambda)
 &=\int_0^T\ip{\partial_t Z}u\dt+\int DZ:\dd P+\ip{Z(0)}{u_0}\\
 &\quad+\tfrac12\int\lambda\tr\dd P-\int_0^T\lambda a\dt .
\end{align*}
For a subsolution of trace energy $a$ this expression reduces
to $\ip{u(T)}{Z(T)}$. To see the converse, fix $(u,P)$ and
minimize $-\mathcal I$ over all tests with $Z(T)=f$, without
as yet imposing a sign condition on $H$. Since we may add
arbitrary multiples of any variation with zero terminal value,
the infimum is $-\infty$ unless $\mathcal I$ vanishes on all
such variations.

Taking $Z=0$ in the variations gives the trace marginal $2a\dt$.
Thus $P=P_t\dt$ and $u\in L^\infty_tL^2_x$. The remaining
variations give, for smooth solenoidal $\varphi$,
\[
  \ip{u(t)}\varphi=\ip{u_0}\varphi+\int_0^t\!\int D\varphi:\dd P_s\ds .
\]
This determines the weakly continuous representative with
the required initial trace. Hence maximizing the infimum gives
the left side of \eqref{master}.

If we reverse the order of optimization and fix $Z,\lambda$
with $H\succ0$, the flux enters only through
$-\frac12\int H:\dd P$. The maximum for given $u$ is thus attained
at $P=u^{\otimes2}\dx\dt$, and taking the supremum in $u$ gives
\[
                   \int_0^T\mathcal Q(\partial_t Z,H)\dt
\]
by \eqref{quad} and the evenness of $\mathcal Q$ in its first
argument. Here we may maximize separately at each time, since
the operators $\xi\mapsto\PP(H\xi)$ on $\Lsig$ have uniformly
bounded inverses depending continuously on time and hence the
maximizers form an $L^2$ field. We have thus obtained the
expression in braces in \eqref{master}.

To interchange the extrema it suffices that one choice of
multipliers give compact upper level sets of $-\mathcal I$
(see \appref{app:interval}{interchange}). For $Z(t)=f$ and
$\lambda$ constant and large enough that $H\succeq\Id$, we have
\[
 -\mathcal I(Z,\lambda)\le
 -\ip f{u_0}+\lambda\int_0^T a\dt-\tfrac12\int\tr\dd P .
\]
The trace mass controls $\norm u_{L^2_{t,x}}^2$ and the mass
of $P$. Compactness follows from weak closedness of the
matrix inequality as in Section~\ref{sec:rec}.

Finally, any test with finite supremum has $H\succeq0$, since
we may add a positive rank-one atom to the flux at any point.
Increasing $\lambda$ by $\delta>0$ makes $H$ positive definite
and increases the supremum by at most $\delta\int_0^T a\dt$.
\end{proof}

Two elementary properties of $\mathcal Q$ will allow us to
recognize the momentum equation in the dual problem. The first
is the effect of translating $\xi$ by $\zeta\in\Lsig$ in
\eqref{quad},
\begin{equation}\label{q:translate}
 \mathcal Q(F,H)=\ip F\zeta-\tfrac12\int \zeta\cdot H\zeta\dx
                       +\mathcal Q(F-H\zeta,H).
\end{equation}
The second accounts for the pressure. Since $\xi$ is solenoidal
we may add any gradient to $F$ without changing $\mathcal Q$,
and the first variation in \eqref{quad} gives
\begin{equation}\label{pressure}
 \mathcal Q(F,H)=\min_{p\in H^1(\T^d)}
           \tfrac12\int |H^{-1/2}(F+\nabla p)|^2\dx .
\end{equation}
Indeed, at the maximizer $\xi$ the difference $H\xi-F$ is a
gradient and $\xi$ is orthogonal to all gradients. After
integration in time we may take the infimum over smooth
pressures by density in $L^2_t H^1_x$.

\begin{proof}[Proof of Theorem~\ref{dual}]
Comparing $\lambda\Id+2DZ$ in Lemma~\ref{separate} with
$H$ in \eqref{test} suggests writing $\lambda=-\eta'$ and
$Z=\eta v$. To keep the terminal value $v(T)=f$, we therefore
set
\[
 \eta(t)=1+\int_t^T\lambda(s)\ds,\qquad Z=\eta v .
\]
Since $\tr DZ=0$, positivity implies $\lambda>0$. This change of
variables identifies the admissible pairs $(Z,\lambda)$ with
the pairs $(\eta,v)$ of \eqref{test}. With $H=\lambda\Id+2DZ$
and $\zeta=-v$, \eqref{q:translate} reads
\[
 \mathcal Q(\partial_t Z,H)
 =-\frac{\mathrm d}{\mathrm dt}\big(\eta E(v)\big)
      +\mathcal Q\big(\eta(\partial_t v+v\cdot\nabla v),H\big).
\]
Indeed the multiples of $\eta'v$ cancel, $\int v\cdot Dv\,v\dx=0$
and $2Dv\,v=v\cdot\nabla v+\nabla(|v|^2/2)$. By \eqref{pressure}
the last quadratic form yields the integral in \eqref{cost} upon
minimizing over the pressure, since $\eta\nabla p=\nabla(\eta p)$
and $\eta>0$.

Integration of the derivative contributes $-E(f)$ at $T$.
At zero, using $\eta(0)=1+\int_0^T\lambda\dt$, we find
\[
 \eta(0)E(v(0))-\ip{Z(0)}{u_0}+E_0\int_0^T\lambda\dt
    =\eta(0)E(u_0-v(0))-E_0 .
\]
Consequently \eqref{master} gives
\begin{equation}\label{support:a}
 E_0+E(f)+\sup_{y\in\K_T(a)}\{-\ip y f\}
  =\inf_{\substack{\eta,v,p\\v(T)=f}}
       \left(\A_T+\int_0^T(-\eta')(a-E_0)\dt\right).
\end{equation}
Taking $a=E_0$ gives \eqref{support}. To deduce the
characterization of $\K_T$, recall that \eqref{half} holds
throughout $\K_T$ by Theorem~\ref{rec}. Conversely, given a point
outside $\K_T$ we can strictly separate it from $\K_T$ by a
smooth solenoidal field $f$, since $\K_T$ is bounded and such
fields are dense in $\Lsig$. For this choice of $f$,
\eqref{support} shows that the point violates \eqref{half}.

For the distance formula we use the projection $y_z$ of $z$
onto $\K_T$. After adding $\ip{f}{z}$ to \eqref{support} and
subtracting $E_0$, we minimize over $f$ using the bound
\[
 E(f)-\min_{y\in\K_T}\ip{y-z}f
 \ \ge\ E(f)-\ip{y_z-z}f
       = E(f-(y_z-z))-E(y_z-z).
\]
By the projection inequality $\ip{y-y_z}{y_z-z}\ge0$ we have
equality at $f=y_z-z$, which we may approximate by smooth fields
by continuity. This proves \eqref{distance} and, on taking $z=0$
and recalling \eqref{max}, also \eqref{intro:dual}.
\end{proof}

In the case $z=0$, let $y_*$ be the point of $\K_T$ nearest the
origin. Expanding $E(u(T))$ about $y_*$ and using
$\ip{u(T)-y_*}{y_*}\ge0$ gives the first of the following
inequalities. The second follows by retaining the square in
the estimate above.
\begin{align*}
 E(u(T)-y_*)&\le \MaxLoss(T)-\D_u(T),\\
 E(v(T)-y_*)&\le\A_T-\MaxLoss(T).
\end{align*}
Thus $u_j(T)$ and $v_j(T)$ converge strongly to $y_*$ for
every maximizing sequence $u_j$ of solutions and every
minimizing sequence $v_j$ of comparison fields.

\subsection*{Bounds throughout an interval}
Let $g$ be nondecreasing and right continuous on $[0,T]$ with
$g(0)=0<g(T)$. We consider the inequality $\D_u(t)\ge cg(t)$
for all $t\in[0,T]$ and determine the supremum of the constants
$c$ for which it holds for some admissible solution $u$.
\begin{proposition}\label{profile}
With the tests of Theorem~\ref{dual},
\begin{equation}\label{cap}
 \sup\{c\ge0:\exists u,\ \D_u(t)\ge c g(t)\ \forall t\in[0,T]\}
     =\inf_{\eta,v,p}\frac{\A_T}{\int_{(0,T]}\eta\dd g}.
\end{equation}
\end{proposition}
\begin{proof}
The condition $\D_u\ge cg$ amounts to bounding the energy by
$b=E_0-cg$. We may assume $b(T)\ge0$, as is seen by taking
$v=p=0$ and letting $\eta$ tend to one in \eqref{cap}.
For subsolutions we must impose two bounds,
\[
         e_P\le b\quad\text{a.e.},\qquad E(u(T))\le b(T).
\]
The first bound alone would miss a jump of $g$ at $T$.
With $a=b$ in \eqref{support:a}, we minimize over $f$ as in
the projection argument with $z=0$. Adding $b(T)-E_0$ to
both sides gives
\[
 \sup_{e_P\le b}\big(b(T)-E(u(T))\big)
        =\inf_{\eta,v,p}\left(\A_T-c\int_{(0,T]}\eta\dd g\right),
\]
since $\int_{(0,T]}\eta\dd g=g(T)-\int_0^T\eta' g\dt$.
If $\K_T(b)$ is empty both sides are $-\infty$ by \eqref{support:a}.
By compactness the left side is nonnegative precisely when
some subsolution satisfies both bounds. Thus the infimum in
\eqref{cap} is the largest $c$ allowed by subsolutions, and in
particular bounds the supremum over Euler solutions from above.

To pass from subsolutions to solutions we extend $b$ constantly
beyond $T$ and continue the subsolution with trace energy
$E(u(T))$. Adding a multiple of $\Id$ to the flux, we may assume
that the trace energy is $b$ throughout. The convex combination
used in the proof of Theorem~\ref{rec} then has trace energy
$(1-\theta)b+\theta E_0$. Since this function is nonincreasing,
each forward average is bounded by its value at the starting
time, even at a jump. On the interval left unchanged the same
bound follows from the right by weak lower semicontinuity. We
have therefore obtained a solution with $\D_u\ge(1-\theta)cg$
everywhere on $[0,T]$, which proves \eqref{cap} on letting
$\theta\downarrow0$.
\end{proof}

In particular, for $g=\mathbf1_{\{T\}}$ the denominator in
\eqref{cap} is $\eta(T)=1$ and we recover \eqref{intro:dual}.

\smallskip\noindent\emph{Prescription of the energy.}
Suppose that for some positive nondecreasing function $\rho$
on $(0,T]$ the two bounds hold in the stronger form
\[
         e_P(t)\le b(t)-\rho(t)\quad\text{a.e.},\qquad
         E(u(T))\le b(T)-\rho(T).
\]
In this situation we can dispense with the convex combination.
Extend $b$ and $\rho$ constantly beyond $T$ and continue the
subsolution as above. Raising the trace energy to $b$ now adds
at least $(2\rho/d)\Id$ to the stress. By Lemma~\ref{forward}
we obtain a solution with $E(u(t))\le b(t)$ for all $t$ and
$E(u(T))=b(T)$, since the trace energy is constant beyond $T$.
For continuous $b$ we may prescribe $E(u(t))=b(t)$ throughout
$[0,T]$. In particular, if a subsolution satisfies the original two
bounds with $b(t)=E_0-ct$, $c>0$, then for each $0\le c'<c$
there is an admissible solution with $\D_u(t)=c't$ on $[0,T]$.

\section{Longitudinal increments and uniqueness}\label{sec:long}

The elementary estimate below will be used in both directions
of Theorem~\ref{main}. For $U\in\Lsig$ write
\[
                        \Omega_U(r)=\frac{\omega_2(r)}r .
\]
For smooth $v$, integration along $[x,y]$ gives
$|\mathcal L_v(x,y)|\le |x-y|\norm{Dv}_\infty$, since only the
symmetric part of the gradient contributes. By the triangle
inequality, $|\mathcal L_U(x,y)|$ is bounded by the sum of
this quantity and $|U-v|(x)+|U-v|(y)$. Taking the quadratic
mean over $x,y\in B_r(z)$ and dividing by $r$, we obtain
\begin{equation}\label{segments}
 \Omega_U(r)\le C_d\left(\norm{Dv}_\infty+
             r^{-1-d/2}\norm{U-v}_2\right).
\end{equation}

\begin{proof}[Necessity in Theorem~\ref{main}]
If $U$ is unique on $[0,T]$, then $\MaxLoss(T)=0$ since $U$
conserves energy. Thus for every $a>0$ we can find a triple
$(\eta,v,p)$ in \eqref{intro:dual} with $\A_T(\eta,v,p)<a$,
and by \eqref{intro:stop} and \eqref{test} we have at every time
\[
       \eta E(U-v)\le a,\qquad
       \norm{Dv}_\infty\le C_d\frac{-\eta'}{\eta}.
\]
Indeed, $Dv$ has trace zero, so a lower bound on its eigenvalues
also bounds them from above.

On substituting in \eqref{segments} we have to estimate the
sum of $-\eta'/\eta$ and $(a/(\eta r^{d+2}))^{1/2}$. We would
like this sum to be bounded by a multiple of $r'/r$, so that
we can integrate with respect to $r$. Since the first term
is already a logarithmic derivative, we take the second to
be $1/t$, i.e.\ we set
\[
                 r(t)^{d+2}=\frac{a t^2}{\eta(t)} .
\]
As $\eta$ decreases to one, $r$ increases from zero to
$(aT^2)^{1/(d+2)}$, which we take smaller than $1/4$. Thus
\[
 \frac{\omega_2(r(t))}{r(t)}
      \le C_d\left(\frac1t-\frac{\eta'}{\eta}\right)
      \le C_d\,\frac{r'(t)}{r(t)} .
\]
Changing variables we obtain
\begin{equation}\label{moving}
              T\le C_d\int_0^{(aT^2)^{1/(d+2)}}
                               \frac{\dd r}{\omega_2(r)} .
\end{equation}
Since $a$ can be arbitrarily small, the integral must diverge.
\end{proof}

The same proof gives \eqref{moving} for any conserving solution
$U(t)$ if we take the minimum of $\omega_2(r)$ over time and
$a>\MaxLoss(T)$ with $(aT^2)^{1/(d+2)}<1/4$.

For the converse we shall need an estimate in the other
direction. Although $\mathcal L_U(x,y)$ involves only one
component of $U(y)-U(x)$, it controls the entire error of
mollification for a divergence-free field, provided the
mollifier is radial.

\begin{lemma}\label{radial}
Let $\varphi$ be a fixed smooth radial probability density
supported in $B_{1/2}$, nonincreasing in the radius, and
$\varphi_r(x)=r^{-d}\varphi(x/r)$. For $0<r<1/4$ the field
$b=\varphi_r*U$ satisfies
\begin{equation}\label{local}
 \norm{Db}_\infty+
 \frac1r\sup_z\left(\frac1{|B_r|}\int_{B_r(z)}|U-b|^2\dx\right)^{1/2}
 \le C \Omega_U(r).
\end{equation}
\end{lemma}

\begin{proof}
Write $F(x,y)=(U(y)-U(x))\cdot(y-x)$. By radial symmetry
$-\nabla\varphi_r(h)=g(h)h$ with $0\le g\le Cr^{-d-2}$.
We claim that
\begin{align*}
 b(x)-U(x)&=\int g(h)h F(x,x+h)\dd h,\\
 2(Db)_{ij}(z)&=-\iint g(h)g(k)h_i k_j F(z+h,z+k)\dd h\dd k .
\end{align*}
For the first identity we test $\diver_h(U(x+h)-U(x))=0$
against $h_i\varphi_r(h)$. Differentiating $h_i$ gives
$b_i(x)-U_i(x)$, while differentiating $\varphi_r$ gives the
term containing $F$. For the second identity we expand
$F(z+h,z+k)$ and integrate first in $k$ in the terms depending
only on $h$, and conversely, so that these terms vanish by
symmetry. The two mixed terms give the two derivatives in the
symmetric gradient, since $\int g(h)h_i h_j\dd h=\delta_{ij}$
and $\int g(h)h_i U_j(z+h)\dd h=\partial_i b_j(z)$.

In both formulas the endpoints are at distance at most $r$,
so $|F|\le r|\mathcal L_U|$. Cauchy--Schwarz in the second gives
the strain bound directly. In the first it gives
\[
 |b(x)-U(x)|^2\le Cr^{-d}\int_{B_{r/2}}|\mathcal L_U(x,x+h)|^2\dd h .
\]
Averaging in $x$ over $B_{r/2}(z)$ puts both endpoints in
$B_r(z)$. A covering gives \eqref{local}.
For fractional Korn inequalities in terms of projected differences
see~\cite{MS,SM19}.
\end{proof}

We shall also use Korn's inequality for solenoidal fields,
\begin{equation}\label{korn}
 \norm{\nabla b}_p\le C_{d,p}\norm{Db}_p,\qquad 1<p<\infty .
\end{equation}
It follows from $\Delta b=2\diver Db$ and the boundedness of
the Riesz transforms. In particular, writing $\bar U$ for the
spatial mean, we have
\begin{equation}\label{meanbound}
 \norm{U-\bar U}_2\le\norm{U-b}_2+C_d\norm{Db}_2\le C_d\Omega_U(r)
\end{equation}
by Poincar\'e's inequality and \eqref{korn}, after averaging
\eqref{local} over the centres. Thus for nonconstant $U$ we have
a positive lower bound independent of $r$.

For $U\in C^\alpha$, $0<\alpha\le1$, we can now replace the
averages in the integral test by pointwise increments. Since
$\omega_2(r)\le\omega_\parallel(2r)$, we need only estimate
$\omega_\parallel$ in terms of $\omega_2$. Given a segment of
length at most $r$, we mollify on the finer scale $s=r^{1/\alpha}$
so that the error at either endpoint is at most
$[U]_{C^\alpha}r$. Integrating $\xi\cdot Db\,\xi$ along the
segment in its direction $\xi$ gives
\begin{equation}\label{longcompare}
 \frac{\omega_\parallel(r)}r\le 2[U]_{C^\alpha}+C \Omega_U(r^{1/\alpha}).
\end{equation}
For nonconstant $U$ we may absorb the first term on the right
by \eqref{meanbound} and change variables using $\dd r/r=\alpha\ds/s$.
For constant $U$ both integrals are infinite.

\subsection*{An estimate for the time of separation}\label{uniqueness}

Let $U\in C([0,T];\Lsig)$ now be a conserving Euler solution,
$u_0=U(0)$ and $E_0=E(u_0)$. At each scale we use the largest
increments to bound the strain of a smooth approximation and
the smallest to construct a second solution. Accordingly we put
\[
 \Omega_+(r)=\max_{0\le t\le T}\Omega_{U(t)}(r),\qquad
 \Omega_-(r)=\min_{0\le t\le T}\Omega_{U(t)}(r).
\]
Both extrema are continuous in $r$ for $0<r<1/4$. Indeed, after
rescaling to the unit ball the averages in \eqref{longavg}
depend continuously on time, centre and radius by continuity of
translations and dilations in $L^2_{\rm loc}$.

\begin{proposition}\label{upper}
Let $U$ be as above.
\begin{enumerate}
\item If
$\displaystyle\int_0^{1/4}\frac{\dd r}{r\Omega_+(r)}=\infty$,
then $U$ is the unique admissible solution on $[0,T]$ from
$U(0)$. Moreover, if $u_n$ are admissible Euler solutions or
Leray--Hopf solutions with viscosities $\nu_n\to0$ and
$u_n(0)\to U(0)$ in $L^2$, then
\[
 \sup_{0\le t\le T}\norm{u_n(t)-U(t)}_2^2+
 \nu_n\int_0^T\norm{\nabla u_n}_2^2\dt\longrightarrow0 .
\]
\item If
$\displaystyle\int_0^{1/4}\frac{\dd r}{r\Omega_-(r)}<\infty$,
then $U(0)$ admits infinitely many global energy-conserving
solutions and infinitely many with strictly decreasing energy,
all in $C([0,\infty);L^2)$.
\end{enumerate}
\end{proposition}

We prove \textup{(i)} here and \textup{(ii)} in
Sections~\ref{construction} and~\ref{smooth}. The proof of
\textup{(i)} consists in estimating from below the time it takes
the relative energy, suitably modified, to double. This permits
a different choice of mollification radius at each doubling.

Let $u$ be a Leray--Hopf solution with viscosity $\nu$, or an
admissible Euler solution if $\nu=0$. We allow $u(0)\ne U(0)$.
Since $E(U-u)$ may jump, we add the loss of energy of $u$ as in
Section~\ref{sec:sep}. Setting $w=U-u$, we obtain
\[
 X=E(w)+E(u(0))-E(u)=E(u(0))-E(U(0))+\ip U w .
\]
The last expression is continuous, since $U$ is strongly and
$w$ weakly continuous. Moreover
\begin{equation}\label{eq:Xcontrol}
 X(t)\ge E(w(t))+\nu\int_0^t\norm{\nabla u}_2^2\ds,\qquad
 X(0)=E(w(0)).
\end{equation}
As usual, terms multiplied by $\nu$ are omitted in the Euler case.

For a level $r$ reached by $X$ denote the first hitting time by
$t_r$. We shall estimate the length of
\[
       I_r=[t_{r/2},t_r],\qquad 2X(0)<r\le\max_{[0,T]}X .
\]
Between the endpoints of $I_r$ the scalar product $\ip U w$
increases by $r/2$, while $\norm w_2\le\sqrt{2r}$ throughout
$I_r$. Thus replacing $U$ by $b=\varphi_\ell*U$ in the scalar
product changes the increment by at most
$2\sqrt{2r}\sup_{I_r}\norm{U-b}_2$. We claim that if
$0<\ell<1/4$ and
\begin{equation}\label{scalechoice}
 \sup_{I_r}\big(\norm{U-b}_2+\ell\norm{\nabla b}_2\big)
           \le c\sqrt r,\qquad \nu\le\ell\sqrt r ,
\end{equation}
with $c$ sufficiently small, then
\begin{equation}\label{crossing}
                 1\le C\int_{I_r}\Omega_{U(t)}(\ell)\dt .
\end{equation}
We leave $\ell$ unspecified since in Section~\ref{sec:fixed}
we shall choose it using a Sobolev bound.

Indeed, \eqref{scalechoice} ensures that the pairing $\ip b w$
still increases by at least $r/4$. To compute this increase we
test the difference of the equations against $b$. This is
legitimate since $U^{\otimes2}$ is continuous in time in $L^1$,
so the Euler equation makes $b$ continuously differentiable in
time as well as smooth in space. We obtain
\[
 \frac{\dd}{\dt}\ip b w=-\int_{\T^d}Db:w^{\otimes2}\dx
       +\ip{\partial_t b+2\PP((Db)U)}w+\nu\ip{\nabla b}{\nabla u}.
\]
With $\Omega=\Omega_{U(t)}(\ell)$, \eqref{local} gives
$\norm{Db}_\infty\le C\Omega$. The same longitudinal increments
control the error in the middle term. We prove in
\appref{app:work}{covariance} that
\begin{equation}\label{three}
 \norm{\partial_t b+2\PP((Db)U)}_2
    \le C\Omega\big(\norm{U-b}_2+\ell\norm{\nabla b}_2\big).
\end{equation}
Thus each of the first two terms is bounded by $Cr\Omega$.
For the viscous term we use Young's inequality and absorb a
fraction of the dissipation in \eqref{eq:Xcontrol}. Indeed
\[
 \nu\norm{\nabla b}_2^2\le C r\norm{Db}_2\le Cr\Omega
\]
by \eqref{scalechoice} and \eqref{korn}. Integrating gives
\[
             r/4\le r/8+Cr\int_{I_r}\Omega\dt ,
\]
as claimed.

To sum the estimates over all levels, observe that for fixed
$t$ the condition $t\in I_r$ implies
$\max_{s\le t}X(s)\le r\le2\max_{s\le t}X(s)$. The set of such
$r$ therefore has measure at most $\log 2$ with respect to
$\dd r/r$. By Fubini, for $a\ge0$ and
$2X(0)\le\lambda<\delta\le\max_{[0,T]}X$,
\begin{equation}\label{levels}
 \int_\lambda^\delta\!\left(\int_{I_r}a(t)\dt\right)
             \frac{\dr}r\le(\log 2)\int_0^{t_\delta}a(t)\dt .
\end{equation}

\begin{proof}[Proof of Proposition~\ref{upper}\,\textup{(i)}]
If $U(0)$ is constant, conservation of the mean and of energy
gives $U(t)=U(0)$ and $X(t)=X(0)$. Otherwise $\Omega_-$ is
bounded away from zero by \eqref{meanbound}.

Suppose $X$ reaches a level $\delta$ with
\[
          \lambda:=\max\{2X(0),\nu^{2/3}\}<\delta<1/4 .
\]
For $\lambda<r\le\delta$ we take $\ell=r$, so that
$\nu\le\ell\sqrt r$ reduces to $r\ge\nu^{2/3}$. By \eqref{local}
and \eqref{korn} the left hand side of the first inequality
in \eqref{scalechoice} is at most $Cr\Omega_+(r)$. We can
therefore either apply \eqref{crossing} or, if this inequality
fails, use the bound $1/\Omega_+(r)\le C\sqrt r$ directly.
In either case
\[
          \frac1{\Omega_+(r)}\le C\big(|I_r|+\sqrt r\big).
\]
Integrating and using \eqref{levels} we obtain
\begin{equation}\label{passagebound}
 \int_\lambda^\delta\frac{\dd r}{r\Omega_+(r)}
                           \le C(t_\delta+\sqrt\delta).
\end{equation}
For fixed $\delta$ the left hand side tends to infinity as
$\lambda\downarrow0$. Hence $X$ cannot reach any positive
level when $\lambda=0$, and tends uniformly to zero as
$\lambda\to0$. Both conclusions follow from \eqref{eq:Xcontrol}.
\end{proof}

\begin{remark}[Positive stresses]\label{posstress}
Under the divergence assumption of Proposition~\ref{upper}\,\textup{(i)}
we also have uniqueness for
\[
 \partial_t u+\PP\diver(u^{\otimes2}\dx+S_t)=0,\qquad
 E(u(t))+\tfrac12\tr S_t(\T^d)\le E(U(0))
\]
with $u\in C_w([0,T];\Lsig)$, $u(0)=U(0)$ and $S_t$ a weakly
measurable family of positive semidefinite matrix measures.
Indeed $P_t=u^{\otimes2}\dx+S_t$ gives a subsolution. By
Theorem~\ref{rec} the velocity $u$ is a weak limit of admissible
solutions from $U(0)$, all of which coincide with $U$ on $[0,T]$.
Thus $u=U$ and conservation of energy forces $S_t=0$ a.e.
\end{remark}

For stationary $U$ this proves sufficiency in Theorem~\ref{main}.

\section{Construction of the subsolution}\label{construction}

Under the hypothesis of Proposition~\ref{upper}\,\textup{(ii)},
\eqref{moving} gives, for each $T>0$, a solution which loses
energy at $T$. As the solution may depend on $T$, this tells us
little about the evolution of its energy. To obtain the two
families in Theorem~\ref{main} we shall construct a single
subsolution whose trace energy lies strictly below $E_0$ at
almost every positive time.

The idea is to retain a fraction $1-\theta(t)$ of $U$ and of
its flux, starting with $\theta(0)=0$, and to lower the energy
by redistributing the remaining momentum. Since
$\partial_t((1-\theta)U)=(1-\theta)\partial_tU-\theta'U$,
this amounts to solving a momentum equation for $w$ with
source $\theta'U$. We seek a subsolution of the form
\begin{equation}\label{mix}
 V=(1-\theta)U+w,\qquad P_t=(1-\theta)U^{\otimes2}\dx+R_t+S_t .
\end{equation}
Here $R$ denotes the flux associated with $w$ and $S$ an
additional positive stress. If $e_R\le\theta E_0-h$ and
$e_S\le\sigma$, then $e_P\le E_0-h+\sigma$, so that the total
energy lies below $E_0$ whenever $h>\sigma$. To estimate the
contribution of $S$ to the momentum equation tested against a
smooth solenoidal field $v$, let $\kappa(v)$ denote the maximal
rate of compression of $v$,
\begin{equation}\label{compression}
             \kappa(v)=\max_{x,|\xi|=1}(-\xi\cdot Dv(x)\xi).
\end{equation}
For $e_S(t)\le\sigma$ we then have
$-\int Dv:\dd S_t\le2\sigma\kappa(v)$, which accounts for
the second term on the right of \eqref{mixcondition} below.

\begin{lemma}\label{mixing}
Let $\theta,h,\sigma$ be nonnegative absolutely continuous functions
on $[0,T]$, with $\theta(0)=h(0)=0$ and $0<\theta\le1$ on $(0,T]$.
Suppose $\theta$ is nondecreasing and, for a.e.\ $t$ and every
smooth solenoidal $v$,
\begin{equation}\label{mixcondition}
             h'\le\theta' E(U-v)+2\sigma\kappa(v).
\end{equation}
Then there is a subsolution of the form \eqref{mix} with trace
bound $E_0-h+\sigma$ in place of $E_0$ in \eqref{rel}. More precisely,
\begin{equation}\label{smallpart}
 \partial_t w+\PP\diver(R+S)=\theta' U,\qquad
 \diver w=0,\qquad w(0)=0,
\end{equation}
and for a.e.\ $t>0$
\begin{equation}\label{mixbounds}
 R_t\succeq\frac{w^{\otimes2}}\theta\dx,\qquad
 e_R\le\theta E_0-h,\qquad S_t\succeq0,\qquad e_S\le\sigma.
\end{equation}
In particular $E(V(t))\le E_0-h(t)$ at every time.
\end{lemma}

\begin{proof}
It suffices to solve \eqref{smallpart}--\eqref{mixbounds}.
Indeed the momentum equation follows by adding the equation
for $(1-\theta)U$, and convexity gives $P_t\succeq V^{\otimes2}\dx$.
The same convexity gives
\[
 E(V)\le (1-\theta)E_0+\frac{E(w)}{\theta}
       \le (1-\theta)E_0+e_R\le E_0-h
\]
a.e., hence everywhere by weak lower semicontinuity.

For $b=\theta E_0-h$, the choice $v=0$ in \eqref{mixcondition}
gives $b'\ge0$. Optimizing instead over positive multiples of
$Z$ gives
\[
 \theta'\ip UZ\le2\sqrt{\theta'b'}\sqrt{E(Z)}+2\sigma\kappa(Z).
\]
We shall realize the two terms on the right by the momentum
$w$ and the stress $S$, respectively.

The triples $(w,R_t\dt,S_t\dt)$ satisfying \eqref{mixbounds}
with $w\in L^2(0,T;\Lsig)$ form a compact convex set for weak
convergence of $w$ and weak$^*$ convergence of the measures
on the closed cylinder. Indeed the trace bounds control both
time marginals and the constraint $\theta R\succeq w^{\otimes2}\dx\dt$
is weakly closed. By separation it suffices to show that for
every smooth solenoidal $Z$ with $Z(T)=0$,
\[
 \sup_{w,R,S}\left\{-\int_0^T\ip{\partial_t Z}w\dt
                 -\int DZ:\dd(R+S)\right\}
             \ge\int_0^T\theta'\ip ZU\dt .
\]
Indeed, equality for all tests with a single triple gives
\eqref{smallpart}, including the initial trace, and the equation
then determines a weakly continuous representative of $w$.

We are now free to choose a different triple $(w,R,S)$ for
each test $Z$. Taking $w$ proportional to $Z$ makes the
contribution of $w^{\otimes2}/\theta$ vanish by incompressibility,
leaving us to choose the factor of proportionality so that
integration by parts in time produces $\sqrt{\theta'b'}$.
Thus, with $A(t)=\int_0^t\sqrt{\theta'b'}\ds$, we set
\[
             w=A\,\frac Z{\sqrt{E(Z)}},\qquad
             R_t=\frac{w^{\otimes2}}\theta\dx ,
\]
with $w=0$ when $Z=0$. This is admissible since
$A^2\le\theta b$ by Cauchy--Schwarz. Integration by parts gives
\[
       -\int_0^T\ip{\partial_t Z}w\dt
            =-2\int_0^T A\,(\sqrt{E(Z)})'\dt
            =2\int_0^T\sqrt{\theta'b'}\sqrt{E(Z)}\dt .
\]
For the remaining term we concentrate $S_t$ where the contraction
is greatest, in a direction of maximal contraction. Taking the
best point and direction on successively finer finite nets gives
measurable choices approaching the supremum
$2\int_0^T\sigma\kappa(Z)\dt$. This proves the claim.
\end{proof}

\subsection*{Choice of the radius}
The endpoint error in \eqref{segments} is proportional to
$\sqrt{E(U-v)/r^{d+2}}$. Using $x\le 1+x^2$ and
$\norm{Dv}_\infty\le C_d\kappa(v)$ gives
\begin{equation}\label{segmentcost}
 \Omega_U(r)\le C_d\left(1+\kappa(v)+\frac{E(U-v)}{r^{d+2}}\right).
\end{equation}
To deduce \eqref{mixcondition} from \eqref{segmentcost},
multiply the latter by $a=\theta r^{d+2}$. Up to a dimensional
constant, the coefficients of $E(U-v)$ and $\kappa(v)$ are
then $\theta$ and $a$, respectively. With $h=4a$ and
$\sigma=a/2$ it will thus suffice, for $\Omega_-(r)$ large,
to have $\theta'\ge\theta$ and $a'/a$ sufficiently small
compared with $\Omega_-(r)$. Taking $\theta$ to be a power
of $r$ makes both logarithmic derivatives multiples of $r'/r$.
Accordingly we put
\begin{equation}\label{weights}
          \theta=r^m,\qquad a=\theta r^{d+2},\qquad
                         r'=c_*r\Omega_-(r).
\end{equation}
Here $m\ge d+2$ is fixed, to be chosen larger for bounded data.
By hypothesis the time needed to reach $r$,
\begin{equation}\label{clock}
              t(r)=c_*^{-1}\int_0^r\frac{\ds}{s\Omega_-(s)},
\end{equation}
is finite. By inclusion of balls $\Omega_-(s)\le2^{d+1}\Omega_-(r)$
for $r/2\le s\le r$, so $\Omega_-(r)\to\infty$ as $r\downarrow0$.

For $c_*$ small enough that $8C_d(m+d+2)c_*\le1$, we define
$r(t)$ by inverting \eqref{clock} on a short interval $[0,t_*]$
and keep the radius constant thereafter. Since $\Omega_-$ tends
to infinity, by shortening this interval we can arrange both
\[
           \Omega_-(r)\ge2C_d,\qquad
           \theta'/\theta=mc_*\Omega_-(r)\ge1 .
\]
Thus we can absorb the constant in \eqref{segmentcost} and obtain
\[
 4a'=4(m+d+2)c_*a\Omega_-
    \le a\kappa(v)+\theta E(U-v)\le a\kappa(v)+\theta'E(U-v).
\]
This proves \eqref{mixcondition} with $h=4a$ and $\sigma=a/2$.
After $t_*$ it holds because $a$ and $\theta$ are constant.
Both functions are Lipschitz up to zero by
$\Omega_-(r)\le Cr^{-1-d/2}\norm{u_0}_2$.
Lemma~\ref{mixing} now gives a subsolution with
\begin{equation}\label{budget}
                    e_P(t)\le E_0-\tfrac72 a(t).
\end{equation}
For stationary $U$ we apply the lemma on arbitrarily long intervals
and take a diagonal limit as in Section~\ref{sec:rec}, retaining
the decomposition and bounds of Lemma~\ref{mixing}. In the
time-dependent case we continue from $V(T)$ by a Galerkin limit.
This preserves \eqref{budget} since $E(V(T))\le E_0-4a(T)$
and $a$ is constant after $t_*\le T$.

\section{Energy and separation of the solutions}\label{smooth}

There is still room in \eqref{budget} to regularize the
subsolution before applying the construction of De Lellis and
Sz\'ekelyhidi~\cite{DLS}. Indeed, even if the trace energy
increases by $a/2$ we have $e_P\le E_0-3a$. The difficulty for
bounded stationary data is to keep the flux uniformly bounded
as $t\downarrow0$, when $a(t)$ tends to zero. We shall therefore
first mollify $w$ and its flux on a coarser spatial scale.

\begin{lemma}\label{regularize}
There are continuous fields $V_*,P_*$ on $(0,\infty)\times\T^d$
with $P_*$ symmetric and $V_*(t)\to u_0$ in $L^2$ at zero,
such that
\begin{equation}\label{linear}
 \begin{gathered}
  \partial_t V_*+\PP\diver P_*=0,\qquad \diver V_*=0,\\
  P_*\succeq V_*^{\otimes2},\qquad
  \frac12\int_{\T^d}\tr P_*(t,x)\dx\le E_0-3a(t).
 \end{gathered}
\end{equation}
For stationary $U\in L^\infty$ the flux can be taken bounded.
If in addition $|U|^2$ is continuous we can also require uniform convergence
of $\tr P_*(t)$ to $|U|^2$ as $t\downarrow0$.
\end{lemma}

We give the proof and the periodic version of the construction in
\appref{appendix}{regularization}.
For other constructions of subsolutions see~\cite{Sze,Mengual24,DW}.

\begin{proof}[Conclusion of the construction]
We may now prescribe any continuous energy loss $\D$ with
$0\le\D(t)\le a(t)$. Indeed, adding a multiple of the identity
to the flux changes only the pressure. With $e_{P_*}$ as in
\eqref{rel}, we set
\begin{equation}\label{prescribe}
 P=P_*+\frac2d\big(E_0-\D-e_{P_*}\big)\Id,\qquad
 \bar e=\tfrac12\tr P .
\end{equation}
By \eqref{linear} the quantity in parentheses is at least $2a$
and tends to zero at the origin, since $e_{P_*}\ge E(V_*)\to E_0$.
Thus $P-V_*^{\otimes2}\succeq(4a/d)\Id$ and
$\int_{\T^d}\bar e\dx=E_0-\D$.

For the conserving family we take $\D=0$, and for the
dissipative family $\D(t)=(1-\tfrac12e^{-t})a(t)$, so that the
loss continues to increase strictly even after $a$ has become
constant.

Since all the solutions in either family have the same kinetic
energy density, we distinguish them by their scalar products
with $u_0$. Indeed, $u_0$ is nonconstant because
$\Omega_{u_0}(r)\ge\Omega_-(r)\to\infty$, so we can perturb
$V_*$ in a solenoidal direction which varies $\ip{u_0}{V_*}$
while keeping $\tr P$ fixed. By Corollary~\ref{distinct} in
\appref{appendix}{realization} there are infinitely many
solutions $v\in C([0,\infty);L^2)$ with $|v|^2=2\bar e$
for which the numbers $\ip{u_0}{v(t)}$ are pairwise distinct
at each $t>0$ and satisfy
\begin{equation}\label{pairtest}
                    |\ip{u_0}{v(t)-V_*(t)}|\le a(t) .
\end{equation}
The additional conclusions for bounded stationary data follow
from Lemma~\ref{regularize} since $|v|^2=\tr P$.
\end{proof}

\subsection*{Time of separation}\label{passage}
For stationary $U$ let
\begin{equation}\label{first}
           \tau_v(\delta)=\inf\{t\ge0:E(v(t)-U)\ge\delta\}
\end{equation}
be the first passage time of an admissible solution $v$ from $U$,
with $\inf\emptyset=\infty$. The pairing in \eqref{pairtest}
controls the separation even for solutions which conserve energy.
Indeed, $\ip U{U-V_*}=E_0-E(V_*)+E(U-V_*)\ge3a$ by
\eqref{linear}. Hence in both families
\begin{equation}\label{sep}
 E(v(t)-U)=\ip U{U-v(t)}-\D_v(t)\ge 2a(t)-\D_v(t)\ge a(t).
\end{equation}

To compare \eqref{sep} with the lower bound on passage times
in \eqref{passagebound}, introduce
\[
 H_U(\delta)=\int_0^\delta\frac{\dd r}{\omega_2(r)}
      =\int_{\log(1/\delta)}^\infty\frac{\dd p}{\Omega_U(e^{-p})},
             \qquad 0<\delta\le e^{-2}.
\]
In the construction \eqref{clock} this integral measures the
time to reach radius $r$, whereas the corresponding separation
in \eqref{sep} is bounded below by $a=r^{m+d+2}$. Thus the
two bounds involve $H_U$ evaluated at different powers of
$\delta$. To make them comparable it suffices to compare
$H_U(\delta^2)$ with $H_U(\delta)$
(cf.~\cite{Kelliher11} for the particle comparison).

\begin{proposition}\label{speed}
Suppose $U$ is stationary, $H_U(e^{-2})<\infty$ and for some $c_0>0$
\begin{equation}\label{tailregular}
             H_U(\delta^2)\ge c_0 H_U(\delta)
                  \quad\text{for all sufficiently small }\delta>0.
\end{equation}
Then $\tau_v(\delta)\ge c H_U(\delta)$ for every admissible
solution from $U$ and all small $\delta>0$. In both families
constructed above, $\tau_v(\delta)\le C H_U(\delta)$ and
\[
             ct\le H_U(E(v(t)-U))\le Ct\qquad(t\downarrow0).
\]
For the family with strictly decreasing energy the last bounds
hold also with $\D_v(t)$ in place of $E(v(t)-U)$.
\end{proposition}
\begin{proof}
By monotonicity and iteration of \eqref{tailregular},
$H_U(\delta^b)$ is comparable to $H_U(\delta)$ for each fixed
$b>0$. Starting at a fixed small level and successively squaring
it also gives $H_U(\delta)\ge c(\log(1/\delta))^{-C}$.

If $X=\ip U{U-v}$ has reached $\delta$ by time $t$,
\eqref{passagebound} with lower limit zero gives
$H_U(\delta)\le C(t+\sqrt\delta)$. The preceding lower bound
allows us to absorb $\sqrt\delta$. Since $X$ is continuous,
starts at zero and dominates $E(v-U)$, this proves the lower
bound on $\tau_v$.

Conversely, by \eqref{clock}, $a$ reaches $\delta$ at time
$c_*^{-1}H_U(\delta^{1/(m+d+2)})$, comparable to $H_U(\delta)$.
This proves the upper bound by \eqref{sep}. Applying the two
estimates at levels $a(t)$ and $X(t)$ gives
\[
       ct\le H_U(a(t))\le H_U(E(v(t)-U))\le H_U(X(t))\le Ct .
\]
In the dissipative family $a/2\le\D_v\le a$, so the last
assertion follows again from \eqref{tailregular}. In particular
the time to lose energy $\delta$ in this family is also comparable
to $H_U(\delta)$.
\end{proof}

\section{Work of a positive stress}\label{sec:work}

The right hand side of \eqref{mixcondition} has a simple
interpretation in terms of the work done by a positive stress.
Suppose we let the force $-\PP\diver Q$ act alone on $U$ for
one unit of time, where $Q$ is a positive semidefinite matrix
measure with $\tfrac12\tr Q(\T^d)\le s$. The resulting velocity
is $U-\PP\diver Q$. We shall see that the largest possible
decrease in kinetic energy is just the infimum in $v$ of the
right hand side of \eqref{mixcondition} with $\theta'=1$
and $\sigma=s$. This relates the work of $Q$ to the error of
approximation of $U$ by fields of bounded strain. For $U\in\Lsig$
and $s\ge0$ put
\begin{equation}\label{work}
             \mathcal W_U(s)=\inf_v\{E(U-v)+2s\kappa(v)\},
         \qquad \varepsilon_U(L)=\inf_{\kappa(v)\le L}E(U-v).
\end{equation}
Both infima are over smooth solenoidal fields, with $\kappa$ as in
\eqref{compression}. The constraint $\kappa(v)\le L$ amounts to
$Dv\succeq-L\Id$.
For $s\ge0$ let
\begin{equation}\label{p}
 \mathcal F_s=\{\PP\diver Q\in L^2: Q\succeq0,\ \tfrac12\tr Q(\T^d)\le s\},
\end{equation}
where $Q$ ranges over symmetric matrix measures. This is a closed
convex set by weak$^*$ compactness of the stresses. For smooth
solenoidal $v$, integration by parts gives
\begin{equation}\label{polar}
          \sup_{f\in\mathcal F_s}\ip v f=2s\kappa(v).
\end{equation}
Equality is approached by mollifying a rank-one stress of mass
$2s$ concentrated at a point of greatest contraction and oriented
along the corresponding eigendirection.
\begin{proposition}\label{spatial}
For $U\in\Lsig$ and $s>0$,
\begin{equation}\label{two}
 \max_{f\in\mathcal F_s}\{E(U)-E(U-f)\}
        =\mathcal W_U(s)=\inf_{L\ge0}\{\varepsilon_U(L)+2sL\}.
\end{equation}
\end{proposition}
\begin{proof}
For $f\in\mathcal F_s$ and smooth solenoidal $v$ we have
\[
 E(U)-E(U-f)=E(U-v)+\ip v f-E(U-f-v)\le E(U-v)+2s\kappa(v).
\]
If $f_*$ is the projection of $U$ onto $\mathcal F_s$, the
choice $v_*=U-f_*$ makes the last square vanish and gives
$\sup_{f\in\mathcal F_s}\ip{v_*}f=\ip{v_*}{f_*}$.
It remains to approximate $v_*$ by smooth fields. Convolution
with an even mollifier preserves $\mathcal F_s$, whence
\[
 2s\kappa(v_{*,\ell})
   =\sup_{f\in\mathcal F_s}\ip{v_*}{f_\ell}
   \le\ip{v_*}{f_*}.
\]
Using $v_{*,\ell}$ in \eqref{work} and letting $\ell\downarrow0$
gives $\mathcal W_U(s)\le E(f_*)+\ip{v_*}{f_*}=E(U)-E(U-f_*)$.
The last equality in \eqref{two} follows by first fixing a bound
on $\kappa(v)$.
\end{proof}

Being an infimum of affine functions of nonnegative slope,
$\mathcal W_U$ is concave and nondecreasing. Smooth approximation gives
$\mathcal W_U(0)=0$ and continuity at zero. Moreover
$\mathcal W_U(s)>0$ for $s>0$ unless $U$ is constant, by
\eqref{segments} and \eqref{meanbound}. For the analogous
maximization with an additional bound on the force see
\appref{app:work}{force}.

\subsection*{Comparison with a conserving solution}
Choosing $\theta$ linear in time in \eqref{mixcondition} relates
the work of a stress at each instant to the loss of energy
over an interval.

\begin{proposition}\label{w:loss}
Let $U$ be a conserving solution on $[0,T]$ with $U(0)=u_0$ and let
$h\ge0$ be absolutely continuous, with $h(0)=0$ and
\[
                     h'(t)\le\mathcal W_{U(t)}(h(t))
                         \quad\text{for a.e. }t .
\]
Then $\MaxLoss(t)\ge h(t)/t$ for $0<t\le T$. Moreover there is
a single subsolution $(V,P)$ on $[0,T]$ such that for every $t$
\[
       \ip{U(t)}{U(t)-V(t)}\ge E_0-E(V(t))\ge h(t)/T .
\]
\end{proposition}
\begin{proof}
With $\theta(t)=t/T$ and both $h$ and $\sigma$ in
Lemma~\ref{mixing} equal to $h(t)/T$, our hypothesis is
precisely \eqref{mixcondition} by \eqref{work}. The lemma
gives the energy bound, and the pairing exceeds the loss by
$E(U-V)$. Thus \eqref{max} gives the assertion at $T$.
The same argument applies on every shorter interval.
\end{proof}

In \appref{app:interval}{comparison} we characterize all continuous
lower bounds on the pairing in Proposition~\ref{w:loss} by duality.

\subsection*{Integral criteria for uniqueness}
For stationary flows we obtain two equivalent formulations of
Theorem~\ref{main}. In fact for every $U\in\Lsig$ the integrals
\begin{equation}\label{worktest}
 \int_0^{1/4}\frac{\dr}{\omega_2(r)},\qquad
 \int_0^1\frac{\ds}{\mathcal W_U(s)},\qquad
 \int_1^\infty\log^+\!\left(\frac1{\varepsilon_U(L)}\right)
                   \frac{\dd L}{L^2}
\end{equation}
converge or diverge together. We set $\log^+(1/0)=+\infty$.
The last test will distinguish two shears with identical moduli
of continuity.

Suppose $U$ is nonconstant. To compare the first two integrals
it suffices to observe that
\[
 \frac{\mathcal W_U(r)}r\le C_U\Omega_U(r)
       \le C'_U\frac{\mathcal W_U(r^{d+2})}{r^{d+2}} .
\]
Indeed the change of scale $s=r^{d+2}$ multiplies the logarithmic
measure by $d+2$. The upper bound on the work follows by testing
\eqref{work} with $\varphi_r*U$ when $\omega_2(r)\le1$ and
with zero otherwise. In the first case both terms are bounded
by $C\omega_2(r)$ by \eqref{local}. For the reverse bound
minimize \eqref{segmentcost} in $v$. The constant is absorbed
since $\mathcal W_U(s)/s\ge\mathcal W_U(1)>0$ for $s\le1$.

To compare the last two integrals we use \eqref{two} once
more. For $s,L>0$,
\[
 \mathcal W_U(s)\le sL\quad\Longrightarrow\quad
 \varepsilon_U(L)\le sL\quad\Longrightarrow\quad
 \mathcal W_U(s)\le3sL .
\]
Indeed, under the hypothesis of the first implication every
minimizing sequence in \eqref{work} eventually satisfies
$\kappa(v)\le L$. To pass from these pointwise comparisons to
the integral test, consider the region
$\{0<s<1,\ L>0:\varepsilon_U(L)\le sL\}$ with measure
$\ds\,\dd L/(sL^2)$. At fixed $L$ the admissible values of
$s$ run from $\varepsilon_U(L)/L$ to one whenever this interval
is nonempty, which produces the logarithm below. At fixed $s$
the two implications bound the section of the region between
two half-lines. Integrating in the two orders gives
\[
 \int_0^1\frac{\ds}{\mathcal W_U(s)}
 \ \le\ \int_0^\infty\log^+\!\left(\frac L{\varepsilon_U(L)}\right)
                      \frac{\dd L}{L^2}
 \ \le\ 3\int_0^1\frac{\ds}{\mathcal W_U(s)} .
\]
If $\varepsilon_U(1)>0$, the integral over $0<L<1$ is finite.
On $L\ge1$, removing $L$ from the numerator changes the integral
by at most $\int_1^\infty(\log L)\dd L/L^2$.
If $\varepsilon_U(1)=0$ both logarithmic integrals are infinite.
For constant $U$ all three integrals in \eqref{worktest} are infinite.

For stationary $U$ with finite integrals in \eqref{worktest},
inverting $t=\int_0^h\ds/\mathcal W_U(s)$ gives a positive
solution of $h'=\mathcal W_U(h)$ issuing from zero. Thus
Proposition~\ref{w:loss} gives the lower bound $\MaxLoss(t)\ge h(t)/t$.

\section{Circular flows and shears}\label{geometry}

Since a rigid rotation has zero longitudinal increments,
one expects the criterion of Theorem~\ref{main} to distinguish
between a circular flow and a shear of the same speed.

For $\beta>0$ and a nonnegative smooth cutoff $\chi$ equal
to one on $[0,1/16]$ and zero on $[1/8,\infty)$, we set
\[
 L(\rho)=\log(e/\rho),\qquad f(\rho)=\chi(\rho)L(\rho)^\beta
                   \quad (0<\rho<1/2).
\]
With $f$ extended by zero for $\rho\ge1/2$, the two velocities
on the centred unit square are
\[
 U_{\rm rot}(x)=x^\perp f(|x|),\qquad
 U_{\rm sh}(x)=|x_2|f(|x_2|)e_1 .
\]
Extending both velocities by zero on their singular sets, we
obtain continuous stationary solutions. For the shear this
is immediate, while for the rotation the pressure
$p(x)=\int_0^{|x|}\rho f(\rho)^2\dd\rho$ balances the centripetal
acceleration, with no boundary term at the origin since the
velocity is tangent to circles and the pressure is bounded.
In both cases the particle paths are unique, since the radius
in the rotation and the second coordinate in the shear remain
constant along a path and determine, respectively, the angular
velocity and the velocity of the particle.

The ordinary modulus of each field is comparable to the speed
$rL(r)^\beta$ at $re_2$. Indeed, let $|x-y|\le r$ and write
$0<\rho=|x|\le |y|=R$. For the rotation we have
\[
 U_{\rm rot}(y)-U_{\rm rot}(x)
       =(y-x)^\perp f(R)+x^\perp\big(f(R)-f(\rho)\big).
\]
For the shear the same decomposition holds with radii $|x_2|$
and $|y_2|$. The case $\rho=0$ follows by continuity. In either
case the first term is bounded by $\min\{r,2R\}f(R)\le CrL(r)^\beta$.
For the second we have the better bound
\[
 \rho|f(R)-f(\rho)|\le\int_\rho^R s|f'(s)|\ds
    \le C\int_0^r L(s)^{(\beta-1)_+}\ds
    \le CrL(r)^{(\beta-1)_+}.
\]

For a continuous shear $g(x_2)e_1$ the ordinary modulus
$\omega(s)=\max_{|y-y'|\le s}|g(y)-g(y')|$ determines the
longitudinal one through the identity
\[
 \omega_\parallel(r)=\sup_{0\le s\le r}
                     \omega(s)\sqrt{1-s^2/r^2}\qquad(0<r\le1/4).
\]
Among displacements of length at most $r$ with vertical component
$s$, the largest horizontal component of the unit direction is
$\sqrt{1-s^2/r^2}$. Conversely, a vertical displacement realizing
$\omega(s)$ has length at most $s$. Extending it horizontally to
length $r$ gives at least the same factor. Taking $s=r/2$
and bisecting the vertical displacements
gives, in any dimension,
\[
 \omega_\parallel(r)\ge\tfrac{\sqrt3}2\,\omega(r/2)
                   \ge\tfrac{\sqrt3}4\,\omega(r).
\]

For the rotation the first term in the decomposition above
is orthogonal to the displacement, so only the second survives.
On the segment from $re_1$ to $r(e_1+e_2)$ the absolute value of
the longitudinal increment is
$r(L(r)^\beta-L(\sqrt2 r)^\beta)$, which by the mean value
theorem is comparable to $rL(r)^{\beta-1}$. A segment in a
region of smooth nonzero strain also gives a lower bound of
order $r$. Thus
\[
 \begin{aligned}
 c rL(r)^{(\beta-1)_+}&\le \omega_\parallel[U_{\rm rot}](r)
                         \le C rL(r)^{(\beta-1)_+},\\
 c rL(r)^\beta&\le \omega_\parallel[U_{\rm sh}](r)
                         \le C rL(r)^\beta .
 \end{aligned}
\]
Since both fields are H\"older continuous of every order less
than one, we can apply Theorem~\ref{main} with the longitudinal
modulus. Changing variables to $L(r)$ gives uniqueness precisely
for $\beta\le2$ in the case of the rotation and for $\beta\le1$
in the case of the shear.

For H\"older continuous shears \eqref{longcompare} shows more
generally that the ordinary modulus of continuity alone determines
uniqueness. The next example shows that for continuous shears
one can prescribe both moduli and even the distribution of
velocities without settling the question of uniqueness.

\begin{proposition}\label{twoshears}
There are two mean-zero continuous shears on $\T^2$ with the same
velocity distribution and identical ordinary and longitudinal
moduli of continuity for $0<r\le1/4$. One is unique among
admissible solutions. The other admits both families of solutions
of Theorem~\ref{main}.
\end{proposition}

The construction uses the fact that a single period of a
triangular wave suffices to realize its modulus of continuity.
Keeping this first period fixed, we fill the rest of the
interval either with repetitions of the same period or with
one stretched copy. The distribution of values is the same
in both cases. The approximation error in \eqref{worktest},
however, depends on how much of the interval is occupied by
the steep slopes.

For a shear $U(x_2)e_1$ in any dimension the approximation
problem reduces to one variable,
\begin{equation}\label{shear:error}
 \varepsilon_U(L)=\inf_{\norm{g'}_\infty\le2L}\tfrac12\norm{U-g}_2^2 ,
\end{equation}
where $g$ is periodic. Averaging the first component of a
competitor over the variables other than $x_2$ and discarding
the other components can only decrease the error. By
periodicity and incompressibility the leading $2$-by-$2$ block
of the averaged strain has eigenvalues $\pm g'/2$, where $g$
is the resulting profile. Conversely, mollification of such a
profile gives smooth competitors with the same slope bound.

On each of a sequence of disjoint intervals we can remove one
short period with very little error in \eqref{shear:error}.
If the wave repeats throughout the interval, any profile with
small slope must differ appreciably from it on a fixed fraction
of the interval. We choose the periods and apply the logarithmic
test in \appref{app:shear}{periods}.

\section{The vorticity condition and the steady saddle}\label{sec:saddle}

We first estimate the longitudinal increments in terms of the
strain. In any dimension $d\ge2$, for every solenoidal field $W$,
\begin{equation}\label{compare-moments}
             \Omega_W(e^{-p})\le C_d\norm{DW}_p\qquad (p\ge2).
\end{equation}
Let $X,Y$ be independent and uniform in a ball $B$
of radius $r$. Integration along the segment gives
\[
 |\mathcal L_W(X,Y)|^2
       \le 4r^2\int_0^1|DW((1-s)X+sY)|^2\ds .
\]
Conditioning on $Y$ for $s\le1/2$ and on $X$ otherwise gives
a density bounded by $2^d/|B|$ in $B$ for the point on the
segment. Taking expectations and applying H\"older's inequality
gives $\Omega_W(r)\le C_d r^{-d/p}\norm{DW}_p$, first for
smooth fields and then by approximation. At $r=e^{-p}$ the
factor $r^{-d/p}$ is just $e^d$.

For a divergence-free planar velocity $U$ we have
\begin{equation}\label{biot}
  \norm{\nabla U}_p\le Cp\norm{\curl U}_p,\qquad 2\le p<\infty .
\end{equation}
Indeed $U=\nabla^\perp\Delta^{-1}\curl U$ up to its mean,
where $\nabla^\perp=(-\partial_2,\partial_1)$. The second
derivatives of $\Delta^{-1}$ are of weak type $(1,1)$ and
bounded on $L^2$. Interpolation gives the bound $C/(q-1)$
for $1<q\le3/2$, whence \eqref{biot} by duality and interpolation
with the $L^2$ estimate.

Thus the factor $p$ enters only in \eqref{biot}. For a shear
this estimate can be replaced by the pointwise identity
$|DU|=|\curl U|/\sqrt2$.

\begin{proof}[Proof of Theorem~\ref{planar}\,\textup{(i)}]
For $I_\Theta=\infty$ and $\omega_0=\curl u_0\in Y^\Theta$,
we approximate $u_0$ by $\varphi_{1/n}*u_0$.
The corresponding smooth Euler flows $u^n$ satisfy
$\norm{\curl u^n(t)}_p\le\norm{\omega_0}_p$ by transport.

Since we shall use the same compactness argument for vanishing
viscosity in Section~\ref{sec:selection}, we recall that the
bound at $p=2$, together with conservation of the mean, gives a
uniform bound in $L^\infty_t H^1_x$. By the embedding of $H^1$
into $L^4$ in the plane, the projected equation then bounds the
time derivatives in $L^\infty_t H^{-1}_x$, also in the viscous
case. Interpolation gives equicontinuity in $L^2$, and hence
compactness in $C([0,T];L^2)$ by Rellich and Arzel\`a--Ascoli.

We thus obtain a solution conserving energy, with the same bounds
on the vorticity by lower semicontinuity at each time. Combining
\eqref{compare-moments} and \eqref{biot} we find
$\Omega_+(e^{-p})\le Cp\norm{\omega_0}_p\le C'p\Theta(p)$. Hence
\[
 \int_0^{e^{-2}}\frac{\dd r}{r\Omega_+(r)}
 =\int_2^\infty\frac{\dd p}{\Omega_+(e^{-p})}
 \ge c\int_2^\infty\frac{\dd p}{p\Theta(p)}=\infty .
\]
Proposition~\ref{upper}\,\textup{(i)} proves uniqueness.
\end{proof}

\subsection*{The vorticity near the saddle}
Let $I_\Theta<\infty$. For the counterexample we need a stationary
solution for which the two estimates
\[
             \Omega_U(e^{-p})\le C\norm{DU}_p\le C'p\norm{\curl U}_p
\]
are simultaneously sharp for all large $p$, as is already
the case for the Bahouri--Chemin patch~\cite{BC}. Since the
vorticity of the patch is bounded, however, the integral in
Theorem~\ref{main} still diverges. We shall keep the sign of
the vorticity in each quadrant while allowing its absolute
value to grow towards the origin.

For the construction and the subsequent rearrangement we work on
$\angT^2=(\R/2\pi\mathbb Z)^2$ with Lebesgue measure. The rescaling
$\widetilde v(t,x)=v(t,2\pi x)/(2\pi)$ to the unit torus leaves
time and vorticity unchanged, and multiplies the energy and the
viscosity by $(2\pi)^{-4}$ and $(2\pi)^{-2}$, respectively.

To see how fast the vorticity should grow, recall that the
singular part of the kernel giving the vertical compression at
the origin is $z_1z_2/(\pi|z|^4)$ (cf.~\cite[Lemma~3.1]{KS14}).
For the Bahouri--Chemin patch the signs of the kernel and the
vorticity agree in all four quadrants, so that each annulus
$e^{-a-1}<|z|<e^{-a}$ contributes $2/\pi$ to the integral.

If the vorticity has absolute value $A$ on this annulus, the
contribution becomes $2A/\pi$ and the $L^{2a}$ norm on the
annulus is comparable to $A$, since $(e^{-2a})^{1/(2a)}=e^{-1}$.
This suggests taking $A=\Theta(2a)$. To gain a factor of order
$a$ upon summing over the annuli, however, we need the values
of $\Theta$ between $a$ and $2a$ to be comparable. We therefore
first replace $\Theta$ by a doubling minorant $h$ with $I_h<\infty$,
imposing also the bound $h(p)\le\sqrt p$ which will be needed
in Section~\ref{sec:selection}.

Both conditions are obtained by averaging $1/\Theta$. Extending
$\Theta$ by one below two, we put
\[
                 \frac1{h(p)}=\int_0^1\frac{\dt}{\Theta(pt^2)} .
\]
This is the case $b=1/2$ of \eqref{weights-h} in
\appref{app:moments}{minorant}. There we show that $h$ is locally
absolutely continuous, nondecreasing and satisfies, for $p\ge1$,
\begin{equation}\label{h}
 1\le h(p)\le\min\{\sqrt p,\Theta(p)\},\qquad
 h(\lambda p)\le\sqrt{\lambda}\,h(p)\quad(\lambda\ge1),\qquad
 \int_1^\infty\frac{\dd p}{p h(p)}<\infty .
\end{equation}

With these weights the annuli between $e^{-L}$ and $e^{-1}$
give a compression of order $Lh(L)$, since $h(L)\le h(2a)\le
\sqrt2 h(L)$ for $L/2\le a\le L$. At distance $s=e^{-L}$ on the axes we
thus expect a speed of order $sLh(L)$, whose reciprocal is
integrable at zero by \eqref{h}.

The streamlines of the saddle cross these annuli, so that a
vorticity prescribed separately on each annulus would fail to
be stationary. To prescribe it as a function of the stream
function $\psi$ we are guided by the linear saddle, for which
$\psi=x_1x_2$. In any closed sector strictly inside a quadrant
we then have $\log(1/|\psi|)=2\log(1/|x|)+O(1)$, suggesting
that we replace $2a$ in the preceding computation by
$\log(1/|\psi|)$. Near the axes the latter quantity can be
much larger, and it is here that we shall use \eqref{tail}.

\subsection*{Construction of the saddle}
In $Q=(0,\pi)^2$ we seek a positive solution of
\begin{equation}\label{stream}
 -\Delta\psi=F(\psi),\qquad \psi|_{\partial Q}=0,\qquad
 F(s)=h\big(1+\log(1+s^{-1})\big)\quad(s>0).
\end{equation}
For the construction of steady states with algebraic singularities
near the Bahouri--Chemin patch see Elgindi and Huang~\cite{EH}.

\begin{lemma}\label{lem:stream}
There is a positive solution of \eqref{stream} whose odd reflection
in each variable belongs to $W^{2,p}(\angT^2)$ for every finite
$p\ge2$. The reflected function satisfies
$-\Delta\psi=\operatorname{sgn}(\psi)F(|\psi|)$ almost everywhere
and
\begin{equation}\label{lowerpsi}
             \psi(x)\ge\tfrac12\sin x_1\sin x_2\qquad (x\in Q).
\end{equation}
\end{lemma}

\begin{proof}
Since $F$ is singular at zero, we first find a positive
subsolution. For $B=\tfrac12\sin x_1\sin x_2$ we have
$-\Delta B=2B\le1\le F(B)$. Moreover, for $v\ge B$,
\[
           -\Delta B\le 1\le F(v)\le F(B).
\]
Since $(1+B^{-1})^{1/2}$ is integrable, \eqref{tail} gives
$\norm{F(B)}_p\le Ch(p)$. Thus the inverse Dirichlet Laplacian
applied to $F(v)$ maps the closed convex set
$\{v\in L^2(Q):v\ge B\}$ into itself
by comparison. The map is continuous by dominated convergence
and its image is bounded in $H^1_0(Q)$, hence relatively compact
in $L^2$. Schauder's theorem gives a fixed point $\psi$.

Odd reflection preserves the equation in distributions, since the
part of a periodic test function odd in both variables vanishes
on $\partial Q$. Periodic elliptic regularity gives the assertion.
\end{proof}

For $U=(\partial_2\psi,-\partial_1\psi)$ we have thus obtained
\begin{equation}\label{statvel}
 \omega=\curl U=-\Delta\psi=\operatorname{sgn}(\psi)F(|\psi|),
 \qquad \norm{\omega}_p\le C h(p)\quad(p\ge2).
\end{equation}
The primitive $P(s)=\int_0^{|s|}F(a)\dd a$ is finite by \eqref{h}.
The chain rule gives $\nabla P(\psi)=\omega\nabla\psi$ on the
whole torus. Indeed one can first truncate $F$ at height $n$
and then pass to the limit by dominated convergence, since
$|\omega||\nabla\psi|\in L^2$. This proves stationarity, as
\[
 (U\cdot\nabla)U=\nabla(|U|^2/2)+\omega U^\perp
                    =\nabla\big(|U|^2/2+P(\psi)\big).
\]

By oddness of $\psi$ in each variable, $U$ is tangent to the
axes and vanishes at their intersection. Dividing \eqref{lowerpsi}
by the distance to each axis and taking limits gives, for
$0<s<\pi$,
\[
 U_1(s,0)\ge\tfrac12\sin s,\qquad U_2(0,s)\le-\tfrac12\sin s .
\]
Thus the vertical axis is contracting and the horizontal one
expanding. To obtain the order of the two velocities near the
origin, we sharpen the lower bound on $\psi$ at the corner of
$Q$. This will also give the lower bound on $\Omega_U$.

\begin{lemma}\label{sharp}
On rescaling the velocity of \eqref{statvel} to the unit torus,
we have for all sufficiently large $p$
\begin{equation}\label{sharpbounds}
  c p h(p)\le \Omega_U(e^{-p})\le C_1\norm{DU}_p
       \le C_2 p\norm\omega_p\le C_3 p h(p).
\end{equation}
Moreover, if $s=e^{-L}$ on the unit torus, both
$U_1(s,0)$ and $-U_2(0,s)$ lie between $c s Lh(L)$ and
$C s Lh(L)$ for $L$ large.
\end{lemma}

\begin{proof}
The upper bounds in \eqref{sharpbounds} follow from
\eqref{compare-moments}, \eqref{biot} and \eqref{statvel}.
For the lower bounds fix $s=e^{-L}$ on the unit torus and put
$r=2\pi s$ on $\angT^2$. In the quarter disk of radius $\sqrt r$
we have $\psi\le\norm{\nabla\psi}_\infty\sqrt r$, whence
$-\Delta\psi\ge h(L/4)\ge h(L)/2$ for $L$ large. We use as a
barrier the harmonic polynomial $x_1x_2$ multiplied by a
logarithm. The logarithm is chosen to vanish on the circular
arc and is of order $L$ at distance $r$ from the origin.
More precisely, set
\[
 B(x)=\tfrac14 h(L)\,x_1x_2\log\frac{\sqrt r}{|x|}.
\]
Then $B$ vanishes on the boundary of the quarter disk and
$-\Delta B=h(L)x_1x_2/|x|^2\le h(L)/2$, so $\psi\ge B$.
Comparing inward normal derivatives at $(r,0)$ and $(0,r)$
gives the lower bound $c r Lh(L)$ for both speeds.

On the unit torus the lower bound becomes $c s Lh(L)$.
Both speeds are at most $\omega_\parallel(s)$ since $U(0)=0$.
As $U\in C^{1/2}$ by \eqref{statvel} and \eqref{biot}, we obtain
from \eqref{longcompare} and the upper bounds just proved
\[
 c L h(L)\le\frac{\omega_\parallel(s)}s
         \le C\Omega_U(e^{-2L})\le C' L h(L),
\]
where we used \eqref{h} to compare $h(2L)$ and $h(L)$.
This proves both assertions upon taking $p=2L$.
\end{proof}

By \eqref{statvel} we have $\curl U\in Y^\Theta$, and by
\eqref{sharpbounds}
\[
 \int_0^{e^{-p_0}}\frac{\dd r}{r\Omega_U(r)}
   \le C\int_{p_0}^\infty\frac{\dd p}{p h(p)}<\infty
\]
for $p_0$ large. This proves the nonuniqueness assertion of
Theorem~\ref{planar}\,\textup{(ii)}, including boundedness of
both families of solutions.

\subsection*{Particle paths and separation of solutions}
For a power singularity Elgindi and Huang~\cite[preprint, Theorem~3.4]{EH}
proved that the travel time to and from the origin is finite.
For the saddle just constructed we can compare this time with
the time of separation of Euler solutions.

\begin{proposition}\label{particle}
For the steady saddle on the unit torus, a particle can remain at
the origin for any prescribed time and then leave along the positive
horizontal axis. If $T_U(r)$ denotes its travel time to distance
$r$, excluding the waiting time, then for every sufficiently
small $\delta>0$ and every admissible solution from $U$,
\[
                         \tau_v(\delta)\ge c T_U(\delta).
\]
The solutions constructed in both families of
Theorem~\ref{planar} satisfy $\tau_v(\delta)\le C T_U(\delta)$.
\end{proposition}

\begin{proof}
Along the positive horizontal axis the equation of motion is
$\dot s=U_1(s,0)$. For $L=\log(1/r)$, Lemma~\ref{sharp}
shows that both the travel time $T_U(r)=\int_0^r\ds/U_1(s,0)$
and $H_U(r)$ are comparable to the finite integral
\[
                  \int_L^\infty\frac{\dd p}{p h(p)} .
\]
The inverse of $T_U$ solves the equation of motion at positive
times and, by continuity of $U$, its derivative tends to zero
as the particle approaches the origin. We may thus precede
this motion by an arbitrary stay at the origin. Reversing time
and using $-U_2(0,s)$ gives the incoming vertical path.

Replacing $L$ by $2L$ changes this integral by at most
a factor $\sqrt2$, by the substitution $p=2q$ and \eqref{h}.
Hence \eqref{tailregular} holds and Proposition~\ref{speed}
gives both bounds.
\end{proof}

The comparison also holds with $T_U(\delta^\gamma)$ for any
fixed $\gamma>0$, since $H_U(\delta^\gamma)$ and $H_U(\delta)$ differ
by at most a constant factor.

For example, if $\Theta(p)=(\log(e+p))^\alpha$ with $\alpha>1$,
l'H\^opital's rule in \eqref{weights-h} gives $h(p)/\Theta(p)\to1$,
so \eqref{sharpbounds} gives $c\Theta(p)\le\norm\omega_p\le
C\Theta(p)$ for large $p$. With $L=\log(1/\delta)$, both
$\inf_v\tau_v(\delta)$ and $H_U(\delta)$ are comparable to
\[
 \int_L^\infty\frac{\dd p}{p(\log p)^\alpha}
 =\frac{(\log L)^{1-\alpha}}{\alpha-1}.
\]

The same integral occurs in Yudovich's scalar model of the
energy estimate~\cite[(6.1)--(6.5), (6.8)]{Yud95}
(see also Vishik~\cite[p.~770]{Vishik99}). For
$g(r)=\log(e/r)(\log\log(e/r))^\alpha$ the disk radius satisfies
$a'=a^{-1}\int_0^a rg(r)\dd r\sim ag(a)/2$ as $a\downarrow0$.
Thus the branch leaving zero immediately reaches area $\delta$
in time asymptotic to
$2(\log\log(1/\delta))^{1-\alpha}/(\alpha-1)$.
The pointwise conclusion of Proposition~\ref{speed} gives for the
constructed solutions, at all sufficiently small $t>0$,
\[
 c\, t^{-1/(\alpha-1)}
 \le\log\log\frac1{\norm{v(t)-U}_2^2}
 \le C\, t^{-1/(\alpha-1)} .
\]
Thus $\norm{v(t)-U}_2=o(t^N)$ for every $N>0$, although the
solutions differ from $U$ at every positive time.

\section{Matching the energy and vorticity distribution}\label{sec:arrange}

On the torus of period $2\pi$ we shall rearrange the vorticity
$\omega$ of the saddle as a function $-f'(y)$ of one variable.
It suffices to find one such rearrangement for which the shear
$(f(y),0)$ has \emph{larger} kinetic energy than the saddle.
Indeed, we can then decrease the energy continuously by joining
rescaled copies of $f$ without changing the distribution of
$f'$.

To obtain the strict inequality we exploit the first Fourier
modes. Oddness of $\psi$ in each variable excludes all frequencies
with $k_1k_2=0$, so $|k|^2\ge2$ on its Fourier support. Writing
$\langle\cdot\rangle$ for spatial averages and
$\mu=\langle|\omega|\rangle$, we use that $|\omega|=F(|\psi|)$
is nonincreasing in $|\psi|$ to obtain, by integration by parts
and Poincar\'e's inequality,
\[
 \langle|U|^2\rangle
   =\langle|\psi||\omega|\rangle
   \le \mu\langle|\psi|\rangle
   \le \frac{\mu}{\sqrt2}\langle|U|^2\rangle^{1/2}.
\]
The first inequality follows from the nonpositive covariance
of $|\psi|$ and $|\omega|$. Indeed, the covariance of $a,b$
is half the average of $(a(x)-a(y))(b(x)-b(y))$ over two
independent points.

For the shear we reverse the ordering. With $g=-f'$ we have
$\langle f\cos y\rangle=\langle g\sin y\rangle$, so
we can make the first Fourier coefficient large by placing
the largest values of $g$ where $\sin y$ is largest. Let $q$
be the increasing quantile function of $|\omega|$ for normalized
area measure and set, for a.e.\ $y$,
\[
             g(y)=q\!\left(\frac{2\min(y,\pi-y)}{\pi}\right)
                        \qquad(0<y<\pi).
\]
The argument of $q$ is uniform on $(0,1)$ and increasing as
a function of $\sin y$. Extending $g$ oddly and periodically
gives it the law of $\omega$, by symmetry. Thus $|g|$ and
$|\sin y|$ are ordered in the same sense and
\[
 \langle g\sin y\rangle=\langle |g||\sin y|\rangle
       \ge\mu\langle|\sin y|\rangle=2\mu/\pi .
\]
For the mean-zero periodic primitive $f$ of $-g$, the first
Fourier mode alone now gives
\begin{equation}\label{upenergy}
 \langle f^2\rangle
 \ge 2\langle g\sin y\rangle^2
 \ge \frac8{\pi^2}\mu^2>\frac12\mu^2\ge\langle|U|^2\rangle .
\end{equation}

To reduce the energy without changing the law of the derivative
we scale the amplitude and the length of each copy by the same
factor. After translating so that $f(0)=0$, divide a period into
intervals of lengths $2\pi\lambda_j$ and on the interval with
left endpoint $a_j$ define
\[
 f_\lambda(y)=\lambda_j f\!\left(\frac{y-a_j}{\lambda_j}\right).
\]
The copies join at zero and each has mean zero. Since
differentiation cancels the prefactor, $-f_\lambda'$ has the
law of $\omega$ on each interval, whereas the energy is
multiplied by $\sum_j\lambda_j^3$. This factor ranges from
$N^{-2}$ to $1$ as we pass from $N$ equal intervals to a
single period by letting one interval grow while the others
shrink equally. Taking $N$ large we therefore obtain by
continuity and \eqref{upenergy} a shear $S=(f_\lambda(y),0)$
satisfying \eqref{match}.

Rescaling to the unit torus preserves both equalities. Since
$|DS|=|\curl S|/\sqrt2$, equimeasurability and \eqref{sharpbounds}
give $c h(p)\le\norm{DS}_p\le C h(p)$, proving \eqref{factor}.
Moreover
$\Omega_S(e^{-p})\le C h(p)\le C\sqrt p$ by \eqref{compare-moments}
and \eqref{h}. Thus Theorem~\ref{main} gives uniqueness for $S$
even when $\int_2^\infty\dd p/\Theta(p)$ is finite.

In terms of the approximation error of Section~\ref{sec:work},
the same distinction takes the form $\varepsilon_S(L)\le e^{-cL^2}$
and $\varepsilon_U(L)\ge e^{-CL}$ for $L$ large
(see \appref{app:work}{matched}).

\section{Finite enstrophy and vanishing viscosity}\label{sec:selection}

We have just seen that the saddle and its rearrangement have
the same finite enstrophy. For the solutions $v$ constructed
from the saddle in Section~\ref{smooth}, the prescription of
the energy density allows us to see directly why the enstrophy
must become infinite at every positive time.

Fix $t>0$. By \eqref{prescribe} and $P_*\succeq0$,
$|v(t,\cdot)|^2\ge4a(t)>0$ a.e. on the unit torus. On the
other hand, every spatial mollification $v_\ell$ has a zero
$x_\ell$. Indeed, $v_\ell$ is solenoidal and has mean zero by
conservation of momentum, so we may take for $x_\ell$ any
maximum point of its periodic stream function.

If $\curl v(t)$ belonged to $L^2$, we would have $v(t)\in H^1$.
Choosing a smooth probability kernel supported in $B_\ell$ and
using $v_\ell(x_\ell)=0$, we obtain from Poincar\'e's inequality
\[
 4a(t)\le (|v|^2)_\ell(x_\ell)
     =\min_{b\in\R^2}(|v-b|^2)_\ell(x_\ell)
     \le C\int_{B_\ell(x_\ell)}|\nabla v|^2\dx .
\]
Here the minimizing constant is the mollified velocity, while
for the last inequality we have used the ordinary average on the
ball. By absolute continuity of the integral the right hand side
tends to zero uniformly in the centre, contradicting $a(t)>0$.

For an arbitrary solution starting from the saddle we have no
such lower bound on the speed. To prove uniqueness at finite
enstrophy we shall compare the two vorticities, using a bound
on the variation of the truncations $\tau_H(\omega)$ of the
reference vorticity, where $\tau_H(z)=\max(-H,\min(z,H))$.
On a disk of radius $r$ we require a bound of order $Hr$,
uniformly in $H$ and $r$, as suggested by the example of a
jump of height $H$ across a diameter.

\begin{theorem}\label{thm:rigidity}
Let $U\in L^\infty(0,T;L^2(\angT^2))$ be an Euler solution with
$\omega=\curl U\in L^2((0,T)\times\angT^2)$ and initial vorticity
$\omega_0$ in every finite $L^p$. Suppose that for a.e. time
and all $H\ge1$, $r>0$, $y\in\angT^2$,
\begin{equation}\label{geombv}
       |D_x\tau_H(\omega(t))|(B_r(y))\le C_* H r .
\end{equation}
If
\begin{equation}\label{rig:int}
          \int_4^\infty\frac{\dd p}
             {\sqrt p\,(1+\norm{\omega_0}_p)}=\infty ,
\end{equation}
then every distributional Euler solution
$v\in L^\infty(0,T;L^2)$ from $U(0)$ with
$\curl v\in L^2((0,T)\times\angT^2)$ agrees with $U$.
\end{theorem}

The factor $\sqrt p$ in \eqref{rig:int} arises from two
competing estimates on the functions against which we test
the difference of the vorticities. We take these functions to
be H\"older continuous of exponent $s$ down to distances
$e^{-2p}$. Above this scale the logarithmic derivative of the
distance between two particles is bounded in absolute value by
$Cp(1+\norm{\omega_0}_p)$. Since raising the distance to the
power $s$ introduces a factor $s$ in this bound, we would like
to take $s$ as small as possible when transporting the tests.

A small $s$ is costly, however, when we integrate the
Biot--Savart kernel against the derivative of the truncated
vorticity. On an annulus of radius $r$ the bound $C/r$ on the
kernel cancels the factor $r$ in \eqref{geombv}, leaving us to
sum the oscillations of the test function over the annuli.
This gives a factor of order $\int_0^1r^s\dr/r=1/s$. The
resulting bound
\[
           C(1+\norm{\omega_0}_p)\left(sp+\frac1s\right)
\]
is least for $s=p^{-1/2}$.

\begin{proof}[Application to the saddle]
We first verify \eqref{geombv} for the saddle. On each horizontal
or vertical chord of $Q$, the stream function $\psi$ increases
up to the midpoint and decreases thereafter. Indeed, reflection
across a vertical line in the left half of $Q$ maps the strip
to its left into $Q$. On the boundary of this strip the
reflected values of $\psi$ dominate the original ones.
Since $F$ is nonincreasing, the difference of the original and
reflected functions is subharmonic wherever it is positive.
The maximum principle gives the same ordering throughout the
strip. Choosing the line midway between two points in the left
half of a horizontal chord proves monotonicity there. The same
argument applies from the other three sides.

It follows that, on almost every coordinate circle,
$\tau_H(\omega)$ has four monotone pieces and at most two
jumps at the quadrant boundaries. Its variation there is at most
$CH$. Integrating in the transverse variable over the projection
of $B_r(y)$, of length at most $2r$, gives \eqref{geombv} for
each of the two partial derivatives.

In view of Lemma~\ref{sharp} and \eqref{h} we have
$c h(p)\le\norm\omega_p\le C h(p)\le C\sqrt p$ for large $p$.
Hence
\eqref{rig:int} follows by comparison with the harmonic integral,
although $\int_4^\infty\dd p/(p\norm\omega_p)<\infty$.
This proves the last assertion of Theorem~\ref{planar}.
\end{proof}

\subsection*{Comparison of two vorticities}
We prove Theorem~\ref{thm:rigidity} by estimating the $L^1$
distance between the vorticities. For this estimate the initial
velocities need only have the same spatial mean. Denoting the
vorticity of $v$ by $\xi$ and its initial value by $\xi_0$, set
\[
 m(t)=\norm{\xi(t)-\omega(t)}_1,\qquad
 M_p=1+\langle|\omega_0|^p\rangle^{1/p}
        +\langle|\xi_0|^p\rangle^{1/p}.
\]
The brackets denote spatial averages, so $M_p$ is nondecreasing.

\begin{proposition}\label{prop:rigestimate}
Let $U$ be as in Theorem~\ref{thm:rigidity} with \eqref{geombv},
without assuming \eqref{rig:int}. Suppose $v\in L^\infty_tL^2_x$
solves Euler, has the same spatial mean as $U$,
and satisfies $\xi\in L^2_{t,x}$ and
$\xi_0\in\bigcap_{2\le p<\infty}L^p$. Both vorticities have
representatives in $C([0,T];L^2)$. For $0\le t_0\le t\le T$
and $p\ge4$,
\begin{equation}\label{rig:estimate}
 m(t)\le C\big(m(t_0)+e^{-p}\big)
       \exp\!\big(2\sqrt p+C(t-t_0)\sqrt p\,M_p\big).
\end{equation}
The constant can be chosen in terms of $C_*$ and an upper bound
for $M_4$.
\end{proposition}

\begin{proof}[Deduction of Theorem~\ref{thm:rigidity}]
The spatial means agree by conservation of momentum. If $m$,
initially zero, becomes positive, let $t_p$ denote the first
time it reaches $e^{-p}$, for all sufficiently large $p$.
Because of the factor $e^{2\sqrt p}$ in \eqref{rig:estimate}
we cannot estimate the time needed for $m$ to double. We can,
however, estimate the time needed to pass from $e^{-p}$ to
$e^{-p/2}$. Applying \eqref{rig:estimate} between $t_p$ and
$t_{p/2}$ and taking logarithms gives
\[
  \frac p2\le\log(2C)+2\sqrt p+C(t_{p/2}-t_p)\sqrt p\,M_p .
\]
Since $M_p$ is nondecreasing, for large $p$ we obtain
\[
       \int_p^{2p}\frac{\dd q}{\sqrt q\,M_q}
           \le C\frac{\sqrt p}{M_p}\le C(t_{p/2}-t_p).
\]
For dyadic $p$ the time intervals are disjoint. Summing gives
a contradiction to \eqref{rig:int}, since the initial vorticities
agree and $M_p$ is comparable to $1+\norm{\omega_0}_p$.
Thus the vorticities agree and so do the velocities.
\end{proof}

\begin{proof}[Proof of Proposition~\ref{prop:rigestimate}]
By renormalization both vorticities are continuous in $L^2$
and equimeasurable with their initial values at every time.
Moreover $U$ transports every truncation of $\omega$. We recall
the argument in \appref{app:transport}{vorticity}. For the relation
between renormalization and conservation of enstrophy
see~\cite{LMN}.

Since we control the variation only of the truncations of
$\omega$, we subtract from the equation for $\xi$ the transport
equation for $a=\tau_{e^2M_p}(\omega)$. At this height
Chebyshev's inequality ensures that $a$ differs from $\omega$
on a set of relative measure at most $e^{-2p}$, so that by
Cauchy--Schwarz and \eqref{geombv},
\begin{equation}\label{rig:variation}
 \norm{\omega-a}_1\le Ce^{-p},\qquad |D_xa|(B_r(y))\le C M_p r .
\end{equation}
The difference $q=\xi-a$ solves
\begin{equation}\label{rig:eq}
 \partial_t q+\diver(vq)=G,\qquad G=-(v-U)\cdot D_xa .
\end{equation}
Here $v-U=K*(\xi-\omega)$, where $K$ is the periodic Biot--Savart
kernel. By \eqref{biot} we can approximate $v-U$ in $W^{1,4}$,
hence uniformly, by smooth solenoidal fields. This justifies the
product rule and shows that $G$ is a measure of integrable total
variation.

The same error $O(e^{-p})$ is obtained by discarding the disk
of radius $e^{-2p}$ about the pole of the Biot--Savart kernel.
In fact the $L^4$ bound on the vorticities gives a contribution
of order at most $\sqrt r$ from a disk of radius $r$. It thus
suffices to control the oscillation of the test functions down
to this scale. For $0<s\le1/2$ we introduce the norm
\begin{equation}\label{rig:norm}
 \mathcal N(\mu)=\sup_\phi\left|\int\phi\dd\mu\right|,\qquad
 \norm\phi_\infty\le1,\quad
 |\phi(x)-\phi(y)|\le \big(d(x,y)+e^{-2p}\big)^s ,
\end{equation}
where $d$ is the torus distance and the tests are continuous.
Every continuous function bounded by $\tfrac12 e^{-2ps}$
is a test, so
\begin{equation}\label{rig:equiv}
   \tfrac12 e^{-2ps}\norm q_1\le\mathcal N(q)\le\norm q_1 .
\end{equation}

The same choice of distance simplifies the transport estimate.
For $d=d(x,y)\le1$, Morrey's inequality with exponent four on
$B_{2d}(x)$, followed by H\"older's inequality and \eqref{biot},
gives
\[
 |v(t,x)-v(t,y)|\le C d^{1-2/p}\norm{\nabla v(t)}_p
                      \le C p M_p\big(d+e^{-2p}\big),
\]
since $(d+e^{-2p})^{-2/p}\le e^4$. The global estimate with
exponent four covers $d>1$. Thus along the flow of any spatial
mollification of $v$, $\log(d+e^{-2p})$ grows at rate at most
$A=CpM_p$. Transporting the tests backwards in \eqref{rig:eq}
gives (see \appref{app:transport}{transport})
\begin{equation}\label{rig:transport}
 \mathcal N(q(t))\le e^{sA(t-t_0)}\mathcal N(q(t_0))+
       \int_{t_0}^t e^{sA(t-\sigma)}\mathcal N(G(\sigma))\dd\sigma .
\end{equation}

For the source term we claim that
\begin{equation}\label{rig:source}
 \mathcal N(G)\le C(M_p/s)\big(\mathcal N(q)+e^{-p}\big).
\end{equation}
The singular part of the kernel is tangent to circles and
remains solenoidal after a radial cutoff at $e^{-2p}$. Thus
when we transfer the kernel to the test function we may
subtract the value of the test at the pole. By \eqref{rig:variation}
the radial integral is bounded by a constant times
$\int_0^1 r^s\dr/r=1/s$. In \appref{app:transport}{source}
we show that the new test function has the same exponent $s$.

Gronwall's inequality in \eqref{rig:transport} now yields
\[
 \mathcal N(q(t))+e^{-p}
 \le\big(\mathcal N(q(t_0))+e^{-p}\big)
     \exp\!\left(C(t-t_0)M_p\left(sp+\frac1s\right)\right).
\]
Taking $s=p^{-1/2}$ makes $sp=1/s=\sqrt p$. We use the lower
bound in \eqref{rig:equiv} only at the final time, so the factor
$2e^{2\sqrt p}$ occurs just once. Since
$|\norm{q(t)}_1-m(t)|\le Ce^{-p}$, this proves \eqref{rig:estimate}.
\end{proof}

\subsection*{Selection by approximation}
Crippa and Spirito~\cite{CS15} proved that vanishing viscosity
limits are renormalized for initial vorticity in $L^p_c(\R^2)$,
$1<p<2$. For strong convergence of the vorticity see~\cite{CDE}
for bounded initial vorticity and~\cite{CCS21} for $L^p$ data.
Here Theorem~\ref{thm:rigidity} identifies the limit under
$L^2$ convergence of the initial velocities and a uniform bound
on their enstrophies. In particular, the approximations need
not preserve any symmetry of the saddle.

\begin{corollary}\label{cor:riglimit}
Let $U$ satisfy the hypotheses of Theorem~\ref{thm:rigidity}.
Let $v_n$ be smooth Euler solutions or planar Leray--Hopf
solutions with viscosities $\nu_n\downarrow0$. Suppose
\[
 v_n(0)\longrightarrow U(0)\quad\text{in }L^2,\qquad
 \sup_n\norm{\curl v_n(0)}_2<\infty .
\]
Then $v_n\to U$ in $C([0,T];L^2)$. If also
$\curl v_n(0)\to\omega_0$ in $L^2$, the convergence of velocities
holds in $C([0,T];H^1)$.
\end{corollary}

\begin{proof}
In either approximation the enstrophy is bounded by its initial
value. For Euler this follows from transport, while for positive
viscosity the usual planar regularity
$v_n\in C_tH^1_x\cap L^2_tH^2_x$ allows us to test the vorticity
equation with the vorticity itself, since the latter lies in
$L^2_tH^1_x$ and its time derivative in $L^2_tH^{-1}_x$.

Together with the energy bound this gives a uniform $H^1$ bound,
so by the compactness argument of Section~\ref{sec:saddle} every
subsequence has a further subsequence converging in
$C([0,T];L^2)$ to an Euler solution from $U(0)$ with bounded
enstrophy. Theorem~\ref{thm:rigidity} identifies every such
limit with $U$.

Suppose now that $v_n(0)\to U(0)$ in $H^1$. For any
$t_n\to t$, convergence in $C([0,T];L^2)$ and the uniform
enstrophy bound imply $\curl v_n(t_n)\rightharpoonup\omega(t)$
in $L^2$. By \eqref{rig:mom},
\[
  \limsup_n\norm{\curl v_n(t_n)}_2
    \le\lim_n\norm{\curl v_n(0)}_2
    =\norm{\omega_0}_2=\norm{\omega(t)}_2 .
\]
Thus $\curl v_n(t_n)\to\omega(t)$ strongly for every $t_n\to t$.
By continuity of $\omega$ in $L^2$ and compactness of $[0,T]$ this
gives uniform convergence of the curls, and the conclusion follows
from $\norm{\nabla(v_n-U)}_2=\norm{\curl(v_n-U)}_2$.
\end{proof}

\section{Time-dependent bounds on the strain}\label{sec:fixed}

In Proposition~\ref{upper} we took the supremum of
$\Omega_{u(t)}(r)$ over $t$ before integrating in $r$. If
the bound on the strain is only integrable in time, we can
still use \eqref{crossing}, provided we can choose the radius
of mollification independently of $t$. For this it suffices
to have a uniform bound on the $H^\beta$ norm of the velocity
for some $\beta>0$, however small.

\begin{theorem}\label{strain}
Let $d\ge2$, $0<\beta\le1$ and let
$G:[2,\infty)\to[1,\infty)$ be nondecreasing. Among Euler
solutions $u$ on $\T^d$ we consider those satisfying
\begin{equation}\label{eq:growth}
 \norm u_{L^\infty_t H^\beta_x}\le M,\qquad
 \norm{Du(t)}_p\le a(t)G(p)\quad(p\ge2),\qquad
 A=\int_0^T a(t)\dt<\infty
\end{equation}
for some $M<\infty$ and $a\ge0$. A necessary and sufficient
condition for all such $u$ to be unique among admissible solutions
with the same initial data is
\begin{equation}\label{eq:Gint}
                       \int_2^\infty\frac{\dd p}{G(p)}=\infty .
\end{equation}
Under \eqref{eq:Gint}, the convergence in
Proposition~\ref{upper}\,\textup{(i)} is uniform over reference
solutions with the same $d,T,\beta,M,A,G$. The modulus in
\eqref{strainrate} depends on the initial discrepancy and the
viscosity only through $\norm{v_0-u(0)}_2^2+\nu^{2\beta/(1+\beta)}$, where
$v_0$ is the initial velocity of the comparison solution.
When the integral is finite, a stationary shear in $H^1$ satisfying
\eqref{eq:growth} with constant $a$ admits both families of
solutions of Theorem~\ref{main}.
\end{theorem}

For planar shears we may take $G=\Theta$. For the solutions
constructed in the proof of Theorem~\ref{planar}\,\textup{(i)},
\eqref{biot} gives $\beta=1$ and $G(p)=p\Theta(p)$. With
$T,M,A,\Theta$ fixed, the stability bound thus depends only on
$\norm{v_0-u_0}_2^2+\nu$. For convergence on the plane with
common data see Kelliher~\cite[Theorem~1.4]{Kelliher04}, and for
rates under additional vorticity bounds see~\cite{Seis21,CCS21}.

\begin{proof}[Necessity in Theorem~\ref{strain}]\label{shearexact}
Suppose $\int_2^\infty\dd p/G(p)<\infty$. We construct a
stationary shear with vorticity moments bounded by $CG(p)$
for which the longitudinal integral in Theorem~\ref{main}
converges. This also proves sharpness for planar shears, since
$|Du|=|\curl u|/\sqrt2$ and \eqref{compare-moments} gives
$\Omega_u(e^{-p})\le CG(p)$ for every such shear.

As in Section~\ref{sec:saddle} we replace $G$ by a doubling
minorant. Since the integral now has $\dd p$ in place of
$\dd p/p$, we use \eqref{weights-h} with $b=2$ and $\Theta=G$,
extending $G$ by one below two. By \eqref{minor} with $a=1$
the function $h=h_2$ satisfies
\[
              1\le h\le G,\qquad
              \int_1^\infty\frac{\dd p}{h(p)}<\infty .
\]
We prescribe the odd vorticity
\[
        g(y)=\operatorname{sgn}(y)\,h\!\left(1+\log\frac1{2|y|}\right)
              \qquad(0<|y|<1/2).
\]
The logarithm has an exponential tail, so \eqref{tail} gives
$\norm g_p\le Ch(p)\le CG(p)$. Taking the mean-zero periodic
primitive $f$ of $-g$, we obtain a stationary shear
$U=f(x_2)e_1$ in every dimension. The profile is H\"older
continuous by Sobolev embedding. Since $g\ge h(L)$
on $(0,r)$ for $r=e^{-L}$ and $L$ large, the modulus of $f$
satisfies
\[
                 \omega(r)\ge f(0)-f(r)\ge r h(L).
\]
Thus $\int_{0^+}\dr/\omega(r)<\infty$ by the substitution
$r=e^{-L}$. The comparison of the two moduli in
Section~\ref{geometry} and Theorem~\ref{main} give both families
of bounded solutions.
\end{proof}

\begin{proof}[Sufficiency in Theorem~\ref{strain}]
We first check that $u$ conserves energy. By Sobolev embedding,
\eqref{eq:growth} and \eqref{korn},
\[
    u\in L^\infty_t L^{2d/(d-\beta)}_x,\qquad
    \nabla u\in L^1_tL^{2d/\beta}_x .
\]
Thus the convection term belongs to $L^1_tL^2_x$. By the
projected equation so does $\partial_tu$, and we may test
with $u$ itself. In particular $u$ is strongly continuous in
$L^2$ and the $H^\beta$ bound holds at every time.

We apply \eqref{crossing} with reference solution $u$ and
comparison solution $v$. For a given $p\ge2$ we take the
mollification radius $\ell=e^{-p}$ as in \eqref{compare-moments}.
The corresponding level $r$ is determined by the first inequality
in \eqref{scalechoice}. In fact, averaging spatial translates
and using the $H^\beta$ bound gives
\[
 \norm{u-u_\ell}_2+\ell\norm{\nabla u_\ell}_2
       \le CM\ell^\beta,\qquad u_\ell=\varphi_\ell*u .
\]
We therefore take
\[
       \ell=e^{-p},\qquad r=B\ell^{2\beta},
\]
where $B\ge1$ is large enough that $CM\le c\sqrt B$ in
\eqref{scalechoice}.

As before, we write $X=E(u-v)+E(v_0)-E(v)$ and set
\[
  \rho=\norm{v_0-u(0)}_2^2+\nu^{2\beta/(1+\beta)},\qquad
  H=\frac1B\max_{[0,T]}X .
\]
We may assume $\rho\le1$. By the energy bounds we can enlarge
$B$ in terms of $d,\beta,M$ so that $H\le e^{-4\beta}$.
The range $\rho<\ell^{2\beta}\le H$ thus corresponds to levels
above $2X(0)$ reached by $X$. Throughout this range $p\ge2$
and $\nu\le\ell^{1+\beta}\le\ell\sqrt r$. Consequently \eqref{crossing} and \eqref{compare-moments} give
\[
           1\le C G(p)\int_{I_r}a(t)\dt .
\]
If $H>\rho$, integration in $p$ gives, by \eqref{levels},
\begin{equation}\label{strainrate}
 \int_{\frac1{2\beta}\log(1/H)}^{\frac1{2\beta}\log(1/\rho)}
                         \frac{\dd p}{G(p)}\le CA ,
\end{equation}
where the upper limit is infinite for $\rho=0$.
In view of \eqref{eq:Gint}, $H$ vanishes with $\rho$, uniformly
over the class in the statement. This and \eqref{eq:Xcontrol}
give the theorem. For $G(p)=p$ we obtain
$H\le\rho^{\exp(-cA)}$, also valid when $H\le\rho$.
\end{proof}

\subsection*{Exponentially integrable strain}\label{sec:translations}
Of particular interest is the case $G(p)=p$, which by the
Biot--Savart law includes planar flows with bounded vorticity.
On the torus this growth of the $L^p$ norms of the strain is
equivalent to exponential integrability, and we shall see that
it implies the Sobolev bound in \eqref{eq:growth} for solutions
of the Euler equations in any dimension. We denote by $L^{\exp}$
the Orlicz space with Luxemburg norm associated with $z\mapsto e^z-1$.
\begin{theorem}\label{thm:main}
Let $u\in L^\infty(0,T;L^2(\T^d))$ be a distributional Euler
solution with initial velocity $u_0$, where $d\ge2$. If
\begin{equation}\label{eq:exp}
 A=\int_0^T\norm{Du(t)}_{L^{\exp}}\dt<\infty ,
\end{equation}
then $u\in C([0,T];W^{1,p})$ for every $1\le p<\infty$.
It conserves energy and is the unique admissible solution on
$[0,T]$ from $u_0$.

Let $v$ be an admissible Euler solution if $\nu=0$, or a
Leray--Hopf solution of the Navier--Stokes equations with viscosity
$\nu$ if $\nu>0$, with initial value $v_0$. Then
\begin{equation}\label{eq:strong}
 \sup_{0\le t\le T}\norm{v(t)-u(t)}_2^2
 +\nu\int_0^T\norm{\nabla v}_2^2\dt
 \le C\big(\norm{v_0-u_0}_2^2+\nu\big)^{\exp(-cA)}
\end{equation}
whenever $\norm{v_0-u_0}_2^2+\nu\le1$.
The dissipation term is omitted for $\nu=0$.
Here $c$ depends only on $d$, and $C$ may also depend
on $u$ and $T$.
\end{theorem}

On $\R^d$, De Rosa, Inversi and Stefani~\cite[Theorems~1.5
and~1.9]{DRIS23} proved weak--strong uniqueness and an inviscid
limit theorem, building on Mucha and Rusin~\cite{MR08}. Their
uniqueness result assumes an $L^\infty_tL^{2+\sigma}_x$ bound
on both solutions for some $\sigma>0$. Here the comparison
solution need only satisfy the energy inequality.

To apply Theorem~\ref{strain} with $\beta=1$ we need a uniform
bound on $\norm{u(t)}_{H^1}$, which so far we know to be
finite only for a.e.\ $t$. It suffices therefore to propagate
regularity on short intervals both forwards and backwards in
time. The difficulty with using the vorticity equation for
this purpose is that after mollification we can estimate the
error in the momentum equation but have no estimate for its
curl. We shall therefore transport the velocity as a one-form,
taking the curl only after integration in time.

We write $a(t)=\norm{Du(t)}_{L^{\exp}}$. Wherever $a(t)>0$ we have
$\int_{\T^d}\exp(|Du(t)|/a(t))\dx\le2$. Thus
$z^m\le(m/e)^m e^z$ for $z\ge0$ gives
\begin{equation}\label{eq:moments}
 \norm{Du(t)}_m\le Cm\,a(t)\qquad(m\ge2).
\end{equation}

Conversely, a bound $\norm{Du(t)}_m\le Km$ for all integers
$m\ge2$ gives $\norm{Du(t)}_{L^{\exp}}\le CK$ by expanding
the exponential and using $m!\ge(m/e)^m$.

By \eqref{korn}, $\nabla u\in L^1_tL^6_x$. Since
$u\in L^\infty_tL^2_x$, the product $(u\cdot\nabla)u$ belongs
to $L^1_tL^{3/2}_x$. The projected equation therefore gives an
absolutely continuous representative in $L^{3/2}$ with the
prescribed initial trace.

In any dimension we write
\[
  W(v)=\nabla v-(\nabla v)^{\mathsf T},\qquad
                   (\nabla v)_{ij}=\partial_j v_i .
\]
This matrix represents the curl, with $\diver W(v)=\Delta v$ for
solenoidal $v$. To transport it we first mollify in space.
For $b=\varphi_\epsilon*u$ we have
\[
  \partial_t b+\PP((b\cdot\nabla)b)=-R_\epsilon,\qquad
  R_\epsilon\longrightarrow0\quad\text{in } L^1_tL^{3/2}_x .
\]
Indeed both $(b\cdot\nabla)b$ and $\varphi_\epsilon*((u\cdot\nabla)u)$
converge to $(u\cdot\nabla)u$ in this space by the bounds above
and dominated convergence.

\begin{lemma}\label{lem:curl}
Let $2\le p<\infty$, and let $I\subset [0,T]$ be an
interval with $A_I=\int_I a\le 1/(4p)$. If $s\in I$ and
$u(s)\in W^{1,2p}$, then for every $t\in I$,
\begin{equation}\label{eq:prop-curl}
 \norm{W(u(t))}_p\le \norm{W(u(s))}_p+4p A_I\norm{W(u(s))}_{2p}.
\end{equation}
\end{lemma}

\begin{proof}
Fix $t\in I$ and let $X_\tau$ be the volume-preserving flow
of $b$ with $X_t=\Id$. In differentiating $|\nabla X_\tau h|^2$
the skew-symmetric part of $\nabla b$ drops out. Thus Gronwall's
inequality applied in either direction gives, for $\tau\in I$,
\[
 \|\nabla X_\tau(x)\|_{\op}^2\le\Lambda(x):=e^{2g(x)},\qquad
             g(x)=\int_I|Db(\sigma,X_\sigma(x))|\dd\sigma .
\]
Volume preservation, the triangle inequality and contraction
under convolution give $\norm g_{L^{\exp}}\le A_I$.
For $0<4pA_I\le1$, convexity gives
\begin{equation}\label{pullbackfactor}
 \norm{\Lambda-1}_{2p}\le
  4pA_I\left\|e^{g/(2pA_I)}-1\right\|_{2p}\le4pA_I .
\end{equation}
Here we used $(e^z-1)^{2p}\le e^{2pz}-1$ for $z\ge0$.
If $A_I=0$ then $\Lambda=1$.

We use the Weber formula (cf.~\cite{Const01}). In differentiating
the pullback $(\nabla X_\tau)^{\mathsf T}b(\tau,X_\tau)$, the
derivative of the first factor gives the gradient of
$\tfrac12|b(\tau,X_\tau)|^2$. The material derivative of $b$
gives the pullback of $-R_\epsilon$ up to the gradient of the
pressure term. Integrating in time we obtain, modulo gradients,
\[
 b(t)=(\nabla X_s)^{\mathsf T} b(s,X_s)-
      \int_s^t(\nabla X_\tau)^{\mathsf T}R_\epsilon(\tau,X_\tau)\dd\tau .
\]
By \eqref{pullbackfactor}, $\nabla X_\tau$ is uniformly bounded
in $L^3$. The $L^1_tL^{3/2}_x$ estimate on $R_\epsilon$ thus
makes the integral tend to zero in $L^1$.

We may now take the curl in distributions. The gradients
disappear and the second derivatives of $X_s$ cancel by symmetry,
leaving
\[
       (\nabla X_s)^{\mathsf T}W(b(s))(X_s)\nabla X_s
                   \longrightarrow W(u(t))
        \qquad\text{in distributions}.
\]
The norm in $L^p$ of the left hand side is bounded by
\[
 \norm{W(u(s))}_p+\norm{\Lambda-1}_{2p}\norm{W(u(s))}_{2p}
\]
by volume preservation and H\"older's inequality. The conclusion
follows from \eqref{pullbackfactor} and lower semicontinuity.
\end{proof}

\begin{proof}[Proof of Theorem~\ref{thm:main}]
For each $2\le p<\infty$ we can partition $[0,T]$ into finitely
many intervals as in Lemma~\ref{lem:curl}. Each contains a time $s$
at which $u(s)\in W^{1,2p}$ by \eqref{korn} and \eqref{eq:moments}.
Consequently $W(u)$ is bounded in $L^p$ at all times. Since
$\diver W(u)=\Delta u$ and the mean is conserved, the same is true
of $u$ in $W^{1,p}$.

To pass from boundedness to continuity, observe that we have
just obtained the uniform bound also with $2p$ in place of $p$.
Either endpoint of a short interval $I$ can therefore serve as
the initial time in the lemma. Applying \eqref{eq:prop-curl}
in both directions gives, for $s,t\in I$,
\[
 \big|\norm{W(u(t))}_p-\norm{W(u(s))}_p\big|
     \le 4p A_I\sup_{\tau\in I}\norm{W(u(\tau))}_{2p}.
\]
Thus the norm is continuous, and since distributional
continuity and the uniform bound imply weak continuity in $L^p$,
uniform convexity gives strong continuity. The same elliptic
estimate now yields $u\in C([0,T];W^{1,p})$, also for smaller
exponents by inclusion. In particular $\partial_tu\in L^1_tL^2_x$,
so we may test with $u$ to obtain energy conservation.
Theorem~\ref{strain} with $\beta=1$, $G(p)=p$ then gives
uniqueness and, in view of \eqref{eq:moments}, \eqref{strainrate}
and \eqref{eq:Xcontrol}, the estimate \eqref{eq:strong}.
\end{proof}

The $H^1$ bound in this proof depends on the choice of a time
in each of several short intervals. For a family with $A\le A_*$
and $\norm u_{L^\infty_tL^{2+\sigma}_x}\le M$, $\sigma>0$, one
can instead choose a single time on $[0,T]$ and compare each
solution with its spatial translates. This gives a uniform
$H^\beta$ bound for $0<\beta<\exp(-2(2+\sigma)A_*/\sigma)$
and hence a common modulus of stability by Theorem~\ref{strain}
(see \appref{app:transport}{translates}).

\section{Energy loss for shears of bounded variation}\label{sec:flat}
In comparing the rates at which different solutions dissipate
energy, as in Dafermos's entropy rate criterion~\cite{Dafermos},
one is led to maximize the initial rate of dissipation over all
solutions. If instead we first maximize the loss at time $T$
and then let $T\downarrow0$, we obtain a different rate for
shears with jumps. Both rates can be computed explicitly from
the jumps alone.

\begin{theorem}\label{flat:rates}
Let $u_0(x)=U(x_2)e_1$ on $\T^d$, where $U\in BV(\T)$ has jumps
$2b_i$. Put $R=\tfrac16\sum_i |b_i|^3$. Then
\begin{equation}\label{j:dynamic}
 \max_u\liminf_{t\downarrow0}\frac{\D_u(t)}t
   =\lim_{L\to\infty}L \varepsilon_U(L)
   =\frac14\lim_{T\downarrow0}\frac{\MaxLoss(T)}T=R .
\end{equation}
The maximum is attained by a solution for which the limit exists.
\end{theorem}

We begin by computing the flux needed to replace a jump by a
linearly expanding layer. The same calculation will suggest how
to assign a width to an arbitrary solution in terms of the
amount of momentum it transports across the sheet.

\subsection*{The flux across a jump}
Write $y=x_2$. If the mean velocity changes from $U$ to $v(t,y)$,
the flux $q$ across the sheet must satisfy
$\partial_t v+\partial_y q=0$. To find the least trace energy
needed to carry this flux, observe that a positive semidefinite
matrix with off-diagonal entry $q$ has trace at least $2|q|$,
with equality for
\begin{equation}\label{j:shearcost}
 \begin{pmatrix}|q|&q\\ q&|q|\end{pmatrix}
\end{equation}
in the first two coordinates and zero entries elsewhere. The
diagonal part contributes only a pressure gradient. Hence adding
this matrix to $(ve_1)^{\otimes2}$ gives a subsolution provided
$E(v)+\norm q_1\le E_0$.

To solve $\partial_t v+\partial_y q=0$ we write $v-U$ and
$-q$ as the derivatives in space and time of the same function.
For a jump $2b$ at $z=0$ replaced by a linear profile of width
$2|b|w$, integration of the difference between the profile and
the step, starting at the left edge of the layer, gives
\[
             \frac{\operatorname{sgn} b}{2w}(|b|w-|z|)_+^2 .
\]
We denote the sum of these functions over the jumps by $G_w$,
with $G_0=0$. For any nondecreasing Lipschitz function $w(t)$
with $w(0)=0$ and $|b_i|w<1/2$ for all $i$, the pair
\[
              v=U+\partial_y G_w,\qquad q=-\partial_t G_w
\]
therefore satisfies the momentum equation, even where layers
overlap. Indeed the series converges in $W^{1,\infty}$ since
the spatial and time derivatives of each term are bounded by
$|b_i|$ and $b_i^2\norm{w'}_\infty/2$, respectively.

As $w\downarrow0$ we have
\begin{equation}\label{ramps}
             E_0-E(v)=4Rw+o(w),\qquad \norm q_1\le4Rww' .
\end{equation}
For a step function with finitely many jumps both formulas
are exact as long as the layers are disjoint. Indeed, replacing
$b\operatorname{sgn}z$ by the ramp lowers the energy by
$2|b|^3w/3$. Since the primitive has constant sign and increases
in absolute value with $w$, the flux bound follows by
differentiating its $L^1$ norm, $|b|^3w^2/3$. For small $w$
this flux even minimizes the $L^1$ norm, as it vanishes on
more than half the circle and any other flux differs by a
constant.

For a general $BV$ profile we first retain a finite set of
jumps, so that the corresponding layers are disjoint for
small $w$. Replacing $U$ on either side of each of these jumps
by its trace changes the energy difference by $o(w)$. The
remaining error is bounded by $Cw$ times the tail of
$\sum_i b_i^2$, since $v$ stays bounded and each velocity
correction has $L^1$ norm $b_i^2w$.

If $R>0$ and $0<m<1$, the choice $w=mt$ therefore gives an
admissible subsolution for small times. Indeed, the mean loses
$4Rmt+o(t)$ in kinetic energy, whereas the stress carrying the
flux contributes at most $4Rm^2t$. At the final time
Theorem~\ref{rec} gives solutions whose velocities converge
strongly to $v(T)$ and whose losses therefore tend to
$E_0-E(v(T))$.

\subsection*{An arbitrary admissible solution}
Let $v$ and $q$ denote the averages of $u_1$ and $u_1u_2$ over
all variables except $y$, where $u$ is now any admissible solution.
Averaging the first component of \eqref{eq:euler} gives
$\partial_t v+\partial_y q=0$. By incompressibility and conservation
of momentum the average of $u_2$ vanishes, so $q$ is also the
average of $(u_1-v)u_2$. It follows that
\begin{equation}\label{j:budget}
        \D_u(t)+\norm{q(t)}_1\le E_0-E(v(t))
                   \le\mathcal W_U\left(\int_0^t\norm{q(s)}_1\ds\right).
\end{equation}
The first inequality is Cauchy--Schwarz on each slice. For the
second we apply \eqref{j:shearcost} and Proposition~\ref{spatial}
to the integrated flux, whose derivative is $U-v(t)$ at every
time by weak continuity.

The same ramps give the sharp spatial estimate
\begin{equation}\label{j:scalar}
 \lim_{L\to\infty}L\varepsilon_U(L)=R,\qquad
 \lim_{s\downarrow0}\mathcal W_U(s)/\sqrt s=\sqrt{8R}.
\end{equation}
The proof is given in \appref{app:shear}{small}. As
$\norm q_1\le E_0$, the second estimate in \eqref{j:scalar}
applies uniformly in $u$ for small $t$. To interpret the
integrated flux, recall that for the disjoint layers constructed
above from a finite step profile, \eqref{ramps} gives
$\int_0^t\norm{q(s)}_1\ds=2Rw(t)^2$. This suggests, for an
arbitrary solution, fixing $R'>R$ and defining $w$ by
\[
                 2R'w(t)^2=\int_0^t\norm{q(s)}_1\ds .
\]
On a common short interval the right hand side of
\eqref{j:budget} is then at most $4R'w$. Wherever $w>0$ the
width is locally absolutely continuous and
$4R'ww'=\norm q_1\le4R'w$. Hence $w$ is $1$-Lipschitz on the
whole interval and
\begin{equation}\label{j:width}
 \D_u(t)\le 4R'w(t)(1-w'(t))\quad\text{a.e.},\qquad
 \D_u(T)\le 4R'w(T).
\end{equation}
For a nonconstant finite step profile we may take $R'=R$.

\subsection*{The two rates}
\begin{proof}[Proof of Theorem~\ref{flat:rates}]
For $w(t)=mt$ the first inequality in \eqref{j:width} gives
$\D_u(t)\le4R'm(1-m)t$. To obtain the same bound on the slope
of any linear minorant of $\D_u$, suppose that $\D_u(t)\ge ct$
on $[0,T]$ with $c\ge0$, and put
$m=\sup_{0<t\le T}w(t)/t$. By \eqref{j:width},
\[
                  ww'\le w-\frac{ct}{4R'}
                       \le\left(m-\frac c{4R'}\right)t .
\]
Integrating from zero to $t$, dividing by $t^2/2$ and taking
the supremum gives $m^2\le m-c/(4R')$. Consequently
$c\le4R'm(1-m)\le R'$, whereas the bound on the loss at $T$
alone is $4R'mT$.

For a fixed solution we may take any positive $c$ below
$\liminf_{t\downarrow0}\D_u(t)/t$ by choosing $T$ sufficiently
small, whereas for the loss at $T$ alone we take $c=0$ and
use $m\le1$ uniformly in the solution. Letting $R'\downarrow R$
gives both upper bounds in \eqref{j:dynamic}. If we require a
loss of at least $ct$ throughout the interval, then for
$0\le c<R$,
\begin{equation}\label{j:trade}
 {\lim_{T\downarrow0}\frac1T
   \sup_{\substack{u:\ \D_u(t)\ge ct\\ 0\le t\le T}}\D_u(T)
       =2R\big(1+\sqrt{1-c/R}\big).}
\end{equation}
The upper bound corresponds to the larger root of $4Rm(1-m)=c$.
For $m$ just below this root the ramps opening at speed $m$
satisfy, by \eqref{ramps},
\[
  E_0-e_P(t)\ge 4Rm(1-m)t+o(t),\qquad
  E_0-E(v(T))=4RmT+o(T).
\]
Thus for any $c<d<4Rm$ we can require a loss of at least $dT$
at time $T$ while keeping the lower bound $ct$ up to that time.
For small $T$ both bounds hold with a margin proportional to
time, so the argument following Proposition~\ref{profile} applies.
Letting $d$ approach $4Rm$ and then $m$ the larger root proves
\eqref{j:trade}, including the terminal rate for $c=0$.

It remains to find a solution attaining the rate $R$. If $R=0$
the stationary shear will do. Otherwise take $w=t/2$. By
\eqref{ramps} the kinetic energy of the mean decreases by
$2Rt+o(t)$, while the stress contributes at most $Rt$. The
difference need not be nondecreasing. We subtract a further
$t^2$ to ensure strict positivity of the stress and take the
largest nondecreasing minorant on $[0,T]$, namely
\[
           d(t)=\min_{t\le s\le T}\{E_0-E(v(s))-Rs-s^2\}.
\]
The function in braces is continuous and equals $Rs+o(s)$,
so it is at least $Rs/2$ throughout for $T$ small enough.
Thus $d$ is continuous and nondecreasing, and a minimizing
$s$ satisfies $t\le s\le 2d(t)/R=O(t)$ by comparison with
$s=t$. It follows that $d(t)/t\to R$. The trace bound has
margin at least $t^2$, so the argument following
Proposition~\ref{profile} prescribes the loss $d$ exactly.
\end{proof}

For a nonconstant finite step profile and small $T$ we can
prescribe the loss $Rt$ exactly throughout $[0,T]$, but no
solution loses $4RT$ at $T$. In Appendix~\ref{app:shear} we prove
this assertion and extend \eqref{j:trade} to arbitrary
nondecreasing lower bounds.

\section{The initial dissipation of a curved vortex sheet}\label{sec:curved}
To see how to dispense with the averaging in the direction of
the shear, it is useful to give a second proof of the upper
bound for a flat sheet. Setting $m(t)=w(t)/t$ in \eqref{j:width}
and using $w'=m+tm'$, we obtain for a.e.\ small $t>0$
\begin{equation}\label{j:log}
 \frac{\D_u(t)}t+2R't\frac{\mathrm d}{\mathrm dt}m(t)^2
 \le 4R'm(t)(1-m(t))\le R'.
\end{equation}
On integrating against $\dt/t$ from $\delta$ to a fixed small
$t_0$, the derivative contributes only a boundary term, bounded
independently of $\delta$ since $0\le m\le1$. Dividing by
$\log(t_0/\delta)$ and letting first $\delta\downarrow0$ and
then $R'\downarrow R$ gives the desired estimate for the lower
limit.

For a curved sheet we have no analogue of the width $w$, but
the argument just given requires only that the quantity being
differentiated in \eqref{j:log} remain bounded. We shall obtain
an inequality of the same form with a normalized integral of
the relative energy in place of $2R'm^2$. The comparison fields
are obtained by bending the linear profiles of
Section~\ref{sec:flat} along the sheet and transporting them
with its initial normal velocity.

\subsection*{Approximation on a tubular neighbourhood}
Let $\Gamma$ be a simple closed regular $C^3$ curve in the plane
and $U$ a bounded solenoidal field, $C^1$ up to each side of
$\Gamma$ with bounded first derivatives there. Assume the normal
traces agree and the signed tangential jump $2q(s)$ is $C^2$ in
arclength $s$. In the plane the approximation problem reads
\[
 \varepsilon_U(L)=\inf\{E(U-b):\diver b=0,\ Db\succeq-L\Id\},
\]
where $b$ is globally Lipschitz and $U-b\in L^2$. Thus we
allow sheets of nonzero circulation and infinite total energy.

\begin{theorem}\label{j:curve}
Under these hypotheses,
\[
 {\lim_{L\to\infty} L \varepsilon_U(L)
                    =\frac1{48}\int_\Gamma |2q|^3\ds .}
\]
\end{theorem}
\begin{proof}
The same function $G_h$ will serve both as a correction to
the stream function in the upper bound and, with a change of
sign, as the off-diagonal entry of a positive stress in the
lower bound.

In a tube about $\Gamma$ we write $x=z(s)+r n(s)$, where $z$ is
parametrized by arclength, $\tau=z'$ and $Jn=\tau$ for a fixed
quarter turn $J$. We take the jump from $r<0$ to $r>0$ and use
the primitive of Section~\ref{sec:flat} with $w=h/2$, namely
\[
 a_h=\tfrac h2|q|,\qquad
 G_h=\frac{\operatorname{sgn}q}{h}(a_h-|r|)_+^2,\qquad
 B_h=U+J\nabla G_h ,
\]
extending $G_h$ by zero. The normal derivative of $G_h$ replaces
$q\operatorname{sgn}r$ in the tangential velocity by the ramp
$2r\operatorname{sgn}(q)/h$ inside the layer. The correction to
the normal velocity is $O(h)$. In fact, even at a zero of $q$,
\[
                   \partial_sG_h=q'(a_h-|r|)_+ .
\]
Thus on each side $G_h$ is $C^{1,1}$, with $\partial_s^2 G_h=O(h)$
and $\partial_s\partial_rG_h=O(1)$ a.e. The traces of $B_h$ agree
at the sheet and at the edges of the layer, so $B_h$ is globally
Lipschitz and solenoidal. Its only large derivative is the normal
derivative of the tangential component. In particular
$DB_h\succeq-(h^{-1}+C)\Id$ a.e.

Along each normal $\tfrac12\int|\partial_rG_h|^2\dr=h|q|^3/6$.
Since the area element is $(1+O(|r|))\ds\dr$, we obtain
\begin{equation}\label{j:fiber}
           E(U-B_h)=\frac h6\int_\Gamma |q|^3\ds+O(h^2).
\end{equation}
Taking $h=(L-C)^{-1}$ gives the upper bound.

For the reverse inequality we use $h=1/L$. The ramp saturates
the strain constraint to leading order. Indeed, the positive
matrix in \eqref{j:shearcost} with off-diagonal entry $-G_h$
in the frame $(\tau,n)$ gives the stress and force
\[
 Q=|G_h|\Id-G_h(\tau\otimes n+n\otimes\tau),\qquad
 F=\diver Q-\nabla|G_h|.
\]
In the layer we have
\[
 DB_h:Q=-L\tr Q+O(|G_h|),\qquad F=U-B_h+O(h).
\]
The first identity follows from the slope of the ramp and the
second from $\partial_s G_h=O(h)$. There is no boundary term
in $F$ since $Q$ is continuous. For any competitor $b$,
\[
 \int F\cdot(B_h-b)\dx=\int(Db-DB_h):Q\dx\ge-C\int|G_h|\dx\ge-Ch^2.
\]
Expanding around $B_h$ and completing the square gives
\[
 E(U-b)\ge E(U-B_h)+\int F\cdot(B_h-b)\dx-E(U-B_h-F).
\]
The last term is $O(h^3)$ since the layer has area $O(h)$.
This proves the lower bound by \eqref{j:fiber}.
\end{proof}

\subsection*{Admissible flows in the plane}
We follow the notation and numbering of the preprint of
Mengual and Sz\'ekelyhidi~\cite{Sheet}. Let $0<\alpha<1$ and
let $\Gamma$ be a simple closed regular $C^{5,\alpha}$ curve
in $\R^2$, parametrized by arclength $s\mapsto z(s)$. Let
$\gamma\in C^{4,\alpha}(\Gamma)$, $\gamma\not\equiv0$.
The initial velocity $U$ is the Biot--Savart field of
$\gamma\,\dd s$ on $\Gamma$. We impose no restriction on
the sign of $\gamma$ or on the total circulation.

For smooth vortex sheets of zero total circulation,
Shvydkoy~\cite[preprint, Corollary~5.1]{Shvydkoy} proved
conservation of energy. In our case only the initial vorticity
is assumed to be a vortex sheet. There need be no interface
at positive times.

Let $(v,p)$ be a bounded weak solution with the weak$^*$ time
traces of \cite[Def.~1.1]{Sheet}. We write $e=|v|^2/2$. For a
smooth compactly supported weight $\phi$, the dissipation up to
time $t$ is defined as in \cite[(1.9)]{Sheet} by
\[
 \D_v(t;\phi)=\int_0^t\!\int
  \big(e\pa_\tau\phi+(e+p)v\cdot\nabla\phi\big)\dx\dd\tau
                       -\left[\int e\phi\dx\right]_0^t .
\]
As in \cite[Def.~1.3]{Sheet} we assume that the dissipation
has compact support and that $\D_v(t;1)\ge0$ (global
admissibility). Since the kinetic energy may be infinite, we
specify how the total dissipation is defined. In the interior
of the time interval $\mathfrak D=-\partial_t e-\diver((e+p)v)$
is the local energy defect of Duchon and Robert~\cite{DR}.
Including the initial trace in $\mathfrak D$, we obtain for
a spatial test $\zeta$ and $\eta\in C_c^\infty([0,T))$
\[
 -\int_0^T\eta'(t)\D_v(t;\zeta)\dt
 =\ip{\mathfrak D}{\eta\zeta}
 =\int_0^T\!\int\big(e\eta'\zeta+(e+p)\eta v\cdot\nabla\zeta\big)\dx\dt
    +\eta(0)\int\tfrac12|U|^2\zeta\dx .
\]
Thus any two spatial cutoffs equal to one near the spatial
projection of $\operatorname{supp}\mathfrak D$ give the same
total dissipation for a.e.\ $t$. This follows by applying the
identity to their difference, since $\eta(0)$ is arbitrary.
For the upper bounds this a.e.\ value suffices. We keep the
prescribed traces for statements at individual times.

\begin{theorem}\label{c:curve}
For any nonnegative smooth compactly supported weight $\phi$, or
$\phi=1$, every such solution satisfies
\begin{equation}\label{c:sharp}
 \liminf_{t\downarrow0}\frac{\D_v(t;\phi)}t
    \le \frac1{48}\int_\Gamma\phi(0,z(s))|\gamma(s)|^3\ds .
\end{equation}
The same bound holds for the essential lower limit. In particular
\begin{equation}\label{c:global}
 {\sup_v\liminf_{t\downarrow0}\frac{\D_v(t;1)}t
                =\frac1{48}\int_\Gamma |\gamma|^3\ds .}
\end{equation}
Here each solution may be defined on its own positive time interval.
The supremum is unchanged if restricted to solutions with an initial
right derivative of cumulative dissipation.
\end{theorem}

In view of the construction of Mengual and Sz\'ekelyhidi it
remains to prove the upper bound. As in the flat case we
estimate logarithmic averages of the quotient in \eqref{c:sharp},
which suffices for the lower limit and even the essential lower
limit, but gives no corresponding bound for the upper limit.

\begin{proof}[Proof of Theorem~\ref{c:curve}]
For comparison up to a small time $h>0$ we would like to use
the field $B_h$ of Theorem~\ref{j:curve}, suitably transported,
since its error at the initial time gives exactly the desired
constant. At intermediate times $t\ll h$, however, the transition
layer of this field is too wide. We shall keep the strain of
the wider profile in the relative energy inequality and replace
$B_h$ by $B_t$ only in the relative velocity. The cancellation
which permits this replacement comes from writing the difference
of the two profiles as a rotated gradient supported in the
wider layer.

The initial field $U$ is $C^2$ up to the sheet on either side,
with common normal trace $V_n$ and tangential jump $2q$, where
$2|q|=|\gamma|$ (see \appref{app:plane}{regularity}).

\smallskip\noindent\emph{Transport of the comparison field.}
With the notation of Theorem~\ref{j:curve} we have
\begin{equation}\label{c:ramp}
 \nabla B_h=\frac2h f_h\,\tau\otimes n+O(1),\qquad
 f_h=\operatorname{sgn}(q)\,\mathbf1_{\{|r|<a_h\}},\qquad |f_h|\le1 .
\end{equation}
Moreover, inserting the weight in \eqref{j:fiber} gives
\begin{equation}\label{c:init}
 \tfrac12\int \phi(0,x)|B_h-U|^2\dx
   =h R(\phi)+O(h^2),\qquad
 R(\phi)=\tfrac1{48}\int_\Gamma\phi(0,z)|\gamma|^3\ds .
\end{equation}

To cancel the contribution of the large normal derivative
of the tangential velocity to the acceleration, we transport
the profile with the initial normal velocity of the sheet.
We do this at the level of the stream function to preserve
incompressibility. Write $U=J\nabla\psi$ and extend $V_n n$
constantly along the normals near $\Gamma$, multiplying by a
smooth cutoff in the tube. Denoting this extension by $V$,
we set for $h$ small and $0\le t\le h$
\[
 X_t(x)=x-tV(x),\qquad
 b_h(t)=J\nabla\big((\psi+G_h)\circ X_t\big).
\]
Thus $b_h$ is solenoidal and the centre of the ramp on each
normal has moved a distance $tV_n$. We claim that its acceleration
$R_h=\pa_t b_h+(b_h\cdot\nabla)b_h$ stays bounded in $L^2$,
\begin{equation}\label{c:acc}
 \norm{b_h}_\infty\le C,\qquad \norm{\nabla b_h}_\infty\le C/h,\qquad
                     \norm{R_h(t)}_2\le C .
\end{equation}
Indeed, $X_t$ is bi-Lipschitz and the chain rule gives
$b_h=J(\nabla X_t)^\top J^\top(B_h\circ X_t)$. The matrix
factor is affine in $t$, equals $\Id$ at zero and has bounded
first derivatives.
By \eqref{c:ramp} the only large derivative of $B_h$ is in the
normal direction. In $R_h$ it is multiplied by
\[
 n\cdot(\pa_t X_t+\nabla X_t\,b_h)=b_h\cdot n-V_n+O(t)=O(h)
\]
on the moving layer, since the ramp changes the normal component
of $U$ by $O(h)$ there. All remaining terms are bounded on
compact sets. At infinity $b_h=U$, with $U=O(|x|^{-1})$ and
$\nabla U=O(|x|^{-2})$.

\smallskip\noindent\emph{Relative energy on the plane.}
For a compactly supported weight $\phi$ we write $w_h=v-b_h$
and $F_h^\phi(t)=\frac12\int\phi(t)|w_h(t)|^2$. Testing
against the moving field gives
\begin{align}
 F_h^\phi(t)+\D_v(t;\phi)
 &= F_h^\phi(0)-\int_0^t\!\int\phi
        \big(w_h\cdot R_h+w_h^\top\nabla b_h\,w_h\big)\dx\dd s
       \notag\\
 &\quad+\int_0^t\!\int\left[
   \tfrac12|w_h|^2(\pa_s\phi+v\cdot\nabla\phi)
                +p w_h\cdot\nabla\phi\right]\dx\dd s .
 \label{c:local}
\end{align}
For compactly supported weights this follows by testing momentum
with $\phi b_h$ and expanding the square. For each fixed $h$
we can approximate this Lipschitz test uniformly, with its first
derivatives converging in $L^1$ on a common compact cylinder.
Boundedness of $v,p$ and the weak$^*$ traces justify the identity
at every endpoint, in particular at $t=h$.

Even when the total energy is infinite we can work on a fixed
compact set. For the total dissipation we use a smooth spatial
cutoff equal to one near both the sheet and the projection of
the support of the dissipation. For this or any other test $\phi$
we choose a second, nonnegative cutoff $\chi$ equal to one
there and on the spatial support of $\phi$. Then
$\D_v(t;\chi)=\D_v(t;1)\ge0$ for a.e.\ $t$, and \eqref{c:local}
gives
\begin{equation}\label{c:finite}
                 F_h^\chi(t)\le C_\chi h \qquad(0\le t\le h).
\end{equation}
Indeed, all terms on the right are $O_\chi(h)$ by boundedness
of velocity and pressure and \eqref{c:acc}. The part of
$\nabla b_h$ of order $1/h$ is supported on a set of area $O(h)$
at each time. Weak lower semicontinuity extends the estimate
to every $t$. In \appref{app:plane}{infinity} we show that
\eqref{c:finite} holds even with $\chi=1$, irrespective of the
circulation.

Returning to $\phi$, we can now estimate the last line of
\eqref{c:local} and the acceleration term by Cauchy--Schwarz,
gaining a factor $\sqrt h$. Thus
\begin{equation}\label{c:rel}
 \D_v(h;\phi)+F_h^\phi(h)\le
 hR(\phi)-\int_0^h\!\int \phi\, w_h^\top\nabla b_h\,w_h\dx\dd t
       +O_\phi(h^{3/2}).
\end{equation}
\smallskip\noindent\emph{Comparison of the two widths.}
In the remaining term, involving the strain of $b_h$, only
the product of the tangential and normal components of $w_h$
enters to leading order. Writing $\Pi(w)=(w\cdot\tau)(w\cdot n)$,
we have
\begin{equation}\label{c:work}
 \int\phi\,w_h^\top\nabla b_h\,w_h\dx
   =\frac2h\int \phi(f_h\circ X_t)\Pi(w_h)\dx+O_\phi(h)
\end{equation}
by \eqref{c:ramp} and \eqref{c:finite}, since $X_t$ preserves
each normal and $\nabla X_t=\Id+O(t)$. We claim that
\[
 \int\phi(f_h\circ X_t)\big(\Pi(w_h)-\Pi(w_t)\big)\dx=O_\phi(h^2).
\]

With $G=(G_t-G_h)\circ X_t$ we have $w_h-w_t=J\nabla G$.
Since $Jn=\tau$,
\[
 \Pi(w_h)-\Pi(w_t)=w_t\cdot\nabla G
                    -((w_h+w_t)\cdot\tau)\,\partial_\tau G .
\]
The tangential derivative of $G$ is $O(h)$, as the change of
variables adds at most $O(t)$ times a bounded normal derivative.
The last term thus contributes $O_\phi(h^2)$, since both
velocities are bounded and the layer has area $O(h)$.

For the first term such an estimate is insufficient, since
$\partial_n G$ can be of order one throughout the layer.
However, the layers are nested and the signs agree on each
normal, so that
\[
 (f_h\circ X_t)\nabla G=\nabla\big((|G_t|-|G_h|)\circ X_t\big)
 \quad\text{a.e.}
\]
As $w_t$ is solenoidal, we can now integrate by parts to put
the derivative on $\phi$, leaving a function of size $O(h)$
on a set of area $O(h)$. This proves the claim. Using
$2|\Pi(w_t)|\le |w_t|^2$ in \eqref{c:work} and $\phi\ge0$,
we obtain from \eqref{c:rel}
\begin{equation}\label{c:critical}
 \D_v(h;\phi)+F_h^\phi(h)\le h R(\phi)
       +\frac2h\int_0^h F_t^\phi(t)\dt+O_\phi(h^{3/2}).
\end{equation}
The reason for replacing $F_h^\phi(t)$ under the integral by
$F_t^\phi(t)$ is now apparent. The parameter $h$ occurs only
in the upper limit, so we can differentiate the integral to
recover $F_h^\phi(h)$ for a.e.\ $h$ without differentiating
the comparison field. Dividing by $h$ and combining the two
terms as in \eqref{j:log}, we obtain
\[
 \frac{\D_v(h;\phi)}h+
 h\frac{\dd}{\dd h}\left(\frac1{h^2}\int_0^h F_t^\phi(t)\dt\right)
 \le R(\phi)+O_\phi(\sqrt h).
\]
Since $F_t^\phi(t)=O_\phi(t)$, the expression in parentheses
is bounded. We integrate against $\dd h/h$ from $\delta$ to a
fixed small $h_0$ and divide by $\log(h_0/\delta)$. The boundary
term and the averaged error tend to zero as $\delta\downarrow0$.
Thus the upper limit of the logarithmic averages is at most
$R(\phi)$, proving \eqref{c:sharp} even for the essential lower
limit.

\smallskip\noindent\emph{Sharpness.}
For fixed $N$ the initial rate in the construction of Mengual
and Sz\'ekelyhidi is quadratic in the opening speed $c$.
Completing the square in \cite[(1.17)--(1.19)]{Sheet} gives
\[
 \frac{1-(2N)^{-2}}{48}\int_\Gamma|\gamma|^3\ds
       -\bar a_N\int_\Gamma|\gamma|(c-c_*)^2\ds ,
 \qquad c_*=\bar c_N|\gamma|/2 ,
\]
where $\bar a_N=(2N+1)/(3(2N-1))$ and
$\bar c_N=(2N-1)/(4N)$. As in \cite[(1.21)]{Sheet}, we use
$c=\bar c_N(|\gamma|*\eta_\epsilon)/2$ with $\eta_\epsilon$
the periodic heat kernel. Then $c\to c_*$ uniformly and each
speed has a positive minimum even if $\gamma$
vanishes on an arc. This is enough for the construction in
\cite[Thm.~1.2, Lemma~4.1 and \mbox{\S\S5--6}]{Sheet}, since the
authors divide by $\gamma$ only on the support of a cutoff
where $|\gamma|$ is bounded below
\cite[Remark~5.2 and (5.13)]{Sheet}. By \cite[Prop.~3.3 and
Lemma~A.1]{Sheet} the total dissipation equals the energy
difference in \cite[(1.19)]{Sheet}. For sufficiently small
smoothing parameters the rate is positive, giving global
admissibility on a time interval depending on the parameter
and on $N$. Letting $N\to\infty$ proves \eqref{c:global} as a supremum.
\end{proof}

\subsection*{Dissipation on a moving arc}
To localize the estimate to a moving arc as in
\cite[Thm.~1.3]{Sheet}, we must control the flux at its ends.
Suppose the cumulative dissipation up to time $t$ is given by
a signed space-time Radon measure $\mu$, with the initial trace
included in the energy identity. Assume that for small $t$
the support lies within distance $C t$ of $\Gamma$. Let
$\sigma(t,x)$ be a $C^1$ circle-valued arclength label in a
fixed tube, with $\sigma(0,z(s))=s$. For an interval $I$ of
labels we write
\[
  \D_I(t)=\int_{[0,t]\times\R^2}\mathbf1_I(\sigma(\tau,x))\dd\mu(\tau,x).
\]
In \cite{Sheet} one obtains $\sigma$ by inverting
$x=z(t,s)+r n_0(s)$ on a fixed tube.

\begin{proposition}\label{c:arc}
Under these assumptions
\[
 \liminf_{t\downarrow0}\frac{\D_I(t)}t
       \le \frac1{48}\int_I |\gamma(s)|^3\ds .
\]
For the data of \cite[Thm.~1.3]{Sheet}, in particular $|\gamma|>0$ a.e.,
this upper bound is sharp as a supremum over admissible flows with
the stated strip and measure properties.
\end{proposition}
\begin{proof}
Since $\mu$ is signed, it does not suffice to approximate
$\mathbf1_I$ from above. Let $\eta_\delta$ be a smooth
approximation with values in $[0,1]$ and uniformly bounded
variation, agreeing with $\mathbf1_I$ outside the
$\delta$-neighbourhood of the endpoints. Apply \eqref{c:sharp}
to $\eta_\delta(\sigma)$ multiplied by a fixed cutoff equal to
one near $\Gamma$. The proof of \eqref{c:sharp} applies without
change to $C^1$ weights.

In the coordinates given by $\sigma$ and signed distance to
$\Gamma$, the error is confined to two rectangles of width $O(t)$
and length $O(\delta)$ about the endpoints. The local energy identity
there gives, for every small $t$,
\begin{equation}\label{arc:error}
 \left|\D_I(t)-\int_{[0,t]\times\R^2}\eta_\delta(\sigma)\dd\mu\right|
 \le Ct(\delta+t)
\end{equation}
(see \appref{app:plane}{endpoints}). After division by $t$
the bound follows from the essential lower limit in
\eqref{c:sharp} by letting $\delta\downarrow0$.

If $|I|=0$, the choice $\eta_\delta=0$ gives
$|\D_I(t)|\le Ct^2$ as $\delta\downarrow0$, so equality holds.

For $|I|>0$ we use the solutions of \cite[Thm.~1.3 and (1.21)]{Sheet}
with minimum arc length at most $|I|$ and opening parameter $1/2$.
As explained just before that theorem, their dissipation is a
Radon measure supported in the closed strip. There the indicator
of the strip over $I$ agrees with $\mathbf1_I(\sigma)$, so their
interval test with initial time zero gives $\D_I(t)$. A change
of label alters this quantity by $O(t^2)$
(\appref{app:plane}{endpoints}). For fixed $N$, as the smoothed
speeds approach the optimizing speed, the interval functional
converges to $(1-(2N)^{-2})\int_I|\gamma|^3\ds/48$.
The asserted sharpness follows on letting $N$ tend to infinity.
\end{proof}

\section*{Use of AI}
Our starting point in studying the converse to weak--strong
uniqueness for stationary flows was the hyperbolic saddle of
Section~\ref{sec:saddle}. We found that by choosing the Reynolds
stress suitably we could make the mean flow lose more kinetic
energy than the oscillations realizing the stress required. This
allowed us to construct distinct admissible solutions by convex
integration.

We subsequently observed that a solution whose energy falls
below its initial value, even at a single time, admits infinitely
many continuations. This led us to consider the maximal loss
of energy at a prescribed time. With Astra's help we developed
these observations into the variational characterization
\eqref{intro:dual} of the maximal energy loss.

We also used Astra to check the proofs, combine related lemmas,
work out some technical details in the appendices and revise
the exposition. We take full responsibility for the paper.

\appendix

\section{Regularization and periodic realization}\label{appendix}

\subsection*{Forward averaging}\label{proof:averaging}
\begin{proof}[Proof of Lemma~\ref{forward}]
To preserve the initial trace we use a common radius $h(t)$
for spatial mollification and forward averaging in time, with
$h(a)=0$. Allowing the radius to vary introduces an error in
the momentum equation, but the correction to the flux is
proportional to $h'$ and can therefore be made small compared
with $\rho$ in \eqref{slack}.

A bar will denote integration in $(\tau,z)$ against a smooth
probability density compactly supported in $(0,1)\times B_1$
and even in $z$, with the fields evaluated at
\[
                       (t+h(t)\tau,x+h(t)z).
\]
For a measure this means integration against the corresponding
rescaled kernel, periodized in space. Differentiating the average
gives the momentum equation for $\bar u$ with flux
\[
      \bar P+h'\,\overline{\tau P-z\otimes u-u\otimes z}-c(t)\Id .
\]
Indeed, differentiating the time shift produces the term in
$\tau P$. To put the derivative of the spatial shift in
divergence form we use
$\diver(z\otimes u+u\otimes z)=(z\cdot\nabla)u$.
The calculation extends to measures by ordinary mollification.
It remains to choose $c$ so that the trace energy equals
$\overline{e_P}$. The mixed terms integrate to zero by translation
and evenness, leaving $c=\tfrac2d h'\overline{\tau e_P}$.

For $h'\ge0$ the term in $\tau P$ is positive semidefinite.
Completing the square with $u-h'z$ and using $\bar z=0$, we
see that the flux dominates
\[
    \bar u^{\otimes2}
      +\big(\rho(t)-(h')^2-\tfrac2d E_0 h'\big)\Id .
\]
Here we used $|z|\le1$ and the monotonicity of $\rho$.
We take $h(a)=0$ and choose $h'$ to be a smooth positive
minorant of $\eps e^{a-t}\min(1,\rho(t))$ on $(a,\infty)$.
For small $\eps$ the stress is strictly positive. If $e_P$ is
continuous and nonincreasing on $(a,\infty)$ we may also raise
the trace energy from $\overline{e_P}$ to $e_P$ by adding an
isotropic stress.

As $\eps\downarrow0$, both $h$ and $h'$ tend uniformly to zero.
Testing against smooth spatial fields gives convergence of
$\bar u$ to $u$ uniformly in time on compact intervals by weak
continuity, and the same argument gives the weak trace $u(a)$
for each $\eps$. The forward averages of $e_P$ converge at
its Lebesgue points and hence in $L^1$ on compact intervals.

For the flux, note that the factor $1+h'\tau$ multiplying $P$
is precisely the Jacobian of the change of variables in the
average. On $[a,b]$ the lower endpoint is fixed, and the extra
strip at $b$ has trace mass at most $2E_0\sup h$. All correction
terms other than the Jacobian tend to zero in $L^1$, which
proves weak$^*$ convergence of the flux.

We apply Proposition~\ref{realization} to the regularized pair
with initial time $a$. The tests in \eqref{testcontrol} are the
first $j$ members of dense families of smooth spatial tests in
$L^2$ for the velocity and in the uniform norm for the flux,
with tolerance $1/j$. Products of the latter tests with continuous
functions of time suffice by density. This gives the asserted
limits along any sequence $\eps_j\downarrow0$.
\end{proof}

\subsection*{Regularization of the subsolution}\label{proof:regularization}
\begin{proof}[Proof of Lemma~\ref{regularize}]
For the first assertion add $(a/2d)\Id$ to the flux in
\eqref{budget} and apply the preceding construction with initial
time zero and $\rho=a/(2d)$. Since $a$ is nondecreasing, the
trace energy of the corrected flux is at most $E_0-3a$. The
energy bound implies strong convergence to the initial datum
in $L^2$.

Even when $U$ is stationary and bounded, this construction
need not give a bounded flux near $t=0$. In this case we first
mollify $w$ and $R+S$ in \eqref{mix} on a larger spatial scale,
keeping $U$ fixed. By \eqref{mixbounds},
\[
           \norm w_2+\tr(R_t+S_t)(\T^d)\le C_U\theta .
\]
Let $J_\ell$ denote averaging over the translations $x+\ell z$
against a smooth even probability density supported in $B_1$.
For solenoidal $b$ we have $\partial_\ell J_\ell b=-\diver\mathcal B_\ell b$,
where $\mathcal B_\ell b$ is the same average of
$-z\otimes b-b\otimes z$. We replace $w$ by $J_\ell w$ and $R+S$ by
\[
 J_\ell(R+S)+Z+|Z|\Id,\qquad
 Z=\theta'\int_0^\ell\mathcal B_s U\ds+\ell'\mathcal B_\ell w .
\]
The two terms of $Z$ compensate respectively for averaging
$\theta' U$ in \eqref{smallpart} and for the variation of $\ell$.
Thus the momentum equation is preserved. The matrix inequality
follows from Jensen's inequality and $Z+|Z|\Id\succeq0$.

We choose first the averaging radius $\ell$ and then the
exponent $m$ in \eqref{weights}. For $\ell$ a power of $r$,
the correction is of order $\theta\ell/r$ in $L^1$. To make
this $o(a)$, where $a=\theta r^{d+2}$, we take $\ell=r^{d+5}$.
The flux of mass $O(\theta)$ averaged at this scale is bounded
pointwise by $C_U\theta\ell^{-d}$. Taking $m=2+d(d+5)$ gives
$\theta=r^2\ell^d$. More precisely, since
$r'\le 2c_*\norm U_\infty$,
\[
 \norm Z_1\le C_U(\theta'\ell+\theta\ell')
            \le C_U\theta\ell/r=C_Uar^2,\qquad
 \norm{J_\ell(R+S)}_\infty\le C_U\theta\ell^{-d}=C_Ur^2 .
\]
Taking $t_*$ smaller makes the additional trace energy at most $a/4$.
Also $\norm Z_\infty\le C_U(|\theta'|\ell+|\ell'|\theta\ell^{-d/2})$
tends to zero at the origin. Hence the flux is bounded and its
trace tends uniformly to $|U|^2$ in the essential supremum norm.

We may now add $(a/2d)\Id$ and apply the same forward averaging
as before. Its formula preserves boundedness, and if $|U|^2$ is
continuous the trace still converges uniformly, since both $h$
and $h'$ tend to zero at the origin.
\end{proof}

\subsection*{Prescription of the energy at every positive time}\label{proof:realization}
We give the periodic version of the construction of De Lellis
and Sz\'ekelyhidi~\cite[Proposition~2]{DLS} (Proposition~3.3
in the preprint). Since we require strong continuity in time,
it is important that the energy converge to the prescribed
value at \emph{every} positive time. We shall estimate the gain
in energy uniformly on compact subintervals of $(0,\infty)$
(see also Wiedemann~\cite[Theorem~2 and Remark~3]{W}).

\begin{proposition}\label{realization}
Let $V,P$ be continuous on $(0,\infty)\times\T^d$ and satisfy
\[
 \diver V=0,\qquad \partial_t V+\PP\diver P=0,\qquad
                  P-V^{\otimes2}\succ0
\]
with $P$ symmetric. Suppose $V(t)\rightharpoonup U$ in $L^2$
as $t\downarrow0$ and $\bar e=\frac12\tr P$ has bounded spatial
integral uniformly in time. There is a weak Euler solution $v$
with weak initial trace $U$, strongly continuous in $L^2$ for $t>0$,
such that
\[
         \tfrac12|v(t,\cdot)|^2=\bar e(t,\cdot)
             \quad\text{a.e. in space for every }t>0 .
\]
If $\int\bar e(t)\dx\to E(U)$, then $v$ is strongly continuous at
zero as well. Given any finite collection of $L^2$ vector and matrix
fields $g,H$ and a positive continuous tolerance $\varepsilon(t)$ on
$(0,\infty)$, one may impose
\begin{equation}\label{testcontrol}
 |\ip g{v(t)-V(t)}|+
 \left|\int H:(v(t)^{\otimes2}-P(t))\dx\right|
       \le\varepsilon(t)\qquad(t>0).
\end{equation}
\end{proposition}

We call a pair $(w,S)$ as above with the same initial value and
$\tfrac12\tr S=\bar e$ a \emph{strict subsolution}. We shall
reduce the energy deficit
\[
 d_w(t)=\int_{\T^d} D_w(t,x)\dx,\qquad
 D_w=\bar e-\tfrac12|w|^2=\tfrac12\tr\mathcal R(w,S),
 \qquad \mathcal R(w,S)=S-w^{\otimes2},
\]
uniformly on compact subintervals of $(0,\infty)$.

\begin{lemma}\label{improvement}
Let $(w,S)$ be a strict subsolution and $J=[a,b]\subset(0,\infty)$,
$a<b$. For any $\delta>0$ there is a strict subsolution
$(\widetilde w,\widetilde S)$ agreeing with $(w,S)$ outside
$J'=[a/2,2b]$ such that $\max_J d_{\widetilde w}\le\delta$.
The pairings of both increments with any prescribed finite
collection of vector and matrix fields in $C(J';L^2)$ may be made
arbitrarily small, uniformly on $J'$.
\end{lemma}

\begin{proof}[Proof of Proposition~\ref{realization}]
Starting with $(w_0,S_0)=(V,P)$, we apply the lemma successively
on the intervals $[1/(n+1),n+1]$ with errors $4^{-n}$. Including
$w_{n-1}$ among the velocity tests at step $n$ and using the
fixed trace, we can arrange that
\[
 \tfrac12\norm{w_n-w_{n-1}}_2^2
 \le d_{w_{n-1}}-d_{w_n}+4^{-n}\le4^{1-n}+4^{-n}
\]
on every compact time interval in $(0,\infty)$ for all sufficiently
large $n$. Consequently the velocities converge locally uniformly
in time in $L^2$ to a field $v$. As
$\norm{S_n-w_n^{\otimes2}}_1\le2d_{w_n}\to0$, the limit solves
Euler and has the prescribed energy density at every positive time.

For \eqref{testcontrol} we require at step $n$ that the pairings
of the two increments have sum of absolute values at most
$2^{-n}\varepsilon(t)$. This is possible since $\varepsilon$ has a
positive minimum on the support of the perturbation. We can sum
these inequalities and pass to the limit since the prescribed trace
bounds the fluxes in $L^\infty$ on compact cylinders.
For the trace at zero, testing the momentum equation of each
iterate with a smooth solenoidal $g$ gives, uniformly in $n$,
\[
 |\ip{w_n(t)-U}g|\le 2t\norm{Dg}_\infty\sup_s\int\bar e(s)\dx .
\]
Passing to the limit and using density gives the weak trace.
If $\int\bar e(t)\dx\to E(U)$ as $t\downarrow0$, the convergence is strong since the norms converge as well.
\end{proof}

Let $\xi$ be a unit eigenvector of $\mathcal R(w,S)$
corresponding to its largest eigenvalue $\lambda$. To vary
$w$ in the direction $\xi$, decompose $w=(w\cdot\xi)\xi+p$.
The mixed terms involving $p$ can be cancelled by varying $S$
in the direction $H=\xi\otimes p+p\otimes\xi$. In fact,
$\tr H=0$ and
\begin{equation}\label{segment}
 \mathcal R(w+s\xi,S+sH)
   =\mathcal R(w,S)-(s^2+2s\,w\cdot\xi)\xi\otimes\xi .
\end{equation}
Since $\lambda\le2\bar e$ and $|w|\le\sqrt{2\bar e}$, the
right hand side stays positive definite for
$|s|\le A:=\lambda/(4\sqrt{2\bar e})$. Moreover
$\lambda\ge2D_w/d$, whence
\begin{equation}\label{amplitude}
                 A^2\ge\frac{D_w^2}{8d^2\bar e}.
\end{equation}

The segment in \eqref{segment} is also the range of a plane wave
solving the linear equations. A unit vector $k\perp\xi$ with
$p=|p|k$ (arbitrary if $p=0$) satisfies $Hk=|p|\xi$. We can
therefore use the phase $\psi=k\cdot x-|p|t$.

To localize the wave without introducing an error in the equations
we apply the cutoff to a potential. We set
\begin{equation}\label{operator}
 z=\xi\,\partial_k\varphi-k\,\partial_\xi\varphi,\qquad
 W=\Delta z,\qquad T=-2\partial_t Dz .
\end{equation}
Since $\diver z=0$, $T$ is symmetric and
trace free and $2\diver Dz=\Delta z$ gives
$\partial_tW+\diver T=0$. For a smooth cutoff $\chi$ compactly
supported in a space-time coordinate box we take
$\varphi=A N^{-3}\chi\cos(N\psi)$ and extend the fields by zero.
Only the terms in which all three derivatives fall on the
cosine are of order one. Thus
\begin{equation}\label{wave}
 (W_N,T_N)=A\chi\sin(N\psi)(\xi,H)+O(N^{-1})
\end{equation}
uniformly for fixed $\chi$. Since the wave is localized in a
coordinate box, $k$ need not be a rational direction. Integration
by parts along $k$, with $|k|=1$, bounds pairings with smooth
tests by $O(N^{-1})$ uniformly in time. Applying the same
argument to $\cos(2N\psi)$ gives the kinetic energy of the wave,
$\tfrac14 A^2\int\chi^2\dx+O(N^{-1})$.

\begin{proof}[Proof of Lemma~\ref{improvement}]
We next superpose finitely many such waves to decrease
$\max_J d_w$ by a fixed amount whenever it exceeds $\delta$.
If the supports of the cutoffs were disjoint in time, the gain
in energy would vanish at the ends of their supports. We allow
the cutoffs to overlap, also at the endpoints of $J$, and
separate the spatial frequencies to estimate the cross terms.

With $M=\max_{J'\times\T^d}\bar e$, continuity and
\eqref{amplitude} give a cover of $J\times\T^d$ by coordinate
boxes in $(a/2,2b)\times\T^d$, each carrying a fixed segment
such that
\[
 \mathcal R(w+s\xi_i,S+sH_i)\succ0\quad (|s|\le A_i),
 \qquad A_i^2\ge\frac{D_w^2}{16d^2 M}.
\]
Here we used compactness of the segment and allowed a factor of
two in \eqref{amplitude}. Refining the cover with the doubled
cubes of a sufficiently fine grid gives a subordinate smooth
partition of unity $\chi_i\ge0$ on $J\times\T^d$ with sum
at most one everywhere and overlap bounded by $C_d$.

In the $i$-th box we use the perturbation \eqref{wave} with
frequency $iN$. Adding all the perturbations to $(w,S)$ gives
a pair $(w_N,S_N)$. Up to a uniform error of
order $N^{-1}$, the new pair is a convex combination of points
on the segments and of $(w,S)$. By convexity of
$w\mapsto w^{\otimes2}$ and compactness of the supports it
remains a strict subsolution for large $N$. The pairings of
the increments tend uniformly to zero by density of smooth
tests in $C(J';L^2)$.

On an overlap the cross terms have spatial frequencies of length
$N|ik_i\pm jk_j|\ge N|i-j|$ and hence contribute $O(N^{-1})$
after integration. The pairing with $w$ also tends uniformly to
zero. Since $\sum_i\chi_i^2\ge 1/C_d$ on
$J\times\T^d$ by the overlap bound, we obtain uniformly on $J$
\[
 d_{w_N}(t)=d_w(t)-\frac14\int_{\T^d}\sum_i A_i^2\chi_i^2\dx+o(1)
           \le d_w(t)-\frac{c_d}{M}d_w(t)^2+o(1).
\]
For $c_d$ sufficiently small the map
$x\mapsto x-c_dx^2/M$ is increasing on $[0,M]$. Taking the
maximum on $J$ gives a decrease of at least $c_d\delta^2/(2M)$
for large $N$ whenever $\max_J d_w>\delta$. Since $M$ is fixed
by the trace, finitely many steps suffice, and the prescribed
tolerances can be divided among them.
\end{proof}

\begin{corollary}\label{distinct}
Under the assumptions of Proposition~\ref{realization}, suppose
the initial velocity $U$ is nonconstant. For any positive continuous
function $a$ on $(0,\infty)$ there are infinitely many such solutions
with the same energy density $\bar e$ whose pairings with $U$
are distinct at every $t>0$ and satisfy
$|\ip U{v(t)-V(t)}|\le a(t)$.
\end{corollary}
\begin{proof}
We first construct strict subsolutions with distinct scalar
products against $U$ at each positive time. Since $U$ is
nonconstant, there exists a mean-zero solenoidal trigonometric
polynomial $w$ with $\ip Uw=1$. The tensor $R=2D\Delta^{-1}w$
is symmetric and trace free, and $\diver R=w$. Consequently
the perturbation
\[
                (V+c\sigma w,\ P-c\sigma'R)
\]
preserves the linear equations and the trace of the flux.
To keep the stress positive definite for $0\le c\le1$, we
need a smooth $0<\sigma(t)\le\min(t,a(t))$ small in $C^1$ on
each compact time interval. We form $\sigma$ by summing positive
multiples of a locally finite smooth partition of unity with
compact supports in $(0,\infty)$. Strict positivity on each
support allows us to bound the $i$-th summand and its derivative
by $2^{-i}$ times the respective tolerances.

For any tests already prescribed in \eqref{testcontrol}, we may
take $\sigma$ and $|\sigma'|$ small enough to use at most half
the tolerance. We apply Proposition~\ref{realization} to these pairs
with $c=2^{-j}$, $j\ge1$, retaining those tests with the remaining
tolerance and adding the test $U$ with tolerance $c\sigma/8$. The
values of $\ip U{v(t)-V(t)}$ lie in the disjoint intervals
$[7c\sigma(t)/8,9c\sigma(t)/8]$, all contained in $[0,a(t)]$.
\end{proof}

\section{Duality on a time interval}\label{app:interval}

\subsection*{Interchange of the extrema}\label{proof:interchange}
For the interchange of the extrema in Lemma~\ref{separate}
we use the following variant of the minimax theorem. Let $L$
range over a convex family of real-valued concave upper
semicontinuous functions on a convex set $D$, possibly
noncompact. If the upper level sets of one member $L_0$
are compact, then
\[
                   \sup_D\inf_L L=\inf_L\sup_D L .
\]
For compact $D$ this follows from Sion's minimax
theorem~\cite{Sion}. In the general case take $r$ larger than
the left hand side, so that the sets $\{L\ge r\}$ have empty
intersection. By compactness of $\{L_0\ge r\}$ the same holds
for a finite subfamily $L_0,\ldots,L_n$. The convex set
\[
 \{s\in\R^{n+1}:s_i\le L_i(x)\text{ for some common }x\in D\}
\]
is closed, again by compactness of the upper level sets of $L_0$.
Separating it strictly from $(r,\ldots,r)$ gives nonnegative
coefficients, since we may decrease any one coordinate while
keeping the others fixed. Normalizing their sum to one gives a
convex combination with supremum less
than $r$. This proves the assertion, including the case where
the left hand side is $-\infty$.

In Lemma~\ref{separate} we use $L=-\mathcal I(Z,\lambda)$
with $Z(T)=f$. The family is affine, and every variation with
zero terminal value is allowed. For the time averages below
we take $f=0$.

\subsection*{Time averages}\label{proof:averages}
For a continuous weight $\chi\ge0$ the time average of the
loss is determined by the convergence in $L^1(0,T)$ in
\eqref{flux}. Thus the analogue of \eqref{max} involves
$e_P(t)$ in place of the kinetic energy at a prescribed time.
More precisely,
\begin{equation}\label{int}
\begin{aligned}
 \sup_u\int_0^T\chi \D_u\dt
  &=\max_{(u,P)}\int_0^T\chi(E_0-e_P)\dt\\
  &=\inf_{Z(T)=0,\ \lambda\ge\chi}
      \left\{E_0\int_0^T\lambda\dt-\ip{Z(0)}{u_0}
       +\int_0^T\mathcal Q(\partial_t Z,\lambda\Id+2DZ)\dt\right\},
\end{aligned}
\end{equation}
with the same positivity condition as in Lemma~\ref{separate}.
The first equality follows from \eqref{flux} and compactness.
For the second, we keep the unused trace as a nonnegative measure
$\mu$ on $[0,T]$, so that, with $\pi_t$ the projection onto time,
\[
       \tfrac12(\pi_t)_\#(\tr P)+\mu=E_0\dt .
\]
With $\int\lambda\dd\mu$ added to $\mathcal I(Z,\lambda)$, we
maximize $\int\chi\dd\mu-\mathcal I(Z,\lambda)$ subject to
$Z(T)=0$. A constant
$\lambda>\max\chi$ with $Z=0$ gives compact upper level sets
as above, controlling also the mass of $\mu$. Maximizing
$\int(\chi-\lambda)\dd\mu$ over $\mu\ge0$ imposes precisely
$\lambda\ge\chi$. As before we can make the matrix positive
definite by increasing $\lambda$ by an arbitrarily small constant.

When $\chi=1$ the middle problem in \eqref{int} amounts to
minimizing $\int_0^T e_P(t)\dt$, whereas
Lasarzik~\cite[preprint,
Definition~4.5]{Lasarzik} minimizes
$\int_0^T E(u(t))\dt$ over measure-valued solutions. The two
integrals differ by half the total trace of the Reynolds stress.

\subsection*{Comparison with a conserving solution}\label{proof:comparison}
Let $U$ be a fixed energy-conserving solution as in
Proposition~\ref{w:loss}. For any subsolution $(u,P)$ with
the same initial datum we have
\begin{equation}\label{relative}
 \ip{U}{U-u}=E_0-E(u)+E(U-u).
\end{equation}
Both terms on the right are nonnegative, and their sum is
continuous even at times when the energy drops. The scalar
product on the left also bounds half the integrated trace of
the flux in the equation for $w=U-u$. In fact, on subtracting
\eqref{rel} from the equation for $U$, we find that the
quadratic term in $w$ and the Reynolds stress enter with the
same sign. Setting $Q_t=w^{\otimes2}\dx+P_t-u^{\otimes2}\dx$,
we obtain
\begin{equation}\label{w:linear}
 \partial_t w+\PP\diver(U\otimes w+w\otimes U)=\PP\diver Q,
 \qquad w(0)=0,
\end{equation}
where $w\in C_w([0,T];\Lsig)$, $Q=Q_t\dt$ and
\begin{equation}\label{w:bounds}
 Q_t\succeq\ten w\dx,\qquad
 \tfrac12\tr Q_t(\T^d)\le\ip U{w(t)}
 \quad\text{for a.e. }t.
\end{equation}
In fact \eqref{relative} gives
\[
             \ip Uw-\tfrac12\tr Q_t(\T^d)=E_0-e_P(t).
\]
Thus the change of variables is reversible. Every pair satisfying
\eqref{w:linear}--\eqref{w:bounds} gives a subsolution $u=U-w$
with Reynolds stress $Q_t-\ten w\dx$. By Theorem~\ref{rec}
uniqueness amounts to showing that every such $w$ vanishes.

Let $\mathcal G_U$ be the set of functions $t\mapsto\ip U{w(t)}$
so obtained. For $\chi\in C^\infty([0,T])$, $\chi\ge0$, we set
\begin{equation}\label{w:support}
 \Gamma_U(\chi)=\max_{g\in\mathcal G_U}\int_0^T\chi(t)g(t)\dt .
\end{equation}
In particular, uniqueness is equivalent to $\Gamma_U(1)=0$.

\begin{lemma}\label{w:compact}
The set $\mathcal G_U$ is compact and convex in $C([0,T])$.
For $h\in C([0,T])$ there is a $g\in\mathcal G_U$ with $g\ge h$
if and only if $\int_0^T\chi h\dt\le\Gamma_U(\chi)$ for every smooth
$\chi\ge0$.
\end{lemma}
\begin{proof}
The subsolutions form a compact convex set in the topology of
Section~\ref{sec:rec}. The affine map $(u,P)\mapsto\ip U{U-u}$
is continuous in the uniform norm. Indeed, weak convergence
uniform in time extends by the energy bound from each fixed
test to the compact family $U([0,T])\subset L^2$.

If no $g$ majorizes $h$, the compact convex set $\mathcal G_U$
and the closed convex set $h+C_+([0,T])$ can be strictly
separated. The separating measure must be nonnegative, since
we may add an arbitrary nonnegative function to $h$. Approximating
the measure weakly$^*$ by smooth nonnegative densities preserves
the strict inequality, by compactness of $\mathcal G_U$. This
proves the nontrivial implication.
\end{proof}

Testing \eqref{w:linear} with a smooth solenoidal $Z$ vanishing
at $T$ gives
\[
  \int_0^T \ip{\trans Z}w\dt=\int DZ:\dd Q,\qquad
  \trans Z=\partial_t Z+2\PP\big((DZ)U\big).
\]
As in Theorem~\ref{dual} we write $Z=\eta v$ with $v$ smooth
and solenoidal. For a smooth $\chi\ge0$ the condition on the
smooth time weight $\eta\ge0$ now reads
\begin{equation}\label{w:weight}
 \eta(T)=0,\qquad -\eta'>\chi+2\eta\kappa(v).
\end{equation}
\begin{proposition}\label{w:duality}
With the quadratic form in \eqref{quad} we define
\begin{equation}\label{w:density-action}
 \action[\eta,v]=\mathcal Q\big(
       -\eta'(U-v)+\eta\trans v,\,
       -(\eta'+\chi)\Id+2\eta Dv\big).
\end{equation}
Then
\[
       \Gamma_U(\chi)=\inf_{\eta,v}\int_0^T\action[\eta,v](t)\dt ,
\]
where the infimum is taken under \eqref{w:weight}.
\end{proposition}
\begin{proof}
As in Lemma~\ref{separate}, we use the weak topology for
$w\in L^2(0,T;\Lsig)$ and take $Q$ to be a finite symmetric
measure on the closed cylinder with $Q\succeq w^{\otimes2}\dx\dt$.
We may
impose equality in the trace bound by adding an isotropic
stress. Once this constraint holds, $Q=Q_t\dt$ and
$E(w)\le\ip Uw$, whence $\norm w_2\le2\norm U_2$ a.e.
Thus \eqref{w:linear} again gives a weakly continuous
representative with the prescribed initial value.

Subtracting the constraints with multipliers $Z,\lambda$ from the objective
in \eqref{w:support} gives
\[
 \int_0^T\ip{\trans Z+(\lambda+\chi)U}w\dt
                   -\tfrac12\int(\lambda\Id+2DZ):\dd Q .
\]
As before, $(0,1)$ gives compact upper level sets, since the linear
term in $w$ is controlled by a constant times the square root
of the mass of $\tr Q$. The term involving $\trans Z$ is weakly
continuous since $\trans Z\in C([0,T];L^2)$. We may thus
interchange the extrema and require $\lambda\Id+2DZ\succ0$
as in Lemma~\ref{separate}. Maximizing first in $Q$ and then
in $w$ gives
\[
 \Gamma_U(\chi)=\inf_{Z,\lambda}\int_0^T
          \mathcal Q(\trans Z+(\lambda+\chi)U,\lambda\Id+2DZ)\dt .
\]
The final change of variables is
\[
  \eta(t)=\int_t^T(\lambda+\chi)(s)\ds,\qquad Z=\eta v .
\]
Since $\lambda>0$, the zero of $\eta$ at $T$ is simple, so $v$
extends smoothly to $T$. The positivity condition becomes
\eqref{w:weight} and the integrand is \eqref{w:density-action}.
\end{proof}

Translating by $U-v$ in \eqref{w:density-action} gives another
form of the relative energy inequality. Indeed,
$\trans v=\PP(\partial_t v+v\cdot\nabla v+2Dv(U-v))$, so by
\eqref{intro:balance} and \eqref{q:translate},
\[
 \action[\eta,v]=-(\eta E(U-v))'+\chi E(U-v)
 +\mathcal Q\big(\eta(\partial_t v+v\cdot\nabla v)+\chi(U-v),
             -(\eta'+\chi)\Id+2\eta Dv\big).
\]

\subsection*{A prescribed trace bound}
In \eqref{w:bounds} we retain $Q_t\succeq\ten w\dx$ but now
require $\tfrac12\tr Q_t(\T^d)\le r(t)$ for a continuous $r\ge0$
with $r(0)=0$. For smooth $\chi\ge0$ the maximum of
$\int_0^T\chi\ip Uw\dt$ under this constraint is
\begin{equation}\label{interval:both}
  \inf_{Z,\lambda}\int_0^T
   \big(\lambda r+\mathcal Q(\trans Z+\chi U,\lambda\Id+2DZ)\big)\dt ,
\end{equation}
over smooth $Z,\lambda$ with $\diver Z=0$, $Z(T)=0$ and
$\lambda\Id+2DZ\succ0$. Indeed the multiplier
of the trace now contributes $\int_0^T\lambda r\dt$ in place of
$\int_0^T\lambda\ip Uw\dt$ in the preceding proof.

The pairs again form a compact convex set, since the trace bound
controls $\norm w_2$ and \eqref{w:linear} gives weak continuity.
By the separation argument of Lemma~\ref{w:compact},
\eqref{interval:both} is at least $\int_0^T\chi r\dt$ for every
smooth $\chi\ge0$ precisely when a single pair satisfies
\[
       \tfrac12\tr Q_t(\T^d)\le r(t)\le\ip U{w(t)}
                          \quad\text{a.e.}
\]
In particular $\Gamma_U(\chi)$ is the supremum of
$\int_0^T\chi r\dt$ over these profiles, since $r=\ip Uw$ is allowed.

\section{Positive stresses and approximation by bounded strain}\label{app:work}

\subsection*{Bounds on both the trace and the force}\label{proof:force}
If we bound both the mass of a positive stress and the $L^2$
norm of the force, its maximal work on $U\in\Lsig$ is given by
a one-sided variant of Peetre's functional~\cite[\S3]{KM}.
With $f_Q=\PP\diver Q$ and $\kappa$ as in \eqref{compression},
we have for $r>0$
\begin{equation}\label{duality}
 K_U(r):=\inf_b\left(\kappa(b)+\frac{\norm{U-b}_2}r\right)
   =\sup_{\substack{Q\succeq0,\ \int\tr Q\le1\\\norm{f_Q}_2\le1/r}}
           \ip U{f_Q},
\end{equation}
where $b,Q$ are smooth, $\diver b=0$ and $Q$ is symmetric.
For another application of convex duality to Euler see
Brenier~\cite{Brenier}.

One inequality follows at once from \eqref{polar}. For the
reverse inequality we use the sublinearity of $U\mapsto K_U(r)$
and the bound $K_U(r)\le\norm U_2/r$. By Hahn--Banach there
is $f\in\Lsig$ such that
\[
           \ip U f=K_U(r),\qquad \ip v f\le K_v(r)
                          \quad\text{for every }v\in\Lsig .
\]
Thus $\norm f_2\le1/r$ and $\ip v f\le\kappa(v)$ for smooth
solenoidal $v$. By \eqref{polar} this means that $f\in\mathcal F_{1/2}$.
Indeed, a field in $\Lsig$ strictly separating $f$ from
$\mathcal F_{1/2}$ would still do so after mollification, since
convolution with an even mollifier preserves $\mathcal F_{1/2}$.
Thus $f=\PP\diver Q$ for a positive matrix measure $Q$ of trace
mass at most one. Mollifying $Q$ preserves both bounds and
gives the desired supremum.

\subsection*{Stresses on segments}
Two equal and opposite forces directed along a segment do work
proportional to the longitudinal velocity increment. Averaging
over segments in a ball gives a positive stress whose work
controls the oscillation in \eqref{longavg}. More precisely, for
$U\in\Lsig$ and $0<r<1/4$ there is a smooth $Q\succeq0$ such that
\begin{equation}\label{force}
 \int_{\T^d}\tr Q\dx\le1,\qquad
 \norm{f_Q}_2\le C r^{-1-d/2},\qquad
 \ip U{f_Q}\ge c \Omega_U(r).
\end{equation}

Continuity of translations in $L^2$ gives a ball realizing
the supremum in \eqref{longavg}. We may suppose $\omega_2(r)>0$,
since otherwise $Q=0$ suffices for \eqref{force}. For independent
uniform points $X,Y$ of this ball, with $\xi$ the unit vector
from $X$ to $Y$, we set
\[
           a=\frac{\mathcal L_U(X,Y)}{\omega_2(r)},\qquad \EE a^2=1 .
\]
For $a\le0$ we take the positive semidefinite tensor
$-a\,\xi\otimes\xi$. For $a>0$ we add $a\Id$ to make it positive
semidefinite without changing the projected force. Thus in
both cases the stress is given by
\[
 Q=\frac1r\,\EE\!\left[
          (a_+\Id-a\,\xi\otimes\xi)\,
                  \mathcal H^1\!\lfloor[X,Y]\right].
\]
This measure is positive and its trace mass is at most
$2d\,\EE|a|\le2d$. The isotropic part contributes only a gradient
to the divergence. Hence for any smooth solenoidal field $v$,
integration along each segment gives
\[
 \ip v{f_Q}=-\int Dv:\dd Q
      =\frac1r\EE\big[a\,\mathcal L_v(X,Y)\big].
\]
By Cauchy--Schwarz the last expression is bounded in absolute
value by $2\norm v_2/(r|B_r|^{1/2})$, since both endpoints
are uniform in the ball. Thus $f_Q\in L^2$ and we may take
$v=U$ by density, obtaining $\ip U{f_Q}=\omega_2(r)/r$.
Convolution with a smooth nonnegative
approximate identity preserves the trace mass and positivity,
and the forces converge in $L^2$. After retaining at least half
the work and dividing by $2d$ we obtain \eqref{force}.

\subsection*{Contracting segments}\label{proof:contracting}
Denote by $\omega_2^-$ and $\omega_\parallel^-$ the quantities
obtained by replacing $|\mathcal L_U|$ by $(\mathcal L_U)_-$.
We claim that \eqref{local} holds with $\omega_2^-(r)/r$ on
the right. With $g,F$ as in the proof of Lemma~\ref{radial},
\[
 \int g(h)F(x,x+h)\dd h=0,\qquad
 \iint g(h)g(k)F(z+h,z+k)\dd h\dd k=0 .
\]
Indeed the first identity is incompressibility tested against
$\varphi_r$. By symmetry and $\int g(h)h\dd h=0$, the second
integral is twice the first at $x=z$ times $\int g$. Thus in
each case the weighted integral of $|F|$ is twice that of $F_-$.
In the proof of \eqref{local} we first bound $|h|$ and $|k|$
by $r$, then use this identity before applying Cauchy--Schwarz.

Applying the segment formula to $b$ and \eqref{local} at the two
endpoints, we obtain the first inequality below. The same
argument with the pointwise estimate gives the second for
continuous fields.
\[
 \omega_2(r)\le C\omega_2^-(r),\qquad
 \omega_\parallel(r)\le C\omega_\parallel^-(r).
\]
For the one-sided version of \eqref{force} we use a ball
realizing $\omega_2^-(r)$ and put the stress only on contracting
segments. Thus in the formula for $Q$ the matrix
$a_+\Id-a\,\xi\otimes\xi$ is replaced by
\[
           \frac{(\mathcal L_U(X,Y))_-}{\omega_2^-(r)}
                            \,\xi\otimes\xi ,
\]
taking $Q=0$ if the denominator vanishes.

\subsection*{Comparison of the integral tails}
With $q=1+d/2$, we have
\[
                 cK_U(r)\le \Omega_U(r)\le C K_U(r^q).
\]
The first inequality follows from \eqref{local}. The second
follows from \eqref{segments} and the bound
$\norm{Db}_\infty\le C_d\kappa(b)$ for $\tr Db=0$.
These bounds hold also after taking extrema in time. Replacing
$\Omega$ by $K$ thus gives equivalent integral tests in
Proposition~\ref{upper}, since the power substitution multiplies
$\dd r/r$ by a constant. Similarly, if
$H_K(\delta)=\int_0^\delta\dd r/(rK_U(r))$, then
\[
           c H_K(\delta^q)\le H_U(\delta)\le C H_K(\delta).
\]
If either integral satisfies \eqref{tailregular}, iteration shows
they are comparable at $\delta$ and both satisfy that condition.
Thus the separation estimates hold in either formulation.

\subsection*{The covariance of the mollified field}\label{proof:covariance}
For the proof of \eqref{three} we work at a fixed time and write
$b=\varphi_\ell*U$, $\Omega=\Omega_U(\ell)$. The equation for $U$ gives
\[
 \partial_t b+2\PP((Db)U)=2\PP((Db)(U-b))-\PP\diver R,\qquad
 R=\varphi_\ell*U^{\otimes2}-b^{\otimes2}.
\]
By \eqref{local} it suffices to estimate the divergence of $R$.
With $q=U(y)-b(x)$ and $\xi=(y-x)/|y-x|$, the mean of $q$
against $\varphi_\ell(x-y)\dd y$ vanishes. Differentiating
the covariance therefore gives (cf.~\cite{CET94})
\[
 \diver R(x)=\int q\big(q\cdot\nabla\varphi_\ell(x-y)\big)\dd y .
\]
Since $\nabla\varphi_\ell(x-y)$ is parallel to $\xi$, it
suffices to bound the longitudinal component $q\cdot\xi$ in
the second factor. We write $q=(U-b)(y)+b(y)-b(x)$. By \eqref{local}
and integration of $\xi\cdot Db\,\xi$ along the segment, the
root mean square of $q\cdot\xi$ on $B_\ell(x)$ is at most
$C\ell\Omega$. Thus Cauchy--Schwarz gives
\[
 |\diver R(x)|^2\le\frac{C\Omega^2}{|B_\ell|}
                              \int_{B_\ell(x)} |U(y)-b(x)|^2\dd y .
\]
Integrating in $x$ and using
$\norm{b(\cdot+h)-b}_2\le |h|\norm{\nabla b}_2$ yields
$\norm{\diver R}_2\le C\Omega(\norm{U-b}_2+\ell\norm{\nabla b}_2)$,
as desired.

\subsection*{Approximation of the saddle and its rearrangement}\label{proof:matched}
Let $U$ and $S$ be the two fields of Section~\ref{sec:arrange}.
For large
$p$ and $L$,
\begin{equation}\label{matched:errors}
 c p\le\log(1/\varepsilon_U(p h(p)))\le C p,\qquad
 \log(1/\varepsilon_S(L))\ge c L^2 .
\end{equation}
In particular $\varepsilon_U(L)\ge e^{-CL}$ for all large $L$, since
$p h(p)$ is continuous and at least $p$.

For any $V\in\Lsig$ we have
\[
 \varepsilon_V\big(c\Omega_V(r)\big)\ge c r^{d+2}\Omega_V(r)^2,
 \qquad
 \varepsilon_V\big(C\Omega_V(r)\big)\le C r^2\Omega_V(r)^2 .
\]
The first inequality follows from \eqref{segments} by absorbing
the strain term, the second from \eqref{local} by averaging over
the centres of the balls. For the saddle of Section~\ref{sec:saddle},
$\Omega_U(e^{-p})$ lies between two positive multiples of $p h(p)$.
For $r=e^{-Ap}$ in the lower bound and $r=e^{-ap}$ in the
upper bound, monotonicity of $h$ allows us to choose $A$ large
and $a$ small to obtain both estimates at compression $p h(p)$
in \eqref{matched:errors}. The polynomial factors are harmless
since $1\le h(p)\le C\sqrt p$. For the shear $S$ the upper
bound follows with $r=e^{-a L^2}$ from
$\Omega_S(e^{-p})\le C\sqrt p$.

\section{Shear profiles}\label{app:shear}

\subsection*{Two shears with the same moduli}\label{proof:periods}
\begin{proof}[Proof of Proposition~\ref{twoshears}]
We vary the number of periods of a triangular wave on each
of the disjoint intervals
\[
 a_j=2^{-j-3},\qquad I_j=[4a_j,5a_j]\subset\T
 \quad(j\ge1).
\]
On $I_j$ the amplitude will be $a_j$ and the shortest period
$4w_j$. We shall see that for the first shear a slope bound
of $C/w_j$ suffices to make the squared error at most
$Cw_{j+1}$. Since $[C/w_j,2C/w_j]$ has measure comparable to
$w_j$ with respect to $\dd L/L^2$, its contribution to the
last integral in \eqref{worktest} is bounded below by a constant
multiple of $w_j\log(1/(Cw_{j+1}))$. We are thus led to take
\begin{equation}\label{shortperiod}
            w_1=2^{-7},\qquad w_{j+1}=2^{-1/w_j}.
\end{equation}
Then $w_{j+1}<w_j^2$, $8w_j\le a_j$ and $4w_j$ divides $a_j$.

On each period the wave interpolates linearly between the
values $0,a_j,0,-a_j,0$ at the quarter periods. Both profiles
begin on $I_j$ with one wave of period $4w_j$. Then $G$ repeats
this wave to fill $I_j$, while $F$ stretches a single wave
over the rest of $I_j$. Both vanish off the union of the
intervals and are continuous at the origin since $a_j\to0$.

The distribution of a wave for normalized length measure is
uniform on $[-a_j,a_j]$, independently of the period. Thus
$U_F=F(x_2)e_1$ and $U_G=G(x_2)e_1$ are equidistributed with
mean zero. They also have the same modulus of continuity,
\[
                   \sup_j a_j\min(2,s/w_j).
\]
On $I_j$ the largest increment over a distance at most $s$
is $a_j\min(2,s/w_j)$, since the first descent from $a_j$ to
$-a_j$ attains the bound given by the slope and the oscillation.
Crossing an endpoint into the zero set cannot increase the
bound. Nor can passing from $I_j$ to $I_k$ with $k>j$, since
these intervals are more than $2w_j$ apart and $a_k<a_j$.
The longitudinal moduli therefore agree by the formula in
Section~\ref{geometry}.

Let $F_j$ agree with $F$ except on the first period of each
$I_k$ with $k>j$, where we set it equal to zero. Since the slopes
on the longer periods are bounded by
$4a_k/(a_k-4w_k)\le8$, we have
\[
 \norm{F_j'}_\infty\le C/w_j,\qquad
 \norm{F-F_j}_2^2=\tfrac43\sum_{k>j}a_k^2 w_k\le Cw_{j+1}.
\]
By \eqref{shear:error} the contribution of $[C/w_j,2C/w_j]$
to the logarithmic integral is at least
$\frac{w_j}{2C}\log(1/(C'w_{j+1}))$ for all large $j$. By
\eqref{shortperiod} this tends to $(\log 2)/(2C)$. The intervals
are disjoint, proving uniqueness for $U_F$.

Except on the last half period of $I_j$, the identity
$G(y+2w_j)=-G(y)$ holds, whereas a competitor at
$L=2^j$ changes by at most $4\cdot 2^j w_j=o(a_j)$. Since
$|G|\ge a_j/2$ on a fixed fraction of the remaining interval,
the triangle inequality applied at $y$ and $y+2w_j$ gives
\[
          \varepsilon_{U_G}(2^j)\ge c a_j^3\ge c'2^{-3j}
\]
for all large $j$. By monotonicity the tail of the logarithmic integral
is bounded by $C\sum_j j2^{-j}$, proving nonuniqueness for $U_G$.
\end{proof}

\subsection*{The cost of approximating a jump}\label{proof:small}
By \eqref{j:shearcost}, $g(y)e_1\in\mathcal F_s$ for $g\in L^2(\T)$
if and only if $g$ has a primitive of $L^1$ norm at most $s$.
Indeed averaging the $12$ entry of any competing stress over
the other variables gives such a primitive.

For the ramps of Section~\ref{sec:flat} we have
$\norm{G_w}_1\le 2Rw^2$. Since $U-v=-\partial_y G_w$,
\eqref{j:shearcost} and \eqref{two} give
\[
  4Rw+o(w)\le\mathcal W_U(2Rw^2)
                   \le\varepsilon_U(L)+4RLw^2 .
\]
Taking $w=1/(2L)$ proves both lower bounds when $R>0$.
Conversely an upper bound on $\varepsilon_U$ gives one on
$\mathcal W_U$ by \eqref{two}, minimizing $R'/L+2sL$ for
$R'>R$. For a finite step profile the ramps of slope $2L$ are
disjoint for large $L$, with total error $E(U-v)=R/L$.
By \eqref{shear:error} this gives the upper bounds with $R'=R$.

For a general $BV$ profile we use the linear profiles only
at the jumps larger than $\delta$. Write $U=A+V$, where $A$
is periodic, has precisely the jumps of $U$ of magnitude
greater than $\delta$ and has constant slope between them.
Both the absolute value of this slope and $|DV|(\T)$ are
bounded in terms of $|DU|(\T)$.

Let $V_w$ be the average of $V$ over $[-w,w]$. For small $w$
each interval of length $2w$ has $|DV|$-mass at most $2\delta$.
Otherwise a limit of the centres would carry an atom of mass
at least $2\delta$. Hence
\[
 \norm{V_w'}_\infty\le\delta/w,\qquad
 \norm{V-V_w}_2^2\le 2\delta\norm{V-V_w}_1\le C\delta w .
\]
Adding $V_w$ to the disjoint ramps for $A$ of absolute slope
$1/w$ and keeping the affine part unchanged gives a profile $v$
satisfying, for small $w$,
\[
 \norm{v'}_\infty\le (1+2\delta)/w,\qquad
 E(U-v)^{1/2}\le\sqrt{2Rw}+C\sqrt{\delta w}.
\]
With $w=(1+2\delta)/(2L)$ the slope is at most $2L$ even after
mollification. The bound in \eqref{j:scalar} follows from
\eqref{shear:error} by letting first $L\to\infty$ and then
$\delta\downarrow0$.

\subsection*{Prescribing a lower bound throughout an interval}\label{proof:profiles}
We extend \eqref{j:trade} to an arbitrary nondecreasing right
continuous function $g\colon[0,1]\to[0,\infty)$ with
$g(0)=0<g(1)$, allowing a jump at $1$. Rescaling time to $[0,1]$,
we put
\[
 \Profile_T(g)=\sup\{c\ge0:\exists u,\ \D_u(Ts)\ge cTg(s)
                  \text{ for every }s\in[0,1]\}.
\]
The supremum is over global admissible flows from the given shear.
The rescaling $w(Ts)=Th(s)$ in \eqref{j:width} leads us to
define $\Phi(g)$ as the supremum of $k\ge0$ for which a
Lipschitz function $h$ satisfies
\begin{equation}\label{j:shape}
 \begin{gathered}
 h(0)=0,\qquad 0\le h'\le1\ \text{a.e.},\\
 k g(s)\le h(s)(1-h'(s))\ \text{a.e.},\qquad k g(1)\le h(1).
 \end{gathered}
\end{equation}
Since $h(s)\le s$, the value is finite and can be positive only
if $g(s)/s$ is bounded for $s>0$, by right continuity. Conversely,
if this quotient is bounded, $h(s)=s/2$ gives $\Phi(g)>0$.

\begin{theorem}\label{j:short}
For any periodic $BV$ shear,
\[
 {\lim_{T\downarrow0} \Profile_T(g)=4R\,\Phi(g),\qquad
                  R=\lim_{L\to\infty}L \varepsilon_U(L).}
\]
The convergence is uniform for $g(1)=1$. For a finite step profile
we have $\Profile_T(g)=4R\,\Phi(g)$ for all sufficiently small $T$,
uniformly in $g$.
\end{theorem}
\begin{proof}
For $R'>R$ the bounds \eqref{j:width} give \eqref{j:shape}
with $k=c/(4R')$. Thus $\Profile_T(g)\le4R'\Phi(g)$ for all
small $T$, independently of $g$. This also settles $R=0$.

Conversely, for any admissible $(k,h)$ in \eqref{j:shape} we
use \eqref{ramps} with $w(Ts)=\alpha T h(s)$, $0<\alpha<1$.
For small $T$ we have $E_0-E(v)\ge4R\alpha w$ since $w\le T$.
Subtracting the flux cost gives
\[
 E_0-e_P(Ts)\ge4R\alpha^2 T h(s)(1-h'(s))
                   \ge4R\alpha^2 T k g(s) \qquad\text{a.e.}
\]
At $s=1$ the mean alone gives the required bound.
Proposition~\ref{profile} therefore yields
$\Profile_T(g)\ge4R\alpha^2\Phi(g)$. Let $R'\downarrow R$ and
$\alpha\uparrow1$, recalling that $\Phi(g)\le1$ when $g(1)=1$.
For nonconstant finite step profiles we can take $R'=R$ and
$\alpha=1$ throughout. Constant data give zero identically.
\end{proof}

\begin{remark}[Finite step profiles]\label{nonattainment}
For a nonconstant finite step profile and $0\le c\le R$,
the supremum of $\D_u(T)$ under the constraint in
\eqref{j:trade} is $4RmT$ for all sufficiently small $T$,
where $m=(1+\sqrt{1-c/R})/2$.
No solution attains this supremum, although there are solutions
with $\D_u(t)=ct$ throughout $[0,T]$.

Indeed, the upper bound follows from \eqref{j:width} with
$R'=R$. Given $c\le d<4Rm$, we use $w(t)=mt-\epsilon t^2/T$
with $0<\epsilon<1/8$ so small that $d<4R(m-\epsilon)$. Then
\[
 E_0-e_P=4Rw(1-w')\ge ct+R\epsilon t^2/T,\qquad
 E_0-E(v(T))=4Rw(T)>dT .
\]
Applying the argument following Proposition~\ref{profile} gives
$\D_u(t)\ge ct$ for $t<T$ and $\D_u(T)=dT$. When $d=c$ the
prescribed energy is continuous and we may require equality
throughout.

Suppose now that some solution attains the supremum at $T$.
By \eqref{j:width} we must have $w(T)=mT$. Since $w(0)=0$
and $ww'\le m^2t$, integration gives $w(t)=mt$ throughout
$[0,T]$. It follows that $\norm{q(t)}_1=4Rm^2t$ a.e., with
equality in the first inequality of \eqref{j:budget}. We claim
that $|q(t,\cdot)|$ is then constant for a.e.\ $t$.

At such a time equality in Cauchy--Schwarz gives
$u_1-v=\sigma(y)u_2$ with $|\sigma|=1$, all further components
zero and $|q|$ equal to the horizontal average of $u_2^2$.
Incompressibility gives $\partial_y u_2=-\partial_{x_1}(\sigma u_2)$.
After mollification in the horizontal variables $x'$ alone,
$b=(u_2)_\ell$ thus satisfies $\partial_y b=-\sigma\partial_{x_1}b\in L^2$.
Consequently
\[
 \partial_y\int b^2\dd x'=-\sigma(y)\int\partial_{x_1}(b^2)\dd x'=0 .
\]
Letting $\ell\downarrow0$ we see that $|q|$ is
constant in $y$, necessarily equal to $4Rm^2t$. Consequently
\[
      Q=\int_0^T q(t)\dt,\qquad
      \norm Q_\infty\le 2Rm^2T^2,\qquad Q'=U-v(T).
\]
In particular $Q$ is continuous. By convexity and
integration by parts,
\[
 4RmT=\D_u(T)\le\ip U{U-v(T)}
       =-\int_\T Q\,\mathrm dU\le 2Rm^2T^2 |DU|(\T),
\]
a contradiction for small $T$.
\end{remark}

\section{Yudovich's condition and the saddle}\label{app:moments}
After the substitution $a=e^x$, Yudovich's original condition
\cite[(3.2), (5.3)]{Yud95} requires the divergence of
$\int_0^\infty\dx/\Psi(e^x)$, where
\[
           \frac1{\Psi(e^x)}=\sup_{p\ge2}\frac{e^{-x/p}}{p\Theta(p)} .
\]
The lower cutoff on $p$ is immaterial, since bounded ranges
contribute at most an exponentially decreasing term. Taking
$p=x$ for $x\ge2$ gives divergence if $I_\Theta=\infty$.
For the converse we need an integrable bound independent of the
maximizing exponent. We obtain one by averaging over $[p/2,p]$.
Indeed, extending $\Theta$ by one below two, monotonicity gives
for $p\ge2$ and $x\ge0$
\[
 \frac{e^{-x/p}}{p\Theta(p)}
  \le \int_{p/2}^p\frac{e^{-x/(2s)}}{s^2\Theta(s)}\ds
  \le \int_1^\infty\frac{e^{-x/(2s)}}{s^2\Theta(s)}\ds .
\]
Indeed $\int_{p/2}^p s^{-2}\ds=1/p$. Taking the supremum and
integrating in $x$ gives
$\int_0^\infty\dx/\Psi(e^x)\le 2\int_1^\infty\ds/(s\Theta(s))$
by Tonelli's theorem.

\subsection*{Doubling minorants}\label{proof:minorant}
The two doubling minorants used in Sections~\ref{sec:saddle}
and~\ref{sec:fixed} can be constructed in the same way. Since
the integrals in question are linear in $1/\Theta$, we average
this reciprocal over dilations. Extending $\Theta$ by one on
$[0,2)$, set for $b>0$
\begin{equation}\label{weights-h}
 \frac1{h_b(p)}=\int_0^1\frac{b t^{b-1}}{\Theta(pt)}\dt
              =\frac b{p^b}\int_0^p\frac{s^{b-1}}{\Theta(s)}\ds .
\end{equation}
The first expression shows that $h_b$ is nondecreasing and
$1\le h_b\le\Theta$. The second shows that $h_b$ is locally
absolutely continuous and $h_b(\lambda p)\le\lambda^b h_b(p)$
for $\lambda\ge1$. In particular $h_b(p)\le p^b$ for $p\ge1$.

To treat both the saddle and the shear of Section~\ref{sec:fixed},
we integrate $1/h_b$ against $p^{a-1}\dd p$. Interchanging
the integrations gives, for $0\le a<b$,
\begin{equation}\label{minor}
 \int_1^\infty\frac{p^{a-1}}{h_b(p)}\dd p
 =\frac1{b-a}\left(1+b\int_1^\infty
                              \frac{s^{a-1}}{\Theta(s)}\ds\right).
\end{equation}
For the saddle we take $a=0$, $b=1/2$ and for the shear
$a=1$, $b=2$. In both cases we evaluate $h_b$ at a logarithm
with an exponential tail. More generally, if $B\ge1$ on a finite
measure space and $|\{B>t\}|\le Ce^{-ct}$, then
\begin{equation}\label{tail}
                  \norm{h_b(B)}_p\le C' h_b(p)\qquad (p\ge2).
\end{equation}
Indeed $h_b(B)/h_b(p)\le\max\{1,(B/p)^b\}\le C_{b,c}e^{cB/(2p)}$
and the tail bound gives a uniform bound on the integral of
$e^{cB/2}$ in terms of $C,c$ and the measure of the space.

At the expense of a factor of two in the upper bound we can
make the profile smooth and strictly increasing. Given a
nondecreasing $\Theta\ge1$ on $[1,\infty)$, we use $2\Theta$
above one and $1$ below in \eqref{weights-h}. The contribution
from $(0,1)$ gives
\[
       p h_b'=b h_b\left(1-\frac{h_b}{2\Theta}\right)>0
                       \quad\text{a.e. on }(1,\infty).
\]
Averaging $h_b(pt)$ against a smooth probability density
supported on $[1/2,1]$ and positive in its interior gives a
function $h$ satisfying, for $p>1$,
\[
 h_b(p/2)\le h(p)\le h_b(p)\le2\Theta(p),\qquad 0<ph'(p)\le bh(p).
\]
Thus the integral on the left of \eqref{minor} remains finite
whenever the one on the right is finite. If eventually
$\Theta(p)=(\log(e+p))^\alpha$ with $\alpha>1$, both bounds
for $h$ are equivalent to $2\Theta(p)$ by l'H\^opital's rule.

\section{Transport estimates}\label{app:transport}

We use the commutator estimate of DiPerna and Lions~\cite{DL89}
first for the vorticity equation, to obtain equimeasurability at
every time, and then for \eqref{rig:eq}, to justify transport of
the test functions in \eqref{rig:norm} in the presence of a
measure on the right hand side.

\subsection*{The vorticity at every time}\label{proof:vorticity}
Testing the momentum equation against a fixed smooth solenoidal
field gives an absolutely continuous pairing. The $L^\infty_tL^2_x$
bound therefore gives a weakly continuous representative of $v$
with the prescribed initial trace. By the enstrophy bound
$v\in L^2_tH^1_x$.
Taking the curl of the momentum equation, we obtain
$\partial_t\xi+\diver(v\xi)=0$ with initial value $\xi_0$.
Indeed the identity $\curl\diver(v\otimes v)=\diver(v\xi)$
passes to the limit under strong $L^2_tH^1_x$ approximation.

A subscript $\ell$ denotes convolution in space with a smooth
probability density $\varphi_\ell=\ell^{-2}\varphi(\cdot/\ell)$
supported in $B_\ell$. The mollified equation reads
\begin{equation}\label{rig:renorm}
 \partial_t\xi_\ell+v_\ell\cdot\nabla\xi_\ell=R_\ell(v,\xi),\qquad
 \xi_\ell(0)=(\xi_0)_\ell,\qquad
 \norm{R_\ell(v,\xi)}_{L^1_{t,x}}\longrightarrow0 .
\end{equation}
Incompressibility lets us subtract $q(x)$ in the commutator.
For any $q\in L^2_{t,x}$ in place of $\xi$ we have
\[
 R_\ell(v,q)=\int\nabla\varphi_\ell(z)\cdot
 (v_\ell(x)-v(x-z))(q(x-z)-q(x))\dd z .
\]
The first difference has $L^2_{t,x}$ norm at most
$2\ell\norm{\nabla v}_{L^2_{t,x}}$ on the support of the kernel,
the second has norm $o(1)$, and $\norm{\nabla\varphi_\ell}_1=O(\ell^{-1})$.

Integration of \eqref{rig:renorm} along the volume-preserving
flow of $v_\ell$ compares $\xi_\ell(t)$ with the rearrangement
of $\xi_0$ by this flow. Their $L^1$ distance is $o(1)$ uniformly
in $t$, since $(\xi_0)_\ell\to\xi_0$ in $L^1$. At each time these
rearrangements are bounded in $L^2$ and converge in distributions
to the curl of the weakly continuous representative of $v$.
Thus $\norm{\xi(t)}_2\le\norm{\xi_0}_2$.

The mollifications now converge in $L^1$ at every time. Testing
with bounded Lipschitz functions shows that $\xi(t)$ is itself
equimeasurable with $\xi_0$. In particular
\begin{equation}\label{rig:mom}
 \norm{\xi(t)}_p=\norm{\xi_0}_p\qquad(2\le p<\infty,\ 0\le t\le T).
\end{equation}
The $L^2$ bound and distributional continuity give weak
continuity in $L^2$, hence strong continuity by constancy of
the norm. The same argument applies to $\omega$. To see that
$a=\tau_H(\omega)$ is transported by $U$, it suffices to
observe that composition with a smooth $1$-Lipschitz approximation
of $\tau_H$ can only decrease the $L^1$ norm of the error in
the mollified transport equation.

\subsection*{Transport of the tests}\label{proof:transport}
Let $v\in L^2(0,T;H^1)$ be solenoidal and let
$q\in C([0,T];L^2)$ solve $\partial_tq+\diver(vq)=G$,
where $G$ is a weakly measurable family of finite measures of
integrable total variation. Suppose that for a.e.\ time
$|v(t,x)-v(t,y)|\le A(d(x,y)+e^{-2p})$.
We prove \eqref{rig:transport} for the norm \eqref{rig:norm}.

Spatial convolution preserves the increment bound. If $d$ is
the distance between two trajectories of $v_\ell$, then
$\log(d+e^{-2p})$ is absolutely continuous with derivative
bounded in absolute value by $A$. Hence, writing
$X_\ell(t,\sigma,\cdot)$ for the flow from $\sigma$ to $t$, we see that
\[
 e^{-sA(t-\sigma)}\phi\big(X_\ell(t,\sigma,\cdot)\big)
\]
is an admissible test whenever $\phi$ is one.

We integrate the transport equation for $q_\ell$, with velocity
$v_\ell$ and source $G_\ell+R_\ell(v,q)$, along the flow against
a test prescribed at time $t$. Translation invariance of the class
of tests gives $\mathcal N(G_\ell)\le\mathcal N(G)$, and the latter
is measurable by separability in the uniform norm. We obtain
\eqref{rig:transport} for $q_\ell$ with the additional error
$\norm{R_\ell(v,q)}_{L^1_{t,x}}$, since the transported test is
bounded by one before rescaling. This error tends to zero by
the estimate following \eqref{rig:renorm}, and $q_\ell\to q$
in $C([0,T];L^2)$.

\subsection*{The Biot--Savart kernel acting on the tests}\label{proof:source}
Fix a time at which \eqref{rig:variation} holds and put
$\epsilon=e^{-2p}$. Since \eqref{rig:norm} gives no H\"older
bound on the tests below this scale, we multiply the singular
part $z^\perp/(2\pi|z|^2)$ of the Biot--Savart kernel by a
smooth radial function equal to zero on $B_\epsilon$ and one
outside $B_{2\epsilon}$, leaving the smooth part unchanged.
The resulting kernel $K_\epsilon$ is still solenoidal because
the singular part is tangent to circles. As
$\norm{K-K_\epsilon}_{4/3}=O(\sqrt\epsilon)$, the error in
$\int\phi\dd G$ is at most $CM_pe^{-p}$ by the $L^4$ bound on
$\xi-\omega$.

The remaining contribution is $-\int(\xi-\omega)T\phi$, where
\[
 T\phi(y)=\int(\phi(x)-\phi(y))K_\epsilon(x-y)\cdot\dd D_xa(x).
\]
Indeed the term with $\phi(y)$ vanishes by incompressibility.
For $r=d(x,y)$ we have $|K_\epsilon(x-y)|\le C/(r+\epsilon)$.
Using \eqref{rig:variation} and integrating in the radius gives
\[
 |T\phi(y)|\le C\int(r+\epsilon)^{s-1}\dd|D_xa|(x)
                 \le CM_p/s .
\]
For the difference at $y,y'$ with $h=d(y,y')<1/4$ and
$h>\epsilon$, a second smooth radial cutoff at $h$ splits
the singular part once more. The same estimate on $B_{2h}$
bounds the inner contribution at either point by $CM_p h^s/s$.
Let $K^{\rm out}$ denote the outer part, including the smooth
remainder, or the entire kernel if $h\le\epsilon$. Since it
is solenoidal, the outer contribution is
$\int\phi(x)K^{\rm out}(x-y)\cdot\dd D_xa(x)$.
With $h$ fixed we may now differentiate the kernel alone.
Its derivatives are again solenoidal, so we may subtract
$\phi(y)$ once more. Using
$|\nabla K^{\rm out}|\le C(r+h+\epsilon)^{-2}$, we bound the
gradient by
\[
 C\int (r+h+\epsilon)^{s-2}\dd|D_xa|(x)
           \le CM_p h^{s-1}/(1-s).
\]
These radial bounds follow by integration by parts using
$|D_xa|(B_r)\le CM_p r$. Since $s\le1/2$, we obtain
$|T\phi(y)-T\phi(y')|\le C(M_p/s)h^s$, also for larger $h$
by the supremum bound. Dividing $T\phi$ by $CM_p/s$ therefore
gives another test in \eqref{rig:norm}. By \eqref{rig:variation},
replacing $\xi-\omega$ by $q$ changes the pairing by at most
$C(M_p/s)e^{-p}$. This proves \eqref{rig:source}.

\subsection*{A uniform bound for spatial translates}\label{proof:translates}
For a member $u$ of the family at the end of Section~\ref{sec:fixed},
we write $a(t)=\norm{Du(t)}_{L^{\exp}}$. For each spatial
translate $u^h$ of $u$ we set $w=u^h-u$, $e_h(t)=\norm{w(t)}_2^2$.
By Theorem~\ref{thm:main} we may test the difference of the
equations with $w$. The transport by $u^h$ integrates to zero,
leaving
\begin{equation}\label{eq:translate-id}
 \tfrac12 e_h'=-\int_{\T^d}Du:w^{\otimes2}\dx .
\end{equation}
For $e_h>0$ the density $|w|^2/e_h$ has mass one. Thus by Jensen's
inequality followed by H\"older's, with $q=(2+\sigma)/\sigma$,
we have wherever $a>0$
\begin{align*}
 \exp\!\left(\frac{|e_h'|}{2qa e_h}\right)
 &\le \frac1{e_h}\int_{\T^d} e^{|Du|/(qa)}|w|^2\dx \\
 &\le \left(\int_{\T^d} e^{|Du|/a}\dx\right)^{1/q}
          \frac{\norm w_{2+\sigma}^2}{e_h}
 \le 2^{1/q}\frac{4M^2}{e_h}.
\end{align*}
With $B=e^2(1+4M^2)$, we have
$|e_h'|\le 2qa e_h\log(B/e_h)$, also on the zero set of
$a e_h$ by \eqref{eq:translate-id}. Integrating in either
direction we conclude that for every subinterval $I$ of $[0,T]$
and all $s,t\in I$,
\[
 e_h(t)\le B^{1-b}e_h(s)^b,\qquad
 b=\exp\!\left(-2q\int_I a(\tau)\dd\tau\right).
\]
One can first integrate the inequality for $e_h+\delta$
and then let $\delta\downarrow0$, since $y\log(B/y)$ is
increasing up to $B/e$.

Now $\int_0^T\norm{\nabla u}_2\dt\le C_d A$, so we may choose
$s$ such that $\norm{\nabla u(s)}_2\le C_d A/T$. Taking $I=[0,T]$ gives
\[
 \sup_t e_h(t)\le B^{1-b}(C_d A/T)^{2b}|h|^{2b},\qquad
 b=\exp(-2qA).
\]
Integration against $|h|^{-d-2\beta}\dd h$ over the unit ball
gives the desired uniform $H^\beta$ bound for every
$0<\beta<\exp(-2qA_*)$. Consequently the modulus of stability in
Theorem~\ref{strain} can be chosen uniformly over this family.

\section{Traces and cutoffs for a vortex sheet}\label{app:plane}

\subsection*{One-sided regularity}\label{proof:regularity}
For the data of Theorem~\ref{c:curve} the initial velocity $U$
is $C^2$ up to the sheet on either side. Indeed, integrating by parts in the Cauchy integral gives
\[
 \partial_\zeta\int\frac{f(s)}{z(s)-\zeta}\ds
    =\int\frac{(f/z')'(s)}{z(s)-\zeta}\ds .
\]
Two applications reduce the assertion to the one-sided trace
formula for H\"older densities \cite[Sec.~2]{Sheet}.

\subsection*{The flux at infinity}\label{proof:infinity}
To prove \eqref{c:finite} with $\chi=1$ without any restriction
on the total circulation we use the fact that in two dimensions
a cutoff can have arbitrarily small Dirichlet integral.
Let $\chi_R$ be a smooth logarithmic cutoff decreasing from
one to zero between radii $R$ and $R^2$, with
$\norm{\nabla\chi_R}_2\le C/\sqrt{\log R}$. Setting
$F=F_h^{\chi_R^2}$ in \eqref{c:local} gives, for $R$ large
and a.e.\ $t\le h$,
\[
 F(t)\le C_v h+C_v\int_0^t
     \left((1+\norm{\nabla\chi_R}_2)\sqrt{F(s)}+\frac{F(s)}h\right)\ds .
\]
Here we used nonnegativity of the total dissipation. The two
terms in $\sqrt F$ come from the acceleration and the flux
through the cutoff, by \eqref{c:acc} and boundedness of velocity
and pressure. Since $\sqrt F\le (h+F/h)/2$ and $t\le h$, Gronwall's
inequality gives $F\le C_v h$ uniformly in $R$ and, by lower
semicontinuity, at every time. Fatou's lemma gives the same
bound on the plane. The cutoff flux is at most
$C_v\|\nabla\chi_R\|_2\int_0^t\sqrt{F(s)}\ds\to0$.
Dominated convergence in the remaining terms gives
\eqref{c:local} with $\phi=1$ for a.e.\ $t$.

\subsection*{The endpoints of a moving arc}\label{proof:endpoints}
For fixed $t$ and $\delta$ we approximate $\mathbf1_I$ pointwise
by smooth $\eta_j$ as in Proposition~\ref{c:arc}, shifting the
transitions to respect the endpoint convention. In the energy
identity with initial trace we use the test
\[
       \rho_j(\tau)\chi(r/t)(\eta_j-\eta_\delta)(\sigma(\tau,x)).
\]
Here $r$ is signed distance to the initial curve. With $\chi$
compactly supported and equal to one on $[-2C,2C]$, we have
$\chi(r/t)=1$ on the support of the dissipation up to time $2t$.
The time cutoff $\rho_j$ decreases smoothly from one to zero
on $[t,t+t/j]$.

For large $j$ the support of the spatial test in the coordinates
$(\sigma,r)$ is contained in two rectangles of area $O(t\delta)$.
By the variation bound the first derivatives of the spatial
cutoff and the label factors have spatial $L^1$ norm
$O(t+\delta)$. The time cutoff and the initial trace contribute
$O(t\delta)$ since $\int|\rho_j'|=1$. Boundedness of the
velocity and pressure gives $O(t(t+\delta))$ for the remaining
terms. Dominated convergence with respect to the total
variation of the signed measure gives \eqref{arc:error}.

Finally, two $C^1$ labels agreeing initially on $\Gamma$ differ
by $O(t)$ on the strip. With $\eta_j(\sigma)-\eta_j(\widetilde\sigma)$
in the same test, both sides of each rectangle are $O(t)$ for
fixed $t$ and large $j$. The same variation estimates show
that the two values of $\D_I(t)$ differ by $O(t^2)$.

\bibliographystyle{amsplain}
\bibliography{Euler_relative_energy}
\end{document}